\documentclass[]{informs3noheader}
\OneAndAHalfSpacedXI 

\usepackage{booktabs}
\usepackage{bm}
\usepackage{tikz}
\usetikzlibrary{arrows.meta}
\usepackage{pgfplots}
\usepgfplotslibrary{statistics,fillbetween,groupplots}
\pgfplotsset{compat=1.18}
\usepackage{subcaption}
\usepackage{makecell}
\usepackage{siunitx}
\usepackage{threeparttable}
\usepackage{float}
\usepackage{array}
\usepackage{placeins}
\usepackage{lineno}
\usepackage{algpseudocode}
\algrenewcommand\algorithmicrequire{\textbf{Input:}}
\algrenewcommand\algorithmicensure{\textbf{Output:}}
\usepackage{multirow}
\usepackage{graphicx}
\usepackage{optidef}
\usepackage{epstopdf}
\usepackage{algorithm}
\usepackage{dsfont}
\usepackage{amsmath}  
\usepackage{natbib}
\usepackage[colorlinks=true, linkcolor=blue, citecolor=blue, urlcolor=blue]{hyperref}
 \bibpunct[, ]{(}{)}{,}{a}{}{,}%
 \def\bibfont{\footnotesizeIXnoCE}%

\TheoremsNumberedThrough 
\EquationsNumberedThrough    

\newcommand{\rev}[1]{#1}

\renewcommand{\Halmos}{\unskip\nobreak\mbox{\quad$\square$}}

\begin{document}

\TITLE{Urgency-Aware Order Assignment for On-Demand Meal Delivery Platforms}
\RUNAUTHOR{Xia, Toriello and Sharif Azadeh}
\RUNTITLE{Urgency-Aware Order Assignment}

\ARTICLEAUTHORS{
\AUTHOR{Dongyang Xia$^{a}$, Alejandro Toriello$^{b}$,  Shadi Sharif Azadeh$^{a}$}
\AFF{$^a$ Department of Transport \& Planning, Delft University of Technology, Netherlands \\
$^b$ H. Milton Stewart School of Industrial and Systems Engineering, Georgia Institute of Technology\\
}
}

\ABSTRACT{%
Meal delivery platforms control the delivery urgency faced by hired couriers through order assignment. Assigning an order to a busy hired courier delays service and increases the speed required to meet its deadline, which we call implied speed. Outsourcing the order to a gig courier relieves this urgency and preserves hired capacity for future orders, but incurs an additional cost. We study how platforms should use gig capacity to limit the delivery urgency created when orders wait for busy hired couriers, while controlling outsourcing cost. We formulate an infinite-horizon, average-cost Markov decision process embedded at order arrivals and fit an empirical relationship between implied and realized speed using real-world data. We propose an implied speed threshold policy and establish its stability, continuity of average cost in the threshold, and unimodality under shape conditions. An offline benchmark solved by column generation assesses the value of complete advance information and flexible assignment. A capacity relaxation gives a lower bound, and a queueing approximation built on it narrows the threshold search. In experiments, a myopic policy that uses a hired courier whenever feasible increases cost by up to 9.2\% relative to the best threshold policy, whereas the threshold policy comes within 1.4\%, on average, of a lookahead policy that optimizes over a few future arrivals but requires substantially more computation. Moderate estimation errors have little cost impact, while a larger hired fleet in a zone substantially reduces cost even at the same demand per courier. Our results suggest that managers can approach the performance of a complex lookahead assignment policy using a simple implied speed threshold with substantially less computational effort.
}


\maketitle
% !TEX root = ../manuscript.tex
\section{INTRODUCTION}

Suppose a meal delivery courier realizes an order is about to miss its promised delivery deadline: what happens next? Platform rules make punctuality consequential. Meituan now rewards performance through points linked to safety, punctuality, and service \citep{meituan2026algorithm}, while Uber warns that a pattern of deliveries taking substantially longer than expected can jeopardize access to the platform or specific earning opportunities \citep{uber2026accountaccess}. Many couriers therefore respond by riding faster and, under severe time pressure, by speeding, running red lights, or riding through pedestrian areas \citep{zheng2019crash,shen2020application,chen2023investigating}. Meituan operating data show a similar pattern at the order level: orders with tighter deadlines are completed at higher delivery speeds \citep{INFORMSTSL_Meituan_Challenge_2024}. Attributing these behaviors solely to couriers seeking to complete more orders and earn more overlooks the platform's role.

The platform's influence begins before a courier accepts the order. It sets a promised delivery deadline using order information, including delivery distance \citep{meituan2025eta}. At assignment, Meituan compares couriers within the delivery range using their current locations and existing orders to estimate delivery times and possible delays to orders already assigned \citep{meituan2021assignment}. The platform must therefore choose a courier to fulfill a delivery promise while accounting for work already committed. Platforms that combine a managed fleet with crowdsourced couriers have an additional choice of workforce \citep{dai2020workforce}. We refer to these two groups as hired and gig couriers, respectively. A hired courier may still be completing earlier orders, whereas a gig courier provides outside capacity at an additional cost. The choice between hired and gig couriers gives the platform a way to relieve pressure on its hired couriers through order assignment.

\begin{figure}[!htbp]
    \centering
    \resizebox{0.90\textwidth}{!}{\begingroup
\definecolor{urgencyBlue}{RGB}{54,102,124}
\definecolor{urgencyRed}{RGB}{177,72,62}
\begin{tikzpicture}[
    x=1cm, y=1cm,
    font=\fontsize{9.5}{11.5}\selectfont,
    every node/.style={inner sep=2pt},
    axis/.style={-{Latex[length=4pt]}, draw=black!70, line width=0.65pt},
    guide/.style={draw=black!40, line width=0.5pt, densely dashed},
    timing/.style={{Latex[length=3pt]}-{Latex[length=3pt]}, line width=0.65pt},
    trajectory/.style={line width=1.2pt},
    earlier/.style={draw=urgencyBlue, dash pattern=on 4pt off 2.5pt},
    later/.style={draw=urgencyRed, solid},
    smalllabel/.style={font=\fontsize{8.5}{10}\selectfont}
]
    \path[use as bounding box] (2,-0.4) rectangle (16,6.7);

    \begin{scope}[xshift=1.5cm]
    \draw[axis] (1.9,2) -- (13.75,2);
    \node[anchor=north east] at (13.75,1.82) {Time};
    \draw[axis] (1.9,2) -- (1.9,6.5);
    \node[rotate=90] at (1.22,4.25) {Delivery distance};
    \draw[guide] (1.9,5.15) -- (12.8,5.15);
    \draw[guide] (12.8,5.45) -- (12.8,0.1);
    \node[anchor=south] at (12.8,5.5) {Deadline};

    \draw[trajectory, earlier] (2.3,6.15) -- (3.1,6.15);
    \draw[urgencyBlue, fill=white, line width=0.8pt] (2.7,6.15) circle (1.5pt);
    \node[anchor=west, smalllabel] at (3.25,6.15)
        {Previous order assigned to a gig courier};
    \draw[trajectory, later] (2.3,5.7) -- (3.1,5.7);
    \fill[urgencyRed] (2.7,5.7) circle (1.5pt);
    \node[anchor=west, smalllabel] at (3.25,5.7)
        {Previous order assigned to this hired courier};

    \draw[trajectory, earlier] (3.2,2) -- (11,5.15)
        node[pos=0.44, above=4pt, sloped, text=urgencyBlue] {Lower speed};
    \draw[trajectory, later] (7.2,2) -- (11.8,5.15)
        node[pos=0.5, below=5pt, sloped, text=urgencyRed] {Higher speed};
    \foreach \x/\y in {3.2/2,11/5.15}{
        \draw[urgencyBlue, fill=white, line width=0.8pt] (\x,\y) circle (1.5pt);
    }
    \foreach \x/\y in {7.2/2,11.8/5.15}{
        \fill[urgencyRed] (\x,\y) circle (1.5pt);
    }

    \node[anchor=north, smalllabel, text=urgencyBlue] at (3.2,1.82)
        {Earlier service start};
    \node[anchor=north, smalllabel, text=urgencyRed] at (7.2,1.82)
        {Later service start};
    \draw[urgencyBlue!50, line width=0.45pt] (3.2,1.08) -- (3.2,0.92);
    \draw[timing, earlier] (3.2,1) -- (12.8,1)
        node[midway, below=4pt, text=urgencyBlue] {More time remaining};
    \draw[urgencyRed!50, line width=0.45pt] (7.2,0.28) -- (7.2,0.12);
    \draw[timing, later] (7.2,0.2) -- (12.8,0.2)
        node[midway, below=4pt, text=urgencyRed] {Less time remaining};
    \end{scope}

\end{tikzpicture}
\endgroup}
    \caption{Previous assignment and current delivery speed.}
    \label{fig:assignment_urgency}
\end{figure}
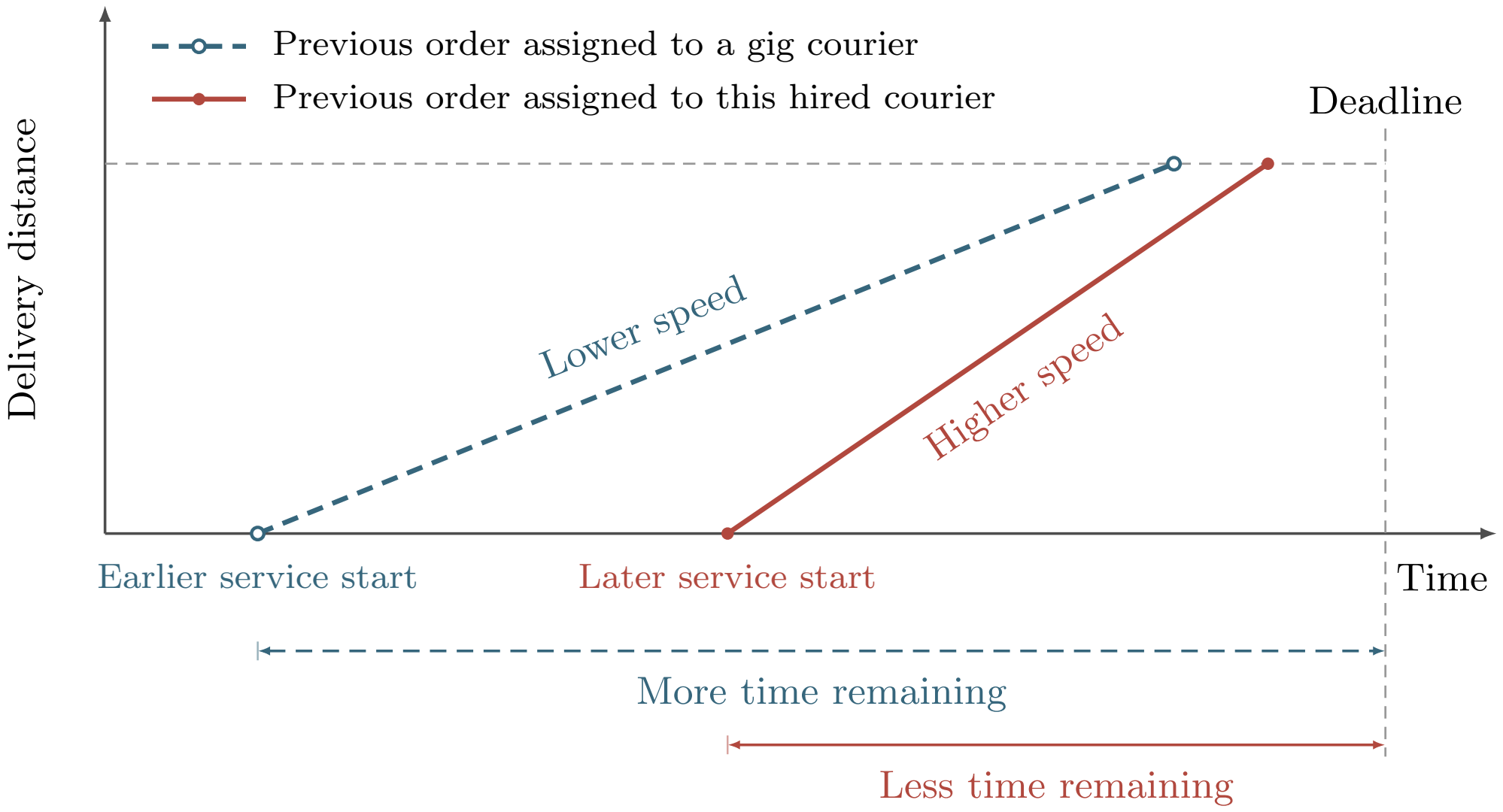

Meeting a delivery deadline does not, by itself, ensure that the courier can deliver the order at an acceptable speed. Assigning an order to a busy hired courier can delay the start of service, leaving less time to cover the same distance before the promised deadline. Figure~\ref{fig:assignment_urgency} illustrates how the preceding assignment affects when a hired courier starts the current order and the speed at which it is delivered. We use \emph{delivery urgency} to describe the resulting pressure on the courier and measure it by the \emph{implied speed}, the average speed required from service start to meet the deadline. Using a hired courier avoids the outsourcing cost but can increase this urgency and postpone the courier's availability for subsequent orders. Using a gig courier preserves hired capacity, but its cost must be justified by the delivery urgency avoided and the value of that capacity for future orders. The urgency avoided depends on the current order and the hired couriers' availability, while the value of hired capacity depends on future demand. The platform must decide when gig service is worthwhile even though assignment to a hired courier is still feasible.

% !TEX root = ../manuscript.tex

Research on meal and same-day delivery has examined courier routing \citep[e.g.,][]{yildiz2019provably}, dynamic pickup and delivery \citep[e.g.,][]{ulmer2021restaurant}, and pricing and demand management \citep[e.g.,][]{Banerjee2025}. Although these studies account for delivery deadlines, they do not model how delivery speed responds to the time remaining before a deadline. We treat delivery speed as endogenous to order assignment and examine how gig capacity can be used to limit delivery urgency. Because speed also determines service duration, the courier's response to urgency affects the capacity available for later orders.

\subsection*{Research Questions}
Order assignment must balance delivery urgency and outsourcing cost while accounting for how current decisions affect future courier availability. We therefore ask the following questions. (i) How should a platform account for delivery urgency when assigning an arriving order? (ii) How can the platform design an assignment policy that accounts for future courier availability and remains practical to implement and tune? (iii) How well can a simple assignment policy perform relative to more computationally demanding alternatives and a benchmark with complete advance information?

\subsection*{Model}
We study a meal delivery platform with a finite hired fleet and orders arriving according to a Poisson process. We formulate dispatch as an infinite-horizon, average-cost Markov decision process embedded at order arrivals. The state records the time remaining until each hired courier becomes available. At each arrival, the platform observes the order's distance and deadline and assigns it either to a gig courier or to a particular hired courier. Gig couriers are available on demand. For hired couriers, we model realized speed as a function of implied speed and fit this function to real-world data from Meituan \citep{INFORMSTSL_Meituan_Challenge_2024}. The objective is to minimize the long-run average cost per order, comprising a speed pressure cost, which increases with implied speed, and an outsourcing cost.

\subsection*{Contributions}
We now summarize our key contributions.
\begin{itemize}
\item We develop a dynamic assignment model in which delivery urgency and service time depend on the platform's assignment decisions. Proposition~\ref{prop:stationary_optimal_exists} establishes the existence of a deterministic stationary optimal policy, providing a foundation for evaluating tractable assignment rules.

\item We propose a threshold policy that assigns an order to the hired courier who becomes available first if the corresponding implied speed does not exceed a scalar threshold, and to a gig courier otherwise. The threshold is chosen offline to balance speed pressure, outsourcing cost, and future courier availability. Lemma~\ref{lem:ergodic_cycle_threshold_c} establishes stability under every threshold, Proposition~\ref{prop:continuity_rho} shows that average cost is continuous in the threshold, and Theorem~\ref{thm:threshold-unimodality} establishes unimodality under shape conditions supported by our numerical experiments. Stability and continuity provide a theoretical basis for selecting the threshold through a one-dimensional simulation search, and the shape conditions, when they hold, support restricting this search to a smaller range. \rev{Under additional assumptions, including having a single hired courier, Proposition~\ref{prop:single_courier} verifies the unimodality of the average cost and shows that a threshold policy is optimal among all dispatch policies.}

\item We develop benchmarks to assess the policy and a queueing approximation to tune it. An offline assignment benchmark with advance information on order times and distances uses column generation to optimize over \emph{courier duties}, sequences of orders served by one hired courier in a single busy period.
An aggregate capacity relaxation gives a lower bound but ignores waiting; a queueing approximation that adds $M/M/c$ waiting to this relaxation identifies a smaller range of thresholds to evaluate by simulation.
\end{itemize}

The numerical experiments show that the myopic hired priority policy, which uses a hired courier whenever feasible, increases cost by up to 9.2\% relative to the best threshold policy. \rev{Where the two policies differ, the threshold policy reduces the speed pressure cost by 37\% on average while increasing outsourcing cost by 11\%.} The threshold policy also comes within 1.4\%, on average, of a lookahead assignment policy that optimizes over a few future arrivals at each dispatch and requires substantially more computation. A simple threshold thus captures much of the benefit of anticipating future courier availability. The queueing approximation reduces threshold evaluations by 62.2\% with a mean cost increase of 0.06\%, and moderate parameter errors have little effect on policy cost. The number of hired couriers serving a delivery zone also changes the appropriate threshold, even when the arrival rate per hired courier is fixed. These findings support calibrating thresholds offline by demand, outsourcing cost, and the number of hired couriers in a zone and storing them in a lookup table for rapid assignment.

\subsection*{Organization of the Paper}
In Section~\ref{sec:literature_review}, we review related work. In Section~\ref{sec:problem_description}, we define the model and establish the existence of a stationary optimal policy. In Section~\ref{sec:assignment_policies}, we develop the online policies and establish the structural properties of the threshold policy. In Section~\ref{sec:benchmarks}, we present the offline benchmark and the capacity relaxation and queueing approximation used to guide threshold selection. We report the numerical experiments in Section~\ref{sec:numerical_experiments} and conclude in Section~\ref{sec:conclusion}. We provide the calibration, proofs, implementation details, and a numerical check of the shape conditions in the appendix.

% !TEX root = ../manuscript.tex
\section{LITERATURE REVIEW}
\label{sec:literature_review}

We review three streams of related work: on-demand delivery operations, hybrid workforce management, and courier workload and safety.

\subsection{On-Demand Delivery Operations}
Research in on-demand delivery examines order assignment jointly with routing, and separately develops dispatch policies for orders that arrive sequentially. \citet{mao2022ondemand} provide an overview of meal delivery platform operations and identify opportunities for research using operational data.

Several studies optimize order assignment together with delivery routes. Under perfect information about order arrivals, \citet{yildiz2019provably} formulate a meal delivery routing problem. \citet{liu2021ontime} integrate travel time predictors into order assignment to improve on-time delivery for a food delivery platform. \citet{liu2023demand} determine driver dispatch and routes as demand arrives over multiple periods. Motivated by food delivery, \citet{wang2026data} study a stochastic vehicle routing problem with deadlines in which routing decisions affect the distribution of travel time. Using Meituan data, \citet{auad2026data} develop a reinforcement learning approach to sequential order assignment and routing under demand uncertainty and courier autonomy.

Related work coordinates assignment with dispatch timing, order consolidation, and demand management. \citet{ulmer2021restaurant} develop a customer assignment policy that can postpone assignments under uncertain order arrivals and restaurant ready times. \citet{zhao2024market} delay driver assignment to thicken the market when food processing times are uncertain, and show that the optimal policy for a single order has a threshold structure. \citet{chen2024courier} compare dedicated dispatch, with one order per trip, and pooled dispatch, with multiple orders per trip. \citet{wang2026dispatchhold} decide which orders to dispatch immediately and which to hold for later consolidation. \citet{hildebrandt2026integrated} integrate order assignment with demand management through restaurant display decisions. These studies examine how delaying assignments, grouping orders, or influencing customer choices can improve delivery operations.

Other studies examine the promised delivery time itself. Faster promises increase demand \citep{cui2024sooner,oblander2026nonlinear}, and promises can be set from predicted delivery-time distributions \citep{salari2022realtime}. We take the promised deadline as given and study how assignment affects the speed required to meet it.

Our analysis also relates to queueing and matching models of on-demand platforms. \citet{bai2019coordinating} and \citet{feng2021way} use queueing models to capture customer waiting on ride-hailing and other on-demand service platforms, and \citet{eom2025batching} show that batching and modified greedy policies are asymptotically optimal in a dynamic matching model. We likewise study a simple policy, establish its structural properties, and use a multiserver queue to guide its calibration.

We study dynamic order assignment with endogenous delivery speed. Whereas \citet{wang2026data} model travel time as a function of route choice, we model delivery speed as a response to the urgency created by assigning an order to a particular courier. \citet{auad2026data} also study dynamic assignment, but their travel time model does not incorporate couriers' speed responses to delivery urgency. Our focus is on designing an assignment policy that uses gig capacity to limit the delivery urgency created when orders wait for busy hired couriers.

\subsection{Hybrid Workforce Management}
Platforms can obtain labor flexibility by combining employees with workers who choose when to participate. Queueing and dynamic models compare employee staffing, flexible labor, and hybrid arrangements under uncertain demand and labor supply \citep{dong2020managing,lobel2024employees}. When workers schedule themselves, pricing and wages shape the capacity a platform can obtain \citep{cachon2017surge,taylor2018ondemand}, and both earnings and behavioral factors drive when gig workers choose to work \citep{allon2023impact}. \citet{benjaafar2022labor} study how labor pool size and wage regulation affect the welfare of these workers. In delivery, \citet{dai2020workforce} plan a workforce that includes crowdsourced drivers, \citet{tao2021dispatch} study dispatch with crowdsourced and in-house drivers, and \citet{qi2018shared} evaluate crowdsourced shared mobility for last-mile delivery. Related models jointly consider labor planning, order assignment, and pricing under uncertainty in demand and crowd availability \citep{fatehi2022crowdsourcing}.

Delivery studies also bring flexible labor into workforce scheduling and online execution. \citet{ulmer2020workforce} schedule a controllable workforce when crowdsourced capacity is uncertain. \citet{behrendt2023prescriptive} select shifts for scheduled couriers in a system that also uses ad hoc couriers, combining simulation optimization for training with a neural network for online solution generation. \citet{arslan2019crowdsourced} use a rolling horizon method to match delivery tasks with ad hoc drivers and dedicated vehicles as information becomes available.

Our model complements this literature by focusing on how the order-level choice between hired and gig service affects delivery urgency and future hired courier availability.

\subsection{Courier Workload and Safety}
Workload can affect how workers perform as well as how long customers wait. Using data from patient transport and cardiothoracic surgery, \citet{kc2009workload} find that workers initially accelerate as system load increases, whereas sustained overwork is associated with lower service rates and quality. In a cardiac intensive care unit, \citet{kc2012econometric} find that patients are more likely to be discharged early when occupancy is high, so service duration responds to capacity pressure. \citet{xu2022workload} identify a related pattern in operational risk: error rates initially decrease with workload but increase once workload becomes high, when employees exhibit quality degradation associated with cognitive multitasking.

Among delivery riders, workload, time pressure, and fatigue are associated with risky riding and crashes \citep{chen2023investigating,zheng2019crash}. These studies establish the behavioral relevance of delivery urgency but do not model how a real-time assignment changes the time available for a particular order.

The closest study on meal delivery safety is \citet{zhang2026reducing}, who analyze how delivery time promises and penalties imposed on platforms or drivers affect driving speed and traffic incidents. Their focus is the design of regulatory penalties and platform incentives. We study order assignment and use implied speed to represent delivery urgency rather than accident risk.

% !TEX root = ../manuscript.tex
\section{MODEL AND DYNAMIC ASSIGNMENT}
\label{sec:problem_description}

Delivery platforms organize operations into small geographic delivery zones \citep{Banerjee2022,carlsson_etal24,carlsson_etal26,wang2025dispatching}. When an order arrives, the platform sets the order's promised delivery deadline using order information, including delivery distance \citep{meituan2025eta}. Before assigning the order, it identifies candidate couriers within the relevant delivery range. For example, Meituan uses each candidate's location and existing orders to estimate pickup and delivery routes before making the assignment. It evaluates candidates using the additional travel distance and potential delays associated with the new order \citep{liang2024meituan}. We use these practical considerations to build our model.

\subsection{Order Arrival Process}

We study the sequence of orders arriving in one delivery zone over an extended period. Each order $k$ has a distance estimate $D_k$ available before courier assignment. DoorDash, for example, uses precomputed travel distances and times to estimate delivery times and select suitable couriers \citep{liang2025travel}. In our model, $D_k$ represents the estimated travel distance required to pick up and deliver the order. Because delivery zones are typically compact and localized, we use this estimate across all candidate couriers, which allows us to focus on the different times when couriers become available.

We assume orders arrive according to a homogeneous Poisson process with rate $\lambda>0$. The distances $D_k$ are independent and identically distributed (i.i.d.), with distribution $F_D$ and compact support $[\check{d},\hat{d}]$, where $0<\check{d}\le\hat{d}<\infty$, and are independent of the arrival process. We write $d_k$ for the realized distance once order $k$ arrives. The platform sets the promised delivery deadline of order $k$ as
\begin{align}
\tau_k = t_k^{\mathrm{arr}} + \frac{d_k}{\check{\mu}},
\end{align}
where $t_k^{\mathrm{arr}}$ is the arrival time and $\check{\mu}$ is the smallest possible implied speed; implied speed is the average speed required from service start to meet the deadline, and we define it formally in Section~\ref{sec:delivery_speed}. Under this rule, the order has $d_k/\check{\mu}$ units of time available from arrival to its deadline.

\subsection{Couriers and Delivery Speed}\label{sec:delivery_speed}

The platform operates with a hybrid workforce comprising hired and gig couriers. Let $\mathcal H=\{1,\ldots,n_H\}$ denote the fixed set of hired couriers considered for orders in the zone, where $n_H\ge1$ is the fleet size. The platform controls their assignments and tracks when each courier is expected to complete the orders already assigned. Gig couriers provide additional outside capacity, so a gig assignment is accepted immediately.

Existing dispatch practice compares couriers using expected delivery times based on the orders already assigned to them. We measure the urgency created by an assignment through its \emph{implied speed}: the average speed required from service start to the promised deadline. Let $x_k^i$ be courier $i$'s residual busy time when order $k$ arrives, that is, the time until the courier completes all orders already assigned to it. If selected, this courier starts the order at $t_k^{\mathrm{start}}=t_k^{\mathrm{arr}}+x_k^i$, and the implied speed is $\mu_k=d_k/(\tau_k-t_k^{\mathrm{start}})=\mu(x_k^i,d_k)$, where $\mu(x,d):=d/(d/\check{\mu}-x)$ for $x<d/\check{\mu}$. A longer residual busy time leaves less time before the fixed deadline and increases implied speed. Gig assignments do not add work to the hired fleet.

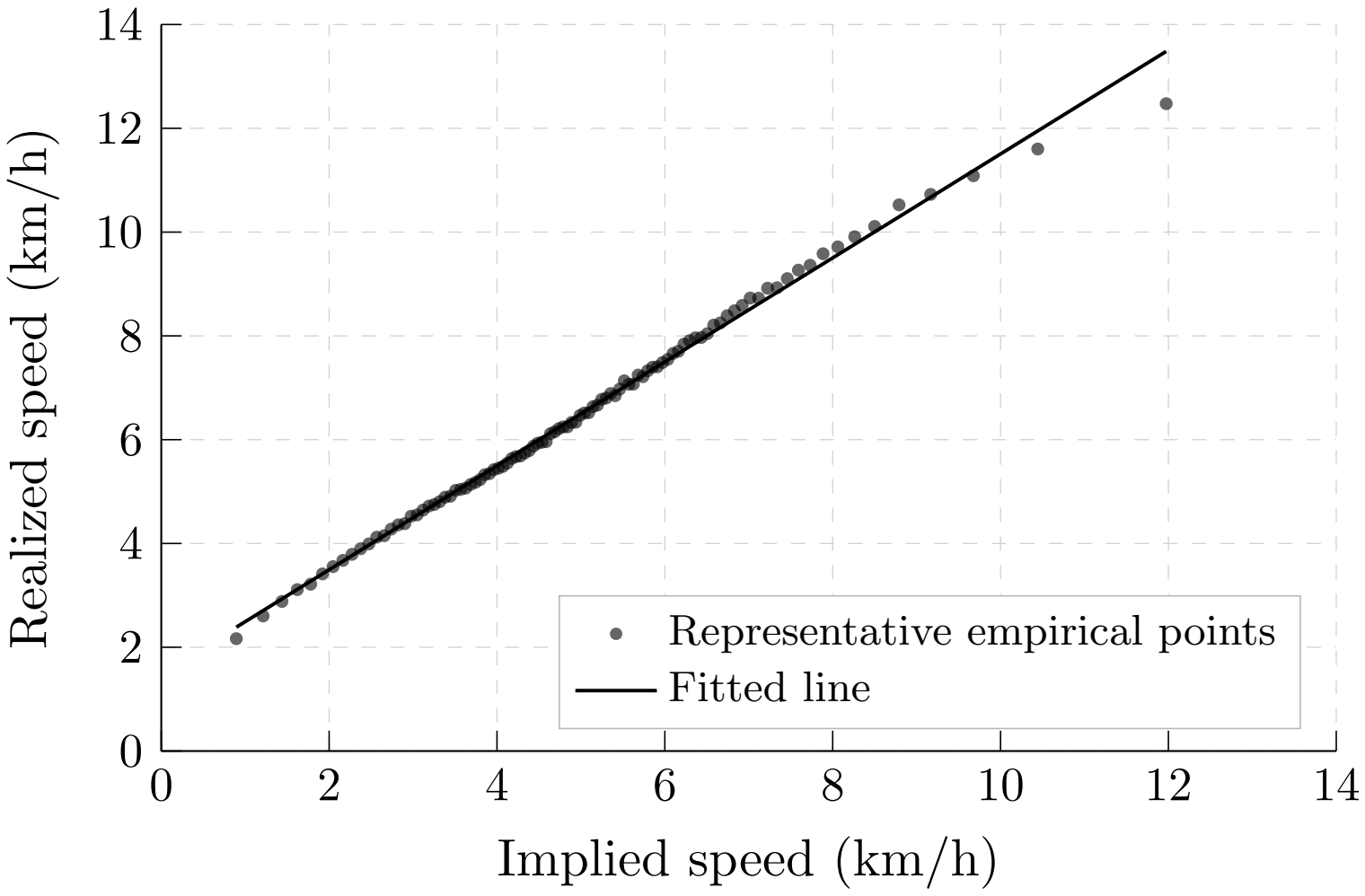
\begin{figure}[h]
    \centering
    \begin{tikzpicture}
    \begin{axis}[
        width=0.62\textwidth,
        height=0.42\textwidth,
        xlabel={Implied speed (km/h)},
        ylabel={Realized speed (km/h)},
        xmin=0,
        xmax=14,
        ymin=0,
        ymax=14,
        xtick={0,2,...,14},
        ytick={0,2,...,14},
        grid=both,
        major grid style={line width=0.25pt, draw=gray!35, dashed},
        minor grid style={line width=0.15pt, draw=gray!20, dashed},
        axis x line*=bottom,
        axis y line*=left,
        tick align=inside,
        tick style={black, line width=0.3pt},
        axis line style={black, line width=0.4pt},
        legend style={
            at={(0.97,0.03)},
            anchor=south east,
            draw=gray!55,
            fill=white,
            line width=0.3pt,
            font=\footnotesize
        },
        legend cell align={left},
        label style={font=\normalsize},
        tick label style={font=\small},
        enlargelimits=false
    ]
    \addplot[
        only marks,
        mark=*,
        mark size=1.15pt,
        draw=black,
        fill=black,
        opacity=0.60
    ]
    table[
        col sep=comma,
        x=implied_speed_median,
        y=realized_speed_median
    ]{TablesAndFigures/implied_realized_binned_median.csv};
    \addlegendentry{Representative empirical points}

    \addplot[
        black,
        solid,
        line width=0.75pt
    ]
    table[
        col sep=comma,
        x=implied_speed,
        y=fitted_realized_speed
    ]{TablesAndFigures/implied_realized_fit_line.csv};
    \addlegendentry{Fitted line}
    \end{axis}
    \end{tikzpicture}
    \caption{Implied and realized delivery speed.}
    \label{fig:implied_real}
\end{figure}

Meituan data \citep{INFORMSTSL_Meituan_Challenge_2024} indicate that realized delivery speed is typically slightly higher than implied speed, as illustrated in Figure~\ref{fig:implied_real}. We represent the realized operating speed of order $k$ by $v(\mu_k)$ and calibrate $v(\cdot)$ using the acceptance time as a proxy for service start, as described in Appendix~\ref{app:data-processing}. We assume that the relationship continues to hold when assignment decisions change implied speed, and we examine changes in its slope in Section~\ref{sec:threshold_numerics}. We also assume that $v(\cdot)$ is continuous, positive, nondecreasing, and \rev{concave} on $[\check{\mu},\hat{\mu}]$, where $\hat{\mu}$ is the maximum permitted implied speed, and that $v(\mu)\ge\mu$ throughout this interval. These conditions also cover nonlinear relationships, such as a maximum speed at or above $\hat{\mu}$; the results do not rely on a linear function.

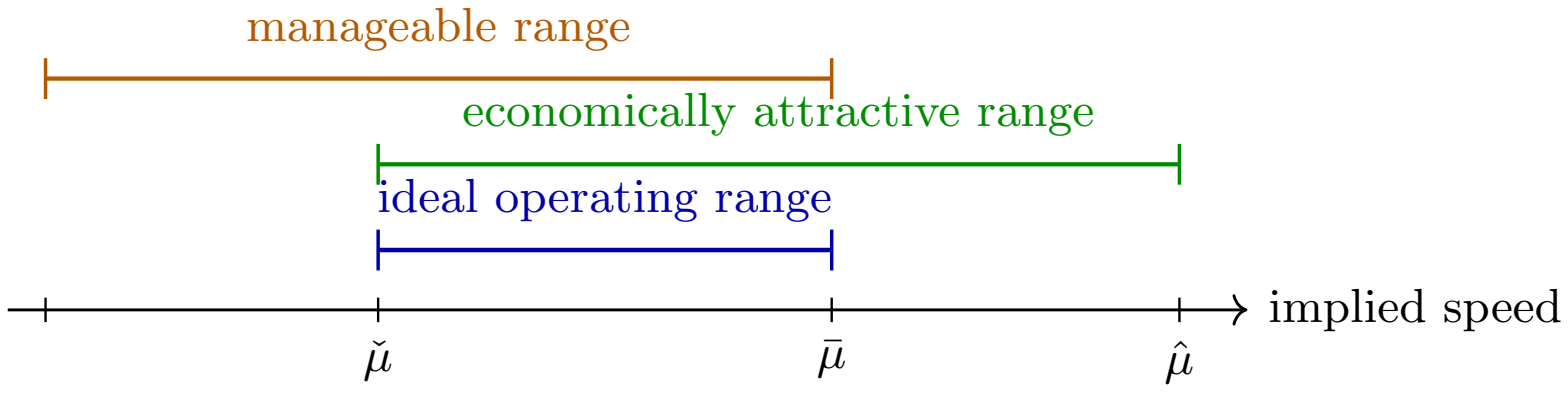
\begin{figure}[h]
    \centering
    \begin{tikzpicture}[x=1.0cm, y=0.9cm, font=\footnotesize]
        \def\mmin{0.6}
        \def\mlow{2.8}
        \def\msafe{5.8}
        \def\mmax{8.1}
        % Axis
        \draw[->, line width=0.55pt]
            (\mmin-0.25, 0) -- (8.55, 0) node[right] {implied speed};
        % Tick marks and speed labels (the lower end of the manageable range is not labeled)
        \draw[line width=0.45pt] (\mmin, 0.09) -- (\mmin, -0.09);
        \foreach \x/\lab in {
            \mlow/{$\check{\mu}$},
            \msafe/{$\bar{\mu}$},
            \mmax/{$\hat{\mu}$}
        }{
            \draw[line width=0.45pt] (\x, 0.09) -- (\x, -0.09);
            \node[below=2pt] at (\x, 0) {\lab};
        }
        % Manageable range [mmin, msafe] — top tier
        \draw[orange!70!black, line width=0.80pt] (\mmin, 1.70) -- (\msafe, 1.70);
        \draw[orange!70!black, line width=0.65pt] (\mmin, 1.55) -- (\mmin, 1.85);
        \draw[orange!70!black, line width=0.65pt] (\msafe, 1.55) -- (\msafe, 1.85);
        \node[above=1.5pt, text=orange!70!black]
            at ({(\mmin+\msafe)/2}, 1.70) {manageable range};
        % Economically attractive range [mlow, mmax] — middle tier
        \draw[green!55!black, line width=0.80pt] (\mlow, 1.07) -- (\mmax, 1.07);
        \draw[green!55!black, line width=0.65pt] (\mlow, 0.92) -- (\mlow, 1.22);
        \draw[green!55!black, line width=0.65pt] (\mmax, 0.92) -- (\mmax, 1.22);
        \node[above=1.5pt, text=green!55!black]
            at ({(\mlow+\mmax)/2}, 1.07) {economically attractive range};
        % Ideal operating range [mlow, msafe] — bottom tier, blue
        \draw[blue!65!black, line width=0.85pt] (\mlow, 0.44) -- (\msafe, 0.44);
        \draw[blue!65!black, line width=0.65pt] (\mlow, 0.29) -- (\mlow, 0.59);
        \draw[blue!65!black, line width=0.65pt] (\msafe, 0.29) -- (\msafe, 0.59);
        \node[above=1.5pt, text=blue!65!black]
            at ({(\mlow+\msafe)/2}, 0.44) {ideal operating range};
    \end{tikzpicture}
    \caption{Implied speed ranges.}
    \label{fig:speed_illustration}
\end{figure}

Figure~\ref{fig:speed_illustration} distinguishes three ranges of implied speed, \rev{set from the Meituan data as described in Appendix~\ref{app:data-processing}}. The \rev{\emph{manageable range}, which contains implied speeds up to $\bar{\mu}$, covers 90\% of the orders in the Meituan data.}
The \emph{economically attractive range}, $[\check{\mu},\hat{\mu}]$, reflects courier earnings; because couriers' income depends on the number of orders completed, we assume they do not drive at speeds below $\check{\mu}$.
The \emph{ideal operating range}, $[\check{\mu},\bar{\mu}]$, is the intersection of these two ranges. It represents the platform's preferred speeds, balancing delivery urgency with earning opportunities.
An order that begins hired service immediately has implied speed $\check{\mu}$; waiting for earlier assignments to finish can increase it toward $\bar{\mu}$ and $\hat{\mu}$. \rev{We assume it is not feasible to assign an order to a hired courier if the implied speed exceeds $\hat{\mu}$.}

\subsection{Assignment and Costs}\label{sec:gig_cost}
The platform assigns each order on arrival, either to a gig courier or to a hired courier. We do not consider delaying assignment as in \citet{wang2026dispatchhold}. An order assigned to a hired courier begins service after that courier completes the work already assigned.

\rev{A gig assignment incurs outsourcing cost $C_{\mathrm{gig}}+\vartheta d_k$, where $C_{\mathrm{gig}}\ge0$ is a fixed outsourcing cost and $\vartheta\ge0$ is an outsourcing cost per kilometer. A hired assignment avoids this cost, but the order may wait for earlier work and face a higher implied speed.} A hired assignment incurs \emph{speed pressure cost} $d_k f(\mu_k)$, where $f$ is continuous, nondecreasing, and \rev{convex} on $[\check{\mu},\hat{\mu}]$, with $f(\check{\mu})=0$.
\rev{This cost captures the risks that a higher implied speed creates. Delivery riders under time pressure ride more aggressively and violate traffic rules more often \citep{christie2019health,dong2021relationships}, and shorter promised delivery times lead drivers to speed and cause more traffic incidents \citep{zhang2026reducing}. Crash risk increases more than proportionally with speed \citep{elvik2013reparameterisation,elvik2019updated}, which motivates the convexity of $f$. The factor $d_k$ reflects that the courier must sustain the implied speed on average over the entire route. Reducing these risks also has monetary value; evidence suggests that consumers who are concerned about rider safety would pay more or wait longer for a delivery with a lower crash risk \citep{kavta2026hidden}, and that riders accept longer routes in exchange for a lower crash risk \citep{kavta2025estimating}. We measure costs in normalized units, so $f$ captures how much outsourcing cost the platform is willing to incur to reduce urgency.}

Let $C_k$ denote the cost of the assignment for order $k$. We evaluate a dispatch policy $\pi$ by its long-run average cost per order \citep{puterman2014markov}:
\begin{equation}
\label{eq:average-cost-per-order}
\rho^\pi
:=
\limsup_{n\to\infty}
\frac{1}{n}
\mathbb E^\pi\!\left[\sum_{k=1}^{n} C_k\right].
\end{equation}
The platform minimizes $\rho^\pi$ over policies that use only information available when each order arrives.

% !TEX root = ../manuscript.tex
\subsection{Dynamic Assignment Model}
\label{sec:dynamic_queueing}
\label{sec:system_dynamics}

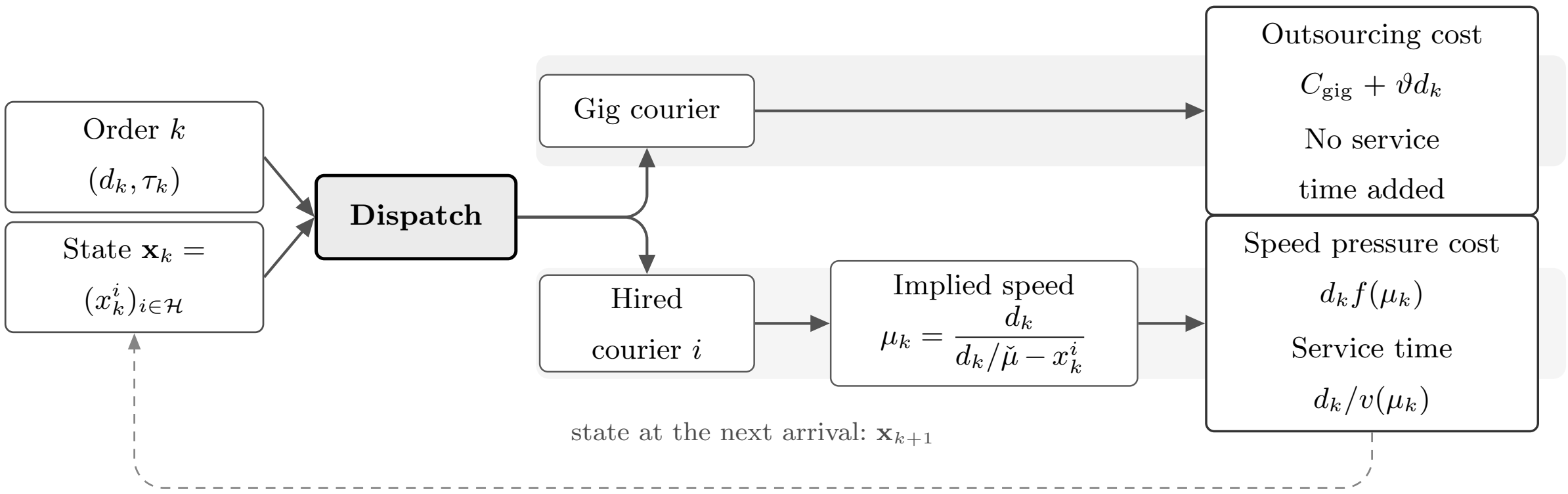
\begin{figure}[H]
    \centering
    \resizebox{0.96\textwidth}{!}{%
    \begin{tikzpicture}[
        x=1cm,
        y=1cm,
        font=\footnotesize,
        ionode/.style={
            draw=black!70,
            fill=white,
            line width=0.55pt,
            rounded corners=2.5pt,
            align=center,
            inner xsep=7pt,
            inner ysep=5pt,
            minimum height=0.82cm
        },
        decisionnode/.style={
            draw=black,
            fill=black!8,
            line width=1.0pt,
            rounded corners=2.5pt,
            align=center,
            inner xsep=8pt,
            inner ysep=6pt,
            minimum height=0.9cm,
            font=\footnotesize\bfseries
        },
        stepnode/.style={
            draw=black!65,
            fill=white,
            line width=0.5pt,
            rounded corners=2.5pt,
            align=center,
            inner xsep=6pt,
            inner ysep=4pt,
            minimum height=0.78cm
        },
        resultnode/.style={
            draw=black!80,
            fill=white,
            line width=0.7pt,
            rounded corners=2.5pt,
            align=center,
            inner xsep=7pt,
            inner ysep=5pt,
            minimum width=3.5cm,
            minimum height=1.15cm
        },
        arrow/.style={
            -{Triangle[length=6pt,width=5pt]},
            line width=0.85pt,
            draw=black!68,
            rounded corners=7pt
        },
        feedback/.style={
            -{Triangle[length=5pt,width=3.8pt]},
            dashed,
            dash pattern=on 3pt off 2.4pt,
            line width=0.55pt,
            draw=black!48,
            rounded corners=9pt
        }
    ]
        \fill[black!5, rounded corners=4pt] (4.35,0.55) rectangle (15.5,1.75);
        \fill[blue!4!black!4, rounded corners=4pt] (4.35,-1.75) rectangle (15.5,-0.55);

        \node[ionode, text width=2.3cm] (order) at (0,0.65)
            {Order \(k\)\\ \((d_k,\tau_k)\)};
        \node[ionode, text width=2.3cm] (state) at (0,-0.65)
            {State \(\mathbf{x}_k=(x_k^i)_{i\in\mathcal H}\)};
        \node[decisionnode, text width=1.6cm] (decision) at (3.05,0)
            {Dispatch};

        \node[stepnode, text width=1.9cm] (gig) at (5.55,1.15)
            {Gig courier};
        \node[resultnode, text width=3.1cm] (gigeffect) at (13.4,1.15)
            {Outsourcing cost\\ \(C_{\mathrm{gig}}+\vartheta d_k\)\\[0.5mm]
             \footnotesize No service time added};

        \node[stepnode, text width=1.9cm] (hired) at (5.55,-1.15)
            {Hired courier \(i\)};
        \node[stepnode, text width=2.9cm] (urgency) at (9.2,-1.15)
            {Implied speed\\ \(\mu_k=\dfrac{d_k}{d_k/\check{\mu}-x_k^i}\)};
        \node[resultnode, text width=3.1cm] (hiredeffect) at (13.4,-1.15)
            {Speed pressure cost\\ \(d_k f(\mu_k)\)\\[0.5mm]
             \footnotesize Service time \(d_k/v(\mu_k)\)};

        \draw[arrow] (order.east) -- (decision.west);
        \draw[arrow] (state.east) -- (decision.west);
        \draw[arrow] (decision.east) -| (gig.south);
        \draw[arrow] (gig.east) -- (gigeffect.west);
        \draw[arrow] (decision.east) -| (hired.north);
        \draw[arrow] (hired.east) -- (urgency.west);
        \draw[arrow] (urgency.east) -- (hiredeffect.west);
        \draw[feedback] (hiredeffect.south) -- ++(0,-0.6) -| (state.south);
        \node[font=\scriptsize, text=black!70] at (6.7,-2.35) {state at the next arrival: $\mathbf{x}_{k+1}$};
    \end{tikzpicture}
    }%
    \caption{Order assignment and state transition.}
    \label{fig:decision_chain}
\end{figure}

Figure~\ref{fig:decision_chain} summarizes how an assignment determines the current cost and the hired couriers' future availability. We formulate these decisions as an average-cost Markov decision process embedded at order arrivals and establish the existence of a stationary optimal policy.

Each courier's residual busy time decreases continuously between order arrivals. Let \(\mathbf{X}_k\) denote the random vector of residual busy times immediately before order \(k\) is dispatched, and let \(\mathbf{x}_k=(x_k^i)_{i\in\mathcal H}\) denote its realization.

\paragraph{State, action, and feasibility.}
We write a state as $\mathbf{x}=(x^i)_{i\in\mathcal H}\in\mathbb R_+^{n_H}$, where $x^i$ is courier $i$'s residual busy time. If an order of distance $d$ is assigned to a courier with residual busy time $x$, its implied speed is $\mu(x,d)$ from Section~\ref{sec:delivery_speed} and its service time is $S(x,d):=d/v(\mu(x,d))$. For $u\in[\check{\mu},\hat{\mu}]$, let $b_u(d):=d/\check{\mu}-d/u$ be the largest residual busy time for which this implied speed does not exceed $u$. The feasible action set at order $k$ is
\[
\mathcal{A}(\mathbf{x}_k,d_k)
\;=\;
\{0\}\ \cup\
\bigl\{\,i\in\mathcal H:\ x_k^i \le b_{\hat{\mu}}(d_k)\,\bigr\},
\]
where action $0$ represents assigning the order to a gig courier.
\paragraph{One-stage cost and state transition.}
For state $\mathbf{x}$, order distance $d$, and action $a\in\mathcal{A}(\mathbf{x},d)$, the one-stage cost is
\[
\operatorname{cost}(\mathbf{x},d,a)\;=\;
\begin{cases}
C_{\mathrm{gig}}+\vartheta d, & \text{if } a=0,\\[1mm]
d\,f\!\bigl(\mu(x^{i},d)\bigr), & \text{if } a=i\in\mathcal H,
\end{cases}
\]
so that $C_k=\operatorname{cost}(\mathbf{x}_k,d_k,a_k)$ for the action $a_k$ taken at order $k$.

Because orders arrive according to a Poisson process, the time $Y_k$ between the arrivals of orders $k$ and $k+1$ satisfies $Y_k\sim\mathrm{Exp}(\lambda)$ and is independent of $(\mathbf{X}_k,D_k)$ and the current action. The next state is $\mathbf{X}_{k+1}=\Phi(\mathbf{X}_k,D_k,a_k,Y_k)$, where, for elapsed time $t\ge0$, the transition map $\Phi$ has components
\[
\Phi^i(\mathbf{x},d,a,t)\;=\;
\begin{cases}
\bigl(x^{i}+S(x^{i},d)-t\bigr)^+, & \text{if } a=i,\\[1mm]
\bigl(x^i-t\bigr)^+, & \text{otherwise},
\end{cases}
\qquad i\in\mathcal H.
\]

\paragraph{Average-cost optimality equation.}
With average cost \(\rho\) and relative value function \(h\), the dynamic program at order arrivals satisfies the following average-cost optimality equation:
\begin{equation}
\label{eq:acoe}
\rho+h(\mathbf{x})
\;=\;
\mathbb{E}_{D}\!\left[
\min_{a\in\mathcal{A}(\mathbf{x},D)}
\left\{
\operatorname{cost}(\mathbf{x},D,a)
+
\mathbb{E}_{Y}\!\left[
h\!\bigl(\Phi(\mathbf{x},D,a,Y)\bigr)
\right]
\right\}
\right],
\qquad \mathbf{x}\in\mathcal X.
\end{equation}
Here, \(D\sim F_D\) is the distance of the arriving order, \(Y\sim\mathrm{Exp}(\lambda)\) is the time until the next arrival, and \(\mathcal X\subseteq\mathbb R_+^{n_H}\) denotes the set of states reachable from the empty state \(\mathbf{0}\), in which all hired couriers are idle, under feasible dispatch policies. When \(a=i\), courier \(i\)'s residual busy time affects the one-stage cost through \(f(\mu(x^i,D))\) and the next state through the service time \(S(x^i,D)\). The assignment therefore changes both the speed pressure cost of the arriving order and the courier's availability at subsequent arrivals. This dependence makes the relative value function and the optimal policy difficult to characterize in closed form. We first establish that a stationary optimal policy exists; in Section~\ref{sec:assignment_policies}, we then develop tractable assignment policies that do not require an explicit solution of the optimality equation.

\begin{proposition}[Existence of a stationary optimal policy]
\label{prop:stationary_optimal_exists}
The dispatch problem admits a deterministic stationary optimal policy $\pi^*$ with average cost $\rho^*$. There exists a bounded measurable relative value function $h:\mathcal X\to\mathbb R$ such that $(\rho^*,h)$ satisfies the average-cost optimality equation~\eqref{eq:acoe}.
\end{proposition}

\proof{Proof Sketch}
Because realized speed is at least implied speed, every order assigned to a hired courier is completed by its deadline, which keeps every courier's residual busy time uniformly bounded. A sufficiently long interarrival time therefore returns the system to the empty state with a probability uniformly bounded away from zero. This property makes the Bellman operator a contraction with respect to the span seminorm. With bounded one-stage costs and finitely many actions, the optimality equation admits a bounded solution whose minimizing actions define a deterministic stationary optimal policy. We defer the full proof to Appendix~\ref{app:proof-stationary-policy}. \Halmos
\endproof

% !TEX root = ../manuscript.tex
\section{ASSIGNMENT POLICIES}
\label{sec:assignment_policies}

In this section, we develop three policies that assign each order on arrival using the state defined in Section~\ref{sec:system_dynamics}. Roughly speaking, the myopic hired priority policy assigns every order to a hired courier whenever this is feasible. The threshold policy does so only if the resulting implied speed does not exceed a threshold selected offline, and assigns the order to a gig courier otherwise. The lookahead assignment policy chooses between these two options by optimizing over the current order and a few subsequent arrivals. We define the policies in this order in Sections~\ref{sec:myopic_policy} to~\ref{sec:lookahead_policy}, and we also establish the structural properties of the threshold policy in Section~\ref{sec:threshold_policy}.

All three policies select a hired courier in the same way. If an order is assigned to a hired courier, then it goes to the courier with the shortest residual busy time, following the least workload rule for parallel servers \citep{moyal2022stability}. For state $\mathbf{x}$, let $i^*(\mathbf{x})\in\arg\min_{i\in\mathcal H}x^i$ denote this courier, and let $x^*(\mathbf{x}):=x^{i^*(\mathbf{x})}$ be its residual busy time. The policies therefore differ only in when they assign the arriving order to courier $i^*(\mathbf{x})$ rather than to a gig courier. They express this choice through the implied speed $\mu(x^*(\mathbf{x}),d)$ and the longest wait $b_u(d)$ under threshold $u$ from Section~\ref{sec:system_dynamics}.

\subsection{Myopic Hired Priority Policy}
\label{sec:myopic_policy}
The stationary \emph{myopic hired priority} policy, denoted by \(\pi_0\), assigns each order to courier \(i^*(\mathbf{x})\) whenever this assignment is feasible and to a gig courier otherwise:
\[
\pi_0(\mathbf{x},d)
=
\begin{cases}
i^*(\mathbf{x}), & \text{if }x^*(\mathbf{x})\le b_{\hat{\mu}}(d),\\
0, & \text{otherwise},
\end{cases}
\]
where action \(0\) denotes assignment to a gig courier. Because \(i^*(\mathbf{x})\) has the smallest residual busy time, the order cannot feasibly be assigned to any hired courier when \(x^*(\mathbf{x})>b_{\hat{\mu}}(d)\). The policy therefore checks only whether the current assignment is feasible and does not account for how the additional service time affects later orders.

The policy requires no parameter tuning, and its real-time computation consists of finding \(i^*(\mathbf{x})\) and evaluating one feasibility condition.

\subsection{Threshold Policy}
\label{sec:threshold_policy}
The myopic hired priority policy assigns every feasible order to a hired courier, regardless of the implied speed required. Although this rule outsources an order only when no hired assignment is feasible, it may incur high speed pressure costs and delay the selected courier's availability for subsequent arrivals. We therefore impose a threshold on implied speed and select it to minimize long-run average cost.

Formally, consider a family of stationary policies indexed by \(u\in[\check{\mu},\hat{\mu}]\), where \(u\) is the highest implied speed at which an order is assigned to a hired courier. The \emph{threshold policy} \(\pi^u\) is
\[
\pi^u(\mathbf{x},d)
=
\begin{cases}
i^*(\mathbf{x}), & \text{if }x^*(\mathbf{x})\le b_u(d),\\
0, & \text{otherwise}.
\end{cases}
\]
The condition for assigning the order to a hired courier is equivalent to \(\mu(x^*(\mathbf{x}),d)\le u\). Thus, a smaller \(u\) tightens the condition for assigning an order to a hired courier, whereas a larger \(u\) allows hired assignments with greater speed pressure.

The threshold is imposed on implied speed rather than directly on waiting time. Since $b_u(d)=d(1/\check{\mu}-1/u)$, longer orders permit more waiting under the same threshold. Thus, one threshold applies to the implied speed of every order, while the longest wait varies with distance. At $u=\hat{\mu}$, the policy coincides with the myopic hired priority policy.

The threshold is selected offline. For each case, that is, each combination of arrival rate, fixed outsourcing cost, and fleet size, the platform can evaluate candidate thresholds on the same simulated order sequences and retain the one with the lowest estimated average cost; Algorithm~\ref{alg:threshold-search} gives the procedure. The selected thresholds can be stored in a lookup table indexed by these three parameters. Online dispatch then requires only a lookup, identification of $i^*(\mathbf{x})$, and the comparison $x^*(\mathbf{x})\le b_u(d)$. In Section~\ref{sec:mmc_queueing_relaxation}, we develop a queueing approximation to narrow the offline search.

The offline search compares estimated long-run average costs over a finite grid of thresholds. We first establish two properties that support this procedure. Stability, together with bounded one-stage costs, ensures that the long-run average cost exists for every threshold. Continuity ensures that a sufficiently fine grid attains nearly the minimum cost. We then give sufficient conditions for unimodality. When these conditions hold, unimodality rules out separated minimizing regions, which supports restricting the search to a neighborhood of a well-chosen initial threshold, such as the one constructed in Section~\ref{sec:mmc_queueing_relaxation}. \rev{Finally, when a zone has a single hired courier, every order has the same distance, and realized speed satisfies an upper bound, we show that unimodality follows from the convexity of \(f\) and the concavity of \(v\), and that a threshold policy is optimal.}

\begin{lemma}[Stability under a threshold policy]
\label{lem:ergodic_cycle_threshold_c}
Starting from the empty state, the state process observed at order arrivals under threshold policy \(\pi^u\) evolves on the compact set \([0,\hat{x}]^{n_H}\), where \(\hat{x}:=\hat{d}/\check{\mu}\). Moreover, for every state \(\mathbf{x}\in[0,\hat{x}]^{n_H}\), \(\mathbb P_{\mathbf{x}}(\mathbf{X}_{k+1}=\mathbf{0})\ge\varepsilon\), where \(\varepsilon:=e^{-\lambda \hat{x}}>0\). Consequently, the process is positive Harris recurrent and aperiodic, and the expected number of arrivals until it returns to the empty state is at most \(1/\varepsilon\).
\end{lemma}

\proof{Proof Sketch}
Because realized speed is at least implied speed, every order assigned to a hired courier is completed by its deadline, at most \(\hat{x}\) time units after its arrival. Residual busy times therefore never exceed \(\hat{x}\). An interarrival time of at least \(\hat{x}\) returns the system to the empty state with probability \(\varepsilon>0\), giving a geometric bound on the return time. We defer the full proof to Appendix~\ref{app:proof-threshold-stability}. \Halmos
\endproof

Thus, the long-run average cost is well defined under every threshold. We next examine how this cost varies with \(u\). The following proposition shows that nearby thresholds have nearby average costs.

\begin{proposition}[Continuity of the threshold cost]
\label{prop:continuity_rho}
Assume that the distance distribution \(F_D\) is atomless. The long-run average cost \(\rho(u):=\rho^{\pi^u}\) is continuous in \(u\) on \([\check{\mu},\hat{\mu}]\).
\end{proposition}

\proof{Proof Sketch}
Compare nearby thresholds using the same arrivals and order distances. When a hired courier is idle, the implied speed equals \(\check{\mu}\), so every threshold \(u\in[\check{\mu},\hat{\mu}]\) assigns the order to a hired courier. Otherwise, implied speed is strictly monotone in order distance among the distances for which the hired assignment is feasible, so the atomless distribution \(F_D\) implies that it equals \(u\) with probability zero. Thus, over any fixed number of orders, sufficiently small threshold changes leave assignments unchanged almost surely. Bounded costs then give continuity of the expected average cost over these orders. By Lemma~\ref{lem:ergodic_cycle_threshold_c}, these finite-horizon costs approximate the long-run cost uniformly over thresholds, so \(\rho(u)\) is continuous. We defer the full proof to Appendix~\ref{app:proof-threshold-continuity}. \Halmos
\endproof

Having established stability and continuity, we turn to the shape of the cost function. At a given state, raising \(u\) lets hired couriers take orders at higher implied speeds, which shifts orders from gig to hired couriers. This shift reduces both the fixed and the distance components of outsourcing cost but increases the speed pressure cost incurred by hired couriers. However, additional hired assignments also change later states, so this immediate effect does not determine how long-run quantities respond to \(u\). We separate the long-run cost as follows.

Under \(\pi^u\), let \(p(u)\) be the long-run fraction of orders assigned to hired couriers, and let \(A(u)\) be the long-run average cost per order excluding fixed outsourcing costs. Both limits exist by Lemma~\ref{lem:ergodic_cycle_threshold_c}. The average cost is therefore \(\rho(u)=A(u)+C_{\mathrm{gig}}(1-p(u))\). The second term is the expected fixed outsourcing cost per order, which decreases as the fraction assigned to hired couriers increases.

\begin{assumption}[Shape conditions for the threshold cost]
\label{ass:threshold-unimodality}
For fixed \(C_{\mathrm{gig}}\), the following conditions hold:
\noindent\textup{(i)} \(A(u)\) has a unique minimizer \(u_A\), is nonincreasing on \([\check{\mu},u_A]\), and convex on \([u_A,\hat{\mu}]\).
\par\noindent\textup{(ii)} \(p(u)\) is nondecreasing on \([\check{\mu},\hat{\mu}]\) and concave on \([u_A,\hat{\mu}]\).
\end{assumption}

These conditions have a simple interpretation. Raising an already high threshold brings in fewer additional orders, which makes \(p\) concave. An order added near threshold \(u\) costs about \(f(u)\) per kilometer rather than the outsourcing cost \(\vartheta\) per kilometer, so \(A\) decreases while \(f(u)<\vartheta\) and increases once \(f(u)\) exceeds \(\vartheta\). We examine these shape conditions in Appendix~\ref{app:threshold-shape} using simulated curves and estimates of simulation error. A cost function is unimodal if it is nonincreasing up to a nonempty interval of minimizers and nondecreasing thereafter.

\begin{theorem}[Unimodality of the threshold cost]
\label{thm:threshold-unimodality}
Suppose that the distance distribution is atomless and Assumption~\ref{ass:threshold-unimodality} holds. Then \(\rho(u)\) is unimodal on \([\check{\mu},\hat{\mu}]\).
\end{theorem}

\proof{Proof Sketch}
Assumption~\ref{ass:threshold-unimodality} makes \(\rho\) nonincreasing on \([\check{\mu},u_A]\) and convex on \([u_A,\hat{\mu}]\), with no minimizer below \(u_A\). By continuity, \(\rho\) is therefore unimodal. We defer the full proof to Appendix~\ref{app:proof-threshold-unimodality}. \Halmos
\endproof

\rev{Assumption~\ref{ass:threshold-unimodality} places conditions on the long-run quantities \(A(u)\) and \(p(u)\), rather than on the model primitives. To relate the shape of \(\rho(u)\) to the primitives, we consider a zone with a single hired courier in which every order has the same distance. In this case, \(p(u)\) and \(\rho(u)\) can be computed in closed form, and the following proposition shows that the shape of \(\rho(u)\) is determined by the shapes of \(f\) and \(v\), and that a threshold policy is optimal. The proposition also requires \(1/v(\mu)\ge1/\mu-1/\hat{\mu}\). This condition holds whenever realized speed exceeds implied speed by at most \(\check{\mu}^2/(\hat{\mu}-\check{\mu})\). Under the calibration in Section~\ref{sec:numerical_experiments}, the difference between realized and implied speed in the Meituan data (Figure~\ref{fig:implied_real}) is less than half of this bound.}

\begin{proposition}[Threshold cost with a single hired courier]
\label{prop:single_courier}
\rev{Suppose that \(n_H=1\), every order has the same distance \(d\), and \(1/v(\mu)\ge1/\mu-1/\hat{\mu}\) for all \(\mu\in[\check{\mu},\hat{\mu}]\). Then the following hold:}
\par\noindent\rev{\textup{(i)} \(p(u)\) is strictly increasing and \(\rho(u)\) is unimodal on \([\check{\mu},\hat{\mu}]\).}
\par\noindent\rev{\textup{(ii)} A threshold policy is optimal among all dispatch policies, \(\min_{u\in[\check{\mu},\hat{\mu}]}\rho(u)=\rho^*\).}
\end{proposition}

\proof{Proof Sketch}
\rev{The condition on \(v\) ensures that the courier's residual busy time immediately after an assignment is at least \(b_{\hat{\mu}}(d)\), so orders that arrive before it decreases to \(b_u(d)\) are assigned to gig couriers. By the memoryless property of the arrival process, the system regenerates each time the residual busy time decreases to \(b_u(d)\), and the renewal reward theorem gives \(p(u)\) and \(\rho(u)\) in closed form. The derivative of \(\rho\) has the same sign as the difference between a function of the threshold and the outsourcing cost \(C_{\mathrm{gig}}+\vartheta d\), and this function is nondecreasing because \(f\) is convex and \(v\) is concave. For part (ii), we take the relative value function from Proposition~\ref{prop:stationary_optimal_exists} and show that, for some threshold \(u\), assigning the order to the courier attains the minimum in~\eqref{eq:acoe} whenever the resulting implied speed does not exceed \(u\), and assigning it to a gig courier attains the minimum otherwise. The threshold policy \(\pi^u\) therefore satisfies the optimality equation. We defer the full proof to Appendix~\ref{app:proof-single-courier}.} \Halmos
\endproof

\subsection{Lookahead Assignment Policy}
\label{sec:lookahead_policy}
The preceding policies prescribe the current assignment without explicitly optimizing decisions for future orders. As a more computationally intensive comparison, we consider a lookahead assignment policy. At each arrival, the policy solves a truncated stochastic dynamic program over the current order and the following \(L-1\) arrivals, implements only the current assignment, and solves the problem again when the next order arrives \citep{puterman2014markov}. For state \(\mathbf{x}\) and distance \(d\), define the candidate set
\[
\mathcal B(\mathbf{x},d)
:=
\begin{cases}
\{0,i^*(\mathbf{x})\}, & \text{if }x^*(\mathbf{x})\le b_{\hat{\mu}}(d),\\
\{0\}, & \text{otherwise}.
\end{cases}
\]

Let \(V_0(\mathbf{x})=0\). For \(\ell=1,\ldots,L\), define the expected cost over the next \(\ell\) arrivals recursively by
\[
V_\ell(\mathbf{x})
=
\mathbb E_D
\left[
\min_{a\in\mathcal B(\mathbf{x},D)}
\left\{
\operatorname{cost}(\mathbf{x},D,a)
+
\mathbb E_Y\!\left[V_{\ell-1}\bigl(\Phi(\mathbf{x},D,a,Y)\bigr)\right]
\right\}
\right].
\]
The lookahead assignment policy for the current order is
\[
\pi^L(\mathbf{x},d)
\in
\arg\min_{a\in\mathcal B(\mathbf{x},d)}
\left\{
\operatorname{cost}(\mathbf{x},d,a)
+
\mathbb E_Y\!\left[V_{L-1}\bigl(\Phi(\mathbf{x},d,a,Y)\bigr)\right]
\right\}.
\]
Thus, each future order creates a new decision node after its distance and the updated state are observed.

We estimate the expectations by Monte Carlo sampling, as described in Appendix~\ref{app:lookahead-implementation}.

% !TEX root = ../manuscript.tex
\section{BENCHMARKS AND QUEUEING APPROXIMATION}
\label{sec:benchmarks}

We first construct an offline benchmark to assess the value of complete advance information and flexible assignment, that is, the freedom to assign an order to any hired courier rather than to the one who becomes available first. We then start from an aggregate capacity relaxation, which ignores waiting, and add queueing delay to guide the simulation search for a threshold.

% !TEX root = ../manuscript.tex
\subsection{Offline Assignment Benchmark}
\label{sec:offline_assignment_benchmark}

Proposition~\ref{prop:stationary_optimal_exists} establishes the existence of a stationary optimal policy, but does not yield a tractable way to compute it. To assess how much improvement over the proposed online policies may remain, we use a finite-horizon offline benchmark that has access to all order arrivals, distances, and deadlines over \([0,T]\) before dispatch and therefore cannot be implemented in real time. Within this benchmark, let \(\mathcal K_T:=\{k:t_k\in[0,T]\}\) denote the finite set of realized orders, indexed by arrival time, where \(t_k:=t_k^{\mathrm{arr}}\). All hired couriers are idle at the beginning of the window. Let \(\bar T:=\max_{k\in\mathcal K_T}\tau_k\) denote the latest deadline. Under the same deadline and assignment feasibility rules as in the online model, each order is assigned either to a gig courier or to a specific hired courier.

We formulate the offline benchmark as a set partitioning model and use column generation (CG) to construct its assignment columns. A column containing all assignments of one courier over \([0,\bar T]\) would require the pricing problem to generate the entire assignment sequence at once. We instead divide a courier's assignments whenever the courier returns to the idle state. The orders served during each continuous busy period form a \emph{courier duty}. Compatible courier duties can then be combined across idle periods to represent the courier's assignments over \([0,\bar T]\). This decomposition follows the approach of \citet{jacquillat2024subpath}.

Formally, a courier duty \(r\) is a sequence of orders, listed in arrival order, that one hired courier serves back to back during a single busy period. Because a duty is a single busy period, the courier starts the first order as soon as it arrives and starts each later order as soon as the previous one is completed. Order \(k\) in \(r\) therefore waits some time \(w_k\ge0\) before service and is delivered at implied speed \(\mu(w_k,d_k)\) with service time \(S(w_k,d_k)\), as defined in Section~\ref{sec:system_dynamics}. The duty is feasible if each later order arrives before the previous one is completed and \(w_k\le b_{\hat{\mu}}(d_k)\) for every order. Let \(s_r\) and \(e_r\) denote the start and end times of duty \(r\), and let \(c_r=\sum_{k\in r}d_kf(\mu(w_k,d_k))\) denote its cost.

Let \(\mathcal R^{\mathrm{all}}\) denote the set of all feasible courier duties. For courier duty \(r\), let \(a_{kr}=1\) if order \(k\) is included in \(r\) and \(a_{kr}=0\) otherwise. The decision variable \(y_r\) equals one if courier duty \(r\) is selected, and \(g_k\) equals one if order \(k\) is assigned to a gig courier. The integer offline assignment problem can be written as:
\begin{mini!}[2]
{\mathbf{y},\mathbf{g}}
{\sum_{r\in\mathcal{R}^{\mathrm{all}}}c_r y_r + \sum_{k\in\mathcal{K}_T}(C_{\mathrm{gig}}+\vartheta d_k) g_k}
{\label{formulation:offline_assignment}}
{}
\addConstraint
{\sum_{r\in\mathcal{R}^{\mathrm{all}}} a_{kr}y_r + g_k}
{=1 \label{offline_cover}}{~ \quad\forall k\in\mathcal{K}_T}
\addConstraint
{\sum_{r\in\mathcal{R}^{\mathrm{all}}:\, t\in[s_r,e_r)} y_r}
{\leq n_H \label{offline_time_capacity}}{~ \quad\forall t\in[0,\bar T]}
\addConstraint
{y_r}
{\in \{0,1\}}{~ \quad\forall r\in\mathcal{R}^{\mathrm{all}}}
\addConstraint
{g_k}
{\in \{0,1\}}{~ \quad\forall k\in\mathcal{K}_T} .
\end{mini!}
Constraint~\eqref{offline_cover} assigns each order exactly once, either through a selected courier duty or to a gig courier. Constraint~\eqref{offline_time_capacity} enforces the capacity of hired couriers at every time: no more than \(n_H\) courier duties may be active simultaneously. Given an integer solution, the selected courier duties can be assigned to individual hired couriers by ordering their active intervals \([s_r,e_r)\). A courier can perform courier duty \(r\) followed by courier duty \(r'\) whenever \(e_r\le s_{r'}\), and the time capacity constraint guarantees that the selected courier duties can be arranged on at most \(n_H\) hired couriers. The formulation minimizes total cost over the realized order set. For comparison with the online policies, we divide its objective by \(|\mathcal K_T|\) and report average cost per order.

The set \(\mathcal R^{\mathrm{all}}\) is too large to enumerate directly. We therefore solve its LP relaxation by column generation, which iterates between a restricted master problem over a subset of courier duties and a pricing problem that generates duties with negative reduced cost. Proposition~\ref{prop:single-courier-integrality} shows that, with one hired courier and a fixed finite courier duty set, the LP relaxation of the restricted master problem is integral. Proposition~\ref{prop:offline-complexity-hierarchy} establishes NP-hardness for the extension with arbitrary deadlines, which need not follow the rule \(\tau_k=t_k+d_k/\check{\mu}\). We present these results in Appendix~\ref{app:duty_column_generation}, together with the column generation algorithm and its computational tests.

% !TEX root = ../manuscript.tex
\subsection{Capacity Relaxation and Queueing Approximation}
\label{sec:clairvoyant_lb}
\label{sec:mmc_queueing_relaxation}
\label{sec:apprx_que}

The threshold search evaluates the dynamic system repeatedly. To identify a useful search region at lower computational cost, we first replace state-dependent assignments by their average allocation across orders and then account for the waiting that this allocation generates.

For distance $d$, let $\alpha(d,\cdot)$ be a measure on $[\check{\mu},\hat{\mu}]$ whose mass on any set of implied speeds is the fraction of orders with distance $d$ assigned to hired couriers at implied speeds in that set. This allocation $\alpha$ is the decision variable. Its total mass $\alpha(d,[\check{\mu},\hat{\mu}])$ is the fraction of orders with distance $d$ assigned to hired couriers, and $p_h(\alpha):=\mathbb E_D[\alpha(D,[\check{\mu},\hat{\mu}])]$ is this fraction across all distances. Each hired assignment with implied speed $\mu$ incurs cost $df(\mu)$ and requires service time $d/v(\mu)$, so the expected hired service time per arriving order is
\[
m(\alpha):=\mathbb E_D\!\left[\int_{\check{\mu}}^{\hat{\mu}}\frac{D}{v(\mu)}\,\alpha(D,\mathrm d\mu)\right].
\]
The remaining orders incur the outsourcing cost, so the expected cost per order is
\begin{equation}
J(\alpha):=
\mathbb E_D\!\left[
\int_{\check{\mu}}^{\hat{\mu}} Df(\mu)\,\alpha(D,\mathrm d\mu)
+\bigl(1-\alpha(D,[\check{\mu},\hat{\mu}])\bigr)(C_{\mathrm{gig}}+\vartheta D)
\right].
\label{eq:clairvoyant_lb_primal}
\end{equation}
Ignoring waiting gives the aggregate capacity relaxation
\begin{align}
\rho_{\mathrm{LB}}:=\min_\alpha\quad& J(\alpha)\nonumber\\*
\text{s.t.}\quad&
\lambda m(\alpha)\le n_H,
\label{eq:clairvoyant_lb_capacity}\\*
&\alpha(d,[\check{\mu},\hat{\mu}])\le1,
\qquad d\in[\check{d},\hat{d}].
\label{eq:clairvoyant_lb_fraction}
\end{align}
The capacity constraint limits the service time assigned per unit of time to the fleet's total capacity. The allocation induced by a stationary optimal policy satisfies these constraints, which yields the following lower bound.

\begin{proposition}[Capacity relaxation lower bound]
\label{prop:clairvoyant_lb}
For the dynamic dispatch problem with optimality equation~\eqref{eq:acoe}, the optimal long-run average cost per order satisfies $\rho^*\ge\rho_{\mathrm{LB}}$.
\end{proposition}

\proof{Proof Sketch}
The stationary optimal policy induces an allocation $\alpha$ with the same average cost $\rho^*$. Over a horizon of length $T$, completed hired service is at most $n_HT$, and unfinished service is uniformly bounded. Dividing by $T$ and taking a limit verifies the aggregate capacity constraint. This allocation is feasible for the relaxation, whose minimum is therefore no greater than $\rho^*$. We defer the full proof to Appendix~\ref{app:proof-capacity-lower-bound}. \Halmos
\endproof

The relaxation ignores waiting, so the bound can be loose. If $\lambda\mathbb E[D]/v(\check{\mu})\le n_H$, assigning every order to a hired courier at the smallest possible implied speed $\check{\mu}$ is feasible and costs nothing, so $\rho_{\mathrm{LB}}=0$. In the dynamic system, an order assigned to a busy hired courier waits for earlier orders to finish, which increases its implied speed. A multiserver queue describes this waiting naturally. Each hired courier serves its orders in sequence, and every policy in Section~\ref{sec:assignment_policies} sends an order to the courier with the shortest residual busy time. The wait of an order assigned to a hired courier therefore equals its wait in a first-come, first-served queue with \(n_H\) servers. \rev{We approximate this queue by an $M/M/c$ queue, which treats the orders assigned to hired couriers as a Poisson stream and their service times as i.i.d.\ exponential random variables.} Gig orders remain outside this queue. Closed-form formulas for this queue then describe how waiting responds to demand and fleet size without simulating the dynamic system.

For $p_h(\alpha)>0$, the queue has arrival rate $\lambda p_h(\alpha)$ and mean service time $m(\alpha)/p_h(\alpha)$, so its offered load is $\lambda m(\alpha)$. By the Erlang C formula \citep{adan2002queueing}, the probability that an order joining the queue finds all $n_H$ couriers busy is
\begin{equation}
P_{\mathrm{wait}}(\alpha)
=
\left[
1+\left(1-\frac{\lambda m(\alpha)}{n_H}\right)
\frac{n_H!}{(\lambda m(\alpha))^{n_H}}
\sum_{j=0}^{n_H-1}\frac{(\lambda m(\alpha))^j}{j!}
\right]^{-1},
\label{eq:erlang_c}
\end{equation}
which depends on $\alpha$ only through $m(\alpha)$. The \emph{queueing approximation} is
\begin{align}
\min_\alpha\quad& J(\alpha)\nonumber\\*
\text{s.t.}\quad&\lambda m(\alpha)<n_H,
\label{eq:mmc_surrogate_stability}\\*
&\frac{P_{\mathrm{wait}}(\alpha)\,m(\alpha)}{n_H-\lambda m(\alpha)}
\le
\mathbb E_D\!\left[
\int_{\check{\mu}}^{\hat{\mu}}b_\mu(D)\,\alpha(D,\mathrm d\mu)
\right],
\label{eq:mmc_surrogate_waiting_slack}\\*
&\alpha(d,[\check{\mu},\hat{\mu}])\le1,
\qquad d\in[\check{d},\hat{d}].\nonumber
\end{align}
The left side of~\eqref{eq:mmc_surrogate_waiting_slack} is $p_h(\alpha)$ times the queue's mean waiting time. Because an order with distance $d$ delivered at implied speed $\mu$ waits $b_\mu(d)$, as defined in Section~\ref{sec:system_dynamics}, the right side is the average wait implied by the allocation. The constraint therefore requires that the queue's estimated wait not exceed the wait implied by the selected implied speeds. When $p_h(\alpha)=0$, we set $P_{\mathrm{wait}}(\alpha)=0$, so the allocation that assigns every order to gig couriers is feasible.

Let $\alpha^*$ be an optimal allocation of this model. One exists because the left side of~\eqref{eq:mmc_surrogate_waiting_slack} grows without bound as $\lambda m(\alpha)$ approaches $n_H$, whereas the right side is bounded, so the waiting constraint keeps the solution away from the boundary of~\eqref{eq:mmc_surrogate_stability}. Because $P_{\mathrm{wait}}(\alpha)$ depends on $\alpha$ only through $m(\alpha)$, we compute $\alpha^*$ by searching over this scalar: fixing it makes the queueing term constant, and after discretizing distance and speed, the remaining allocation problem is a linear program. We give the existence proof and the computation in Appendix~\ref{app:mmc-adjusted-computation}.

The allocation $\alpha^*$ is not a threshold policy, but its hired fraction $p_h(\alpha^*)$ indicates how many orders the hired fleet should serve once waiting is taken into account. A threshold policy assigns an order with distance $d$ to a hired courier exactly when the wait it would face does not exceed $b_u(d)$. The queue can therefore suggest a threshold that corresponds to $p_h(\alpha^*)$, which we use as the center $u_M$ of the simulation search. In the queue under $\alpha^*$, an order assigned to a hired courier waits at most $x$ with probability 
\[
W_M(x)=1-P_{\mathrm{wait}}(\alpha^*)\exp\!\left(-\frac{p_h(\alpha^*)\,[n_H-\lambda m(\alpha^*)]}{m(\alpha^*)}\,x\right),
\qquad x\ge0,
\]
see \citet{adan2002queueing}. This distribution describes orders that join the queue, whereas a threshold decision applies to every arriving order before it is assigned. We use $W_M$ as a proxy for the wait that an arriving order would face, so $\mathbb E_D[W_M(b_u(D))]$ estimates the fraction of orders that meet threshold $u$. We choose the threshold whose estimated fraction is closest to $p_h(\alpha^*)$:
\begin{equation}
u_M\in\arg\min_{u\in[\check{\mu},\hat{\mu}]}
\left|\mathbb E_D[W_M(b_u(D))]-p_h(\alpha^*)\right|.
\label{eq:mq_search_center}
\end{equation}
We compute $u_M$ on the threshold grid of the simulation search, as described in Appendix~\ref{app:mmc-adjusted-computation}; if $p_h(\alpha^*)=0$, we set $u_M=\check{\mu}$. Equation~\eqref{eq:mq_search_center} is a heuristic matching rule rather than a stationary property of the threshold policy, so we use $u_M$ only to center the search: for a half-width $\Delta>0$, we evaluate thresholds in $[u_M-\Delta,u_M+\Delta]\cap[\check{\mu},\hat{\mu}]$ using the same simulation search as for the full interval. The queueing calculation thus identifies the region to search, while simulation selects the final policy.

% !TEX root = ../manuscript.tex
\section{NUMERICAL EXPERIMENTS}
\label{sec:numerical_experiments}

The results in Section~\ref{sec:threshold_policy} hold for every threshold, but they do not identify which threshold performs best or measure how well the resulting policy performs. We therefore use simulation to select thresholds and evaluate the policy under different demand levels, fixed outsourcing costs, and fleet sizes. In Section~\ref{sec:threshold_numerics}, we examine threshold selection and its robustness to parameter misspecification, and in Section~\ref{sec:threshold_by_zone_fleet_size}, we study how the selected threshold depends on the number of hired couriers in a zone. In Section~\ref{sec:cg_comparison}, we compare the threshold policy with the myopic and lookahead policies and with the offline benchmark. \rev{In Section~\ref{sec:cost_tradeoff}, we examine how the threshold policy trades speed pressure cost against outsourcing cost and how this trade-off depends on \(f\).} In Section~\ref{sec:mq_threshold_screening}, we test whether the queueing approximation reduces the search effort.

Unless otherwise noted, each case is evaluated using 500 Monte Carlo scenarios sampled independently from the model's arrival process and distance distribution. Each scenario consists of one realized order sequence over a horizon of \(T=240\) hours. All thresholds evaluated for the same case use the same scenarios. The experiments were \rev{implemented in Python with Gurobi 12.0.0 and} run on a high-performance computing cluster using Intel Xeon Gold 6248R processors at 3.0 GHz, with at most 64 GB of memory allocated to each job.

\begin{figure}[h]
    \centering
    \begin{subfigure}[t]{0.48\textwidth}
    \centering
    \begin{tikzpicture}
    \begin{axis}[
        width=\textwidth,
        height=0.72\textwidth,
        xmin=4.86, xmax=11.05,
        ymin=0, ymax=7.6,
        xlabel={Implied speed (km/h)},
        ylabel={Cost per km},
        xtick={4.86,7.66,11.05},
        xticklabels={$\check{\mu}$,$\bar{\mu}$,$\hat{\mu}$},
        ytick={0,1,2,3,4,5,6,7},
        tick align=inside,
        axis x line*=bottom,
        axis y line*=left,
        grid=major,
        grid style={gray!18,dashed,line width=0.2pt},
        tick label style={font=\footnotesize},
        label style={font=\footnotesize},
        every axis plot/.append style={line width=1.0pt}
    ]
    \addplot[black, solid, line width=1.1pt]
        table[x=implied_speed,y=linear_penalty,col sep=comma]
        {TablesAndFigures/cost_function_data.csv};
    \node[font=\scriptsize, anchor=west] at (axis cs:5.25,0.55) {$\kappa_1=0.1$};
    \node[font=\scriptsize, anchor=west] at (axis cs:8.65,4.75) {$\kappa_2=2.0$};
    \end{axis}
    \end{tikzpicture}
    \caption{Speed pressure cost}
    \end{subfigure}
    \hfill
    \begin{subfigure}[t]{0.48\textwidth}
    \centering
    \begin{tikzpicture}
    \begin{axis}[
        width=\textwidth,
        height=0.72\textwidth,
        xmin=4.86, xmax=11.05,
        ymin=1, ymax=5,
        xlabel={Implied speed (km/h)},
        ylabel={Order distance (km)},
        xtick={4.86,7.66,11.05},
        xticklabels={$\check{\mu}$,$\bar{\mu}$,$\hat{\mu}$},
        ytick={1,2,3,4,5},
        tick align=inside,
        axis x line*=bottom,
        axis y line*=left,
        grid=major,
        grid style={gray!18,dashed,line width=0.2pt},
        tick label style={font=\footnotesize},
        label style={font=\footnotesize},
        every axis plot/.append style={line width=1.0pt},
        legend style={
            font=\scriptsize,
            draw=gray!45,
            fill=white,
            fill opacity=0.94,
            text opacity=1,
            at={(0.03,0.97)},
            anchor=north west,
            cells={anchor=west}
        }
    ]
    \addplot[black, solid, line width=1.1pt, domain=9.22:11.05, samples=120]
        {12/(2*x-16.04)};
    \addlegendentry{\(C_{\mathrm{gig}}=12\)}
    \addplot[blue!70!black, densely dashed, line width=1.1pt, domain=9.52:11.05, samples=120]
        {15/(2*x-16.04)};
    \addlegendentry{\(C_{\mathrm{gig}}=15\)}
    \addplot[red!70!black, dash dot, line width=1.1pt, domain=9.82:11.05, samples=120]
        {18/(2*x-16.04)};
    \addlegendentry{\(C_{\mathrm{gig}}=18\)}
    \addplot[green!45!black, dotted, line width=1.2pt, domain=10.12:11.05, samples=120]
        {21/(2*x-16.04)};
    \addlegendentry{\(C_{\mathrm{gig}}=21\)}
    \addplot[magenta!70!black, loosely dashed, line width=1.1pt, domain=10.42:11.05, samples=120]
        {24/(2*x-16.04)};
    \addlegendentry{\(C_{\mathrm{gig}}=24\)}
    \end{axis}
    \end{tikzpicture}
    \caption{Equal one-stage costs}
    \end{subfigure}
    \caption{Numerical cost specifications.}
    \label{fig:cost_function}
\end{figure}
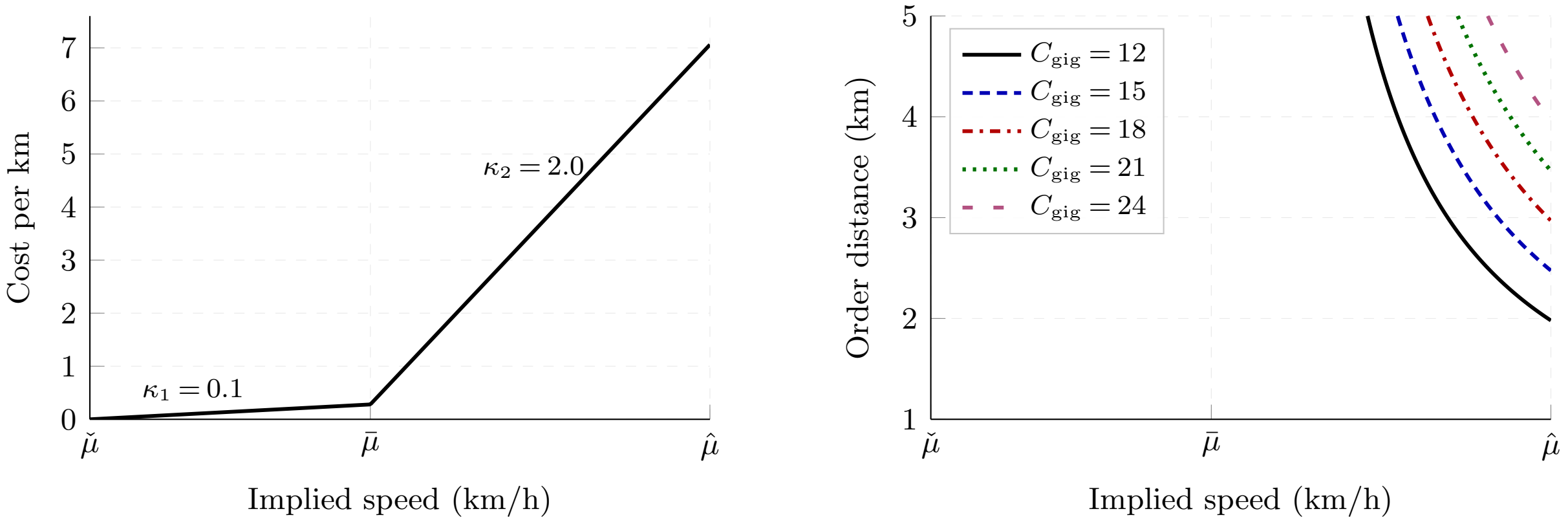

We design the simulation instances using speed parameters calibrated from Meituan waybill records. The mapping from implied to realized speed is given by~\eqref{eq:linear_speed_map} in Appendix~\ref{app:data-processing}, namely \(v(\mu)=1.001\mu+1.49\). The speed pressure cost function \(f\) is piecewise linear and changes slope at \(\bar{\mu}\):
\begin{align}
f(\mu) =
\begin{cases}
\kappa_1\,(\mu-\check{\mu}),
& \check{\mu} \le \mu \le \bar{\mu}, \\[2mm]
\kappa_1\,(\bar{\mu}-\check{\mu}) + \kappa_2\,(\mu-\bar{\mu}),
& \bar{\mu} < \mu \le \hat{\mu},
\end{cases}
\label{eq:linear_penalty}
\end{align}
with $\kappa_2>\kappa_1\ge 0$. \rev{The slope of $f$ increases at $\bar{\mu}$, the upper end of the manageable range defined in Section~\ref{sec:delivery_speed}, beyond which deliveries become costlier. In Section~\ref{sec:cost_tradeoff}, we show how the results change under other values of the slopes $\kappa_1$ and $\kappa_2$ and the breakpoint $\bar{\mu}$, and under a quadratic $f$.} Figure~\ref{fig:cost_function}(a) plots this function. Figure~\ref{fig:cost_function}(b) shows the combinations of distance and implied speed at which the one-stage costs of hired and gig service are equal when \(\vartheta=1\). Gig service has lower one-stage cost above each curve, whereas hired service has lower one-stage cost below it.

We calibrate the fixed outsourcing cost at a reference distance \(D_0\) by equating the one-stage costs of gig and hired service at \(\hat{\mu}\): \(C_{\mathrm{gig}}+\vartheta D_0=D_0f(\hat{\mu})\). With \(f(\hat{\mu})=7.06\) and \(\vartheta=1\), the reference distances \(D_0\in\{2,2.5,3,3.5,4\}\) yield \(C_{\mathrm{gig}}=6.06D_0\). Rounding to the nearest integer cost unit gives \(C_{\mathrm{gig}}\in\{12,15,18,21,24\}\). The baseline \(C_{\mathrm{gig}}=18\) is the rounded value associated with \(D_0=3\), the mean and median of \(D\sim\mathrm{Unif}[1,5]\). This calibration makes gig service competitive for sufficiently long orders at high urgency without making it uniformly less expensive than hired service. 

The experiments consider between one and ten hired couriers serving a delivery zone. Here, \(n_H\) is the size of the zone's hired courier pool, not the platform's entire fleet, and the threshold policy is applied separately in each zone. To compare fleet sizes under comparable demand, we use the arrival rate per hired courier, \(\lambda/n_H\in\{0.8,1.5,2.1\}\). A hired courier that starts every order immediately completes \(v(\check{\mu})/\mathbb E[D]\approx2.12\) orders per hour, with \(\mathbb E[D]=3\). These arrival rates therefore correspond to nominal utilizations of approximately 0.38, 0.71, and 0.99 if all orders were served by hired couriers at this service rate. Table~\ref{tab:parameters} summarizes the parameters and simulation grid.

\begin{table}[!htbp]
\centering
\begin{threeparttable}
\caption{Experimental parameters.}
\label{tab:parameters}
\footnotesize
\setlength{\tabcolsep}{4pt}
\begin{tabular}{@{}lll@{}}
\toprule
Parameter & Notation & Value \\
\midrule
Smallest possible implied speed & \(\check{\mu}\) & 4.86 km/h\tnote{(*)} \\
Upper end of the \rev{manageable} range & \(\bar{\mu}\) & 7.66 km/h\tnote{(*)} \\
Maximum permitted implied speed & \(\hat{\mu}\) & 11.05 km/h\tnote{(*)} \\
Realized speed function & \(v(\mu)\) & \(1.001\mu+1.49\) km/h\tnote{(*)} \\
Slopes of speed pressure cost & \(\kappa_1,\kappa_2\) & \(\kappa_1=0.1,\;\kappa_2=2.0\) \\
Delivery distance & \(D\) & \(\mathrm{Unif}[1,5]\) km \\
Time horizon & \(T\) & 240 h \\
Outsourcing cost per kilometer & \(\vartheta\) & 1 \\
\addlinespace
Fleet size & \(n_H\) & \(\{1,2,3,4,5,6,8,10\}\) \\
Arrival rate per hired courier & \(\lambda/n_H\) & \(\{0.6,0.8,1.5,2.1,2.7,3.0\}\) orders/h \\
Arrival rate & \(\lambda\) & \(n_H\times\{0.6,0.8,1.5,2.1,2.7,3.0\}\) orders/h \\
Fixed outsourcing cost & \(C_{\mathrm{gig}}\) & \(\{12,15,18,21,24\}\) cost/order \\
Threshold grid & \(u\) & \([4.86,11.05]\) km/h with step size 0.01 km/h \\
Monte Carlo scenarios & -- & 500 per case \\
Offline benchmark order sequences & -- & 20 per case \\
\bottomrule
\end{tabular}
\begin{tablenotes}[flushleft]
\footnotesize
\item[(*)] Calibrated from Meituan waybill records; see Appendix~\ref{app:data-processing}.
\end{tablenotes}
\end{threeparttable}
\end{table}

\subsection{Threshold Selection and Robustness}
\label{sec:threshold_numerics}

We examine how the threshold affects average cost and how the selected threshold varies with operating conditions. The experiments cover 90 cases formed from \(n_H\in\{1,2,3,5,8,10\}\), \(\lambda/n_H\in\{0.8,1.5,2.1\}\), and \(C_{\mathrm{gig}}\in\{12,15,18,21,24\}\). For each case, Algorithm~\ref{alg:threshold-search} searches the grid in Table~\ref{tab:parameters} for a threshold that minimizes the estimated long-run average cost per order in~\eqref{eq:average-cost-per-order}.

\begin{figure}[!htbp]
\centering
\begingroup
\newcommand{\rawcurves}[2]{%
    \addplot[black, solid, line width=0.75pt, forget plot]
        table[x=threshold,y=avg_cost,col sep=comma]{TablesAndFigures/threshold_sweep_final/raw_n#1_load#2_gig12.csv};
    \addplot[black, only marks, mark=*, mark size=1.15pt, forget plot]
        table[x=threshold,y=avg_cost,col sep=comma]{TablesAndFigures/threshold_sweep_final/raw_min_n#1_load#2_gig12.csv};
    \addplot[gray!70!black, dashed, line width=0.75pt, forget plot]
        table[x=threshold,y=avg_cost,col sep=comma]{TablesAndFigures/threshold_sweep_final/raw_n#1_load#2_gig15.csv};
    \addplot[gray!70!black, only marks, mark=square*, mark size=1.1pt, forget plot]
        table[x=threshold,y=avg_cost,col sep=comma]{TablesAndFigures/threshold_sweep_final/raw_min_n#1_load#2_gig15.csv};
    \addplot[gray!55!black, dash dot, line width=0.75pt, forget plot]
        table[x=threshold,y=avg_cost,col sep=comma]{TablesAndFigures/threshold_sweep_final/raw_n#1_load#2_gig18.csv};
    \addplot[gray!55!black, only marks, mark=triangle*, mark size=1.25pt, forget plot]
        table[x=threshold,y=avg_cost,col sep=comma]{TablesAndFigures/threshold_sweep_final/raw_min_n#1_load#2_gig18.csv};
    \addplot[gray!45!black, dotted, line width=0.85pt, forget plot]
        table[x=threshold,y=avg_cost,col sep=comma]{TablesAndFigures/threshold_sweep_final/raw_n#1_load#2_gig21.csv};
    \addplot[gray!45!black, only marks, mark=diamond*, mark size=1.2pt, forget plot]
        table[x=threshold,y=avg_cost,col sep=comma]{TablesAndFigures/threshold_sweep_final/raw_min_n#1_load#2_gig21.csv};
    \addplot[gray!85!black, loosely dashed, line width=0.75pt, forget plot]
        table[x=threshold,y=avg_cost,col sep=comma]{TablesAndFigures/threshold_sweep_final/raw_n#1_load#2_gig24.csv};
    \addplot[gray!85!black, only marks, mark=o, mark size=1.2pt, forget plot]
        table[x=threshold,y=avg_cost,col sep=comma]{TablesAndFigures/threshold_sweep_final/raw_min_n#1_load#2_gig24.csv};
}
\begin{tikzpicture}
\begin{groupplot}[
    group style={
        group size=3 by 2,
        horizontal sep=0.075\textwidth,
        vertical sep=0.105\textwidth,
        xticklabels at=edge bottom
    },
    width=0.27\textwidth,
    height=0.275\textwidth,
    xmin=4.86, xmax=11.05,
    xtick={4.86,7.66,11.05},
    xticklabels={$\check{\mu}$,$\bar{\mu}$,$\hat{\mu}$},
    tick align=inside,
    axis x line*=bottom,
    axis y line*=left,
    tick label style={font=\scriptsize},
    label style={font=\scriptsize},
    scaled ticks=false,
    clip=true
]
\nextgroupplot[
    ylabel={Average cost per order},
    ymin=2.2, ymax=7.6,
    legend to name=thresholdsweeplegend,
    legend columns=3,
    legend style={
        draw=none,
        font=\scriptsize,
        /tikz/every even column/.append style={column sep=8pt}
    }
]
\rawcurves{1}{0p8}
\addlegendimage{black, solid, line width=0.75pt, mark=*, mark size=1.15pt}
\addlegendentry{\(C_{\mathrm{gig}}=12\)}
\addlegendimage{gray!70!black, dashed, line width=0.75pt, mark=square*, mark size=1.1pt}
\addlegendentry{\(C_{\mathrm{gig}}=15\)}
\addlegendimage{gray!55!black, dash dot, line width=0.75pt, mark=triangle*, mark size=1.25pt}
\addlegendentry{\(C_{\mathrm{gig}}=18\)}
\addlegendimage{gray!45!black, dotted, line width=0.85pt, mark=diamond*, mark size=1.2pt}
\addlegendentry{\(C_{\mathrm{gig}}=21\)}
\addlegendimage{gray!85!black, loosely dashed, line width=0.75pt, mark=o, mark size=1.2pt}
\addlegendentry{\(C_{\mathrm{gig}}=24\)}

\nextgroupplot[
    ymin=3.9, ymax=11.4
]
\rawcurves{1}{1p5}

\nextgroupplot[
    ymin=5.1, ymax=13.7
]
\rawcurves{1}{2p1}

\nextgroupplot[
    ylabel={Average cost per order},
    ymin=0.6, ymax=3.9
]
\rawcurves{2}{0p8}

\nextgroupplot[
    ymin=2.0, ymax=8.1
]
\rawcurves{2}{1p5}

\nextgroupplot[
    ymin=3.4, ymax=10.9
]
\rawcurves{2}{2p1}
\end{groupplot}
\node[anchor=north, yshift=-2pt, font=\scriptsize] at (group c1r1.south) {\(n_H=1,\ \lambda/n_H=0.8\)};
\node[anchor=north, yshift=-2pt, font=\scriptsize] at (group c2r1.south) {\(n_H=1,\ \lambda/n_H=1.5\)};
\node[anchor=north, yshift=-2pt, font=\scriptsize] at (group c3r1.south) {\(n_H=1,\ \lambda/n_H=2.1\)};
\node[anchor=north, yshift=-12pt, font=\scriptsize] at (group c1r2.south) {\(n_H=2,\ \lambda/n_H=0.8\)};
\node[anchor=north, yshift=-12pt, font=\scriptsize] at (group c2r2.south) {\(n_H=2,\ \lambda/n_H=1.5\)};
\node[anchor=north, yshift=-12pt, font=\scriptsize] at (group c3r2.south) {\(n_H=2,\ \lambda/n_H=2.1\)};
\path (group c1r2.south west) -- (group c3r2.south east) coordinate[midway] (bottomcenter);
\node[anchor=north, yshift=-30pt, font=\scriptsize] at (bottomcenter) {Threshold \(u\) (km/h)};
\end{tikzpicture}

\vspace{0.55em}
\pgfplotslegendfromname{thresholdsweeplegend}
\endgroup
\caption{Average cost under the threshold policy.}
\label{fig:threshold_raw_cost_curves}
\end{figure}
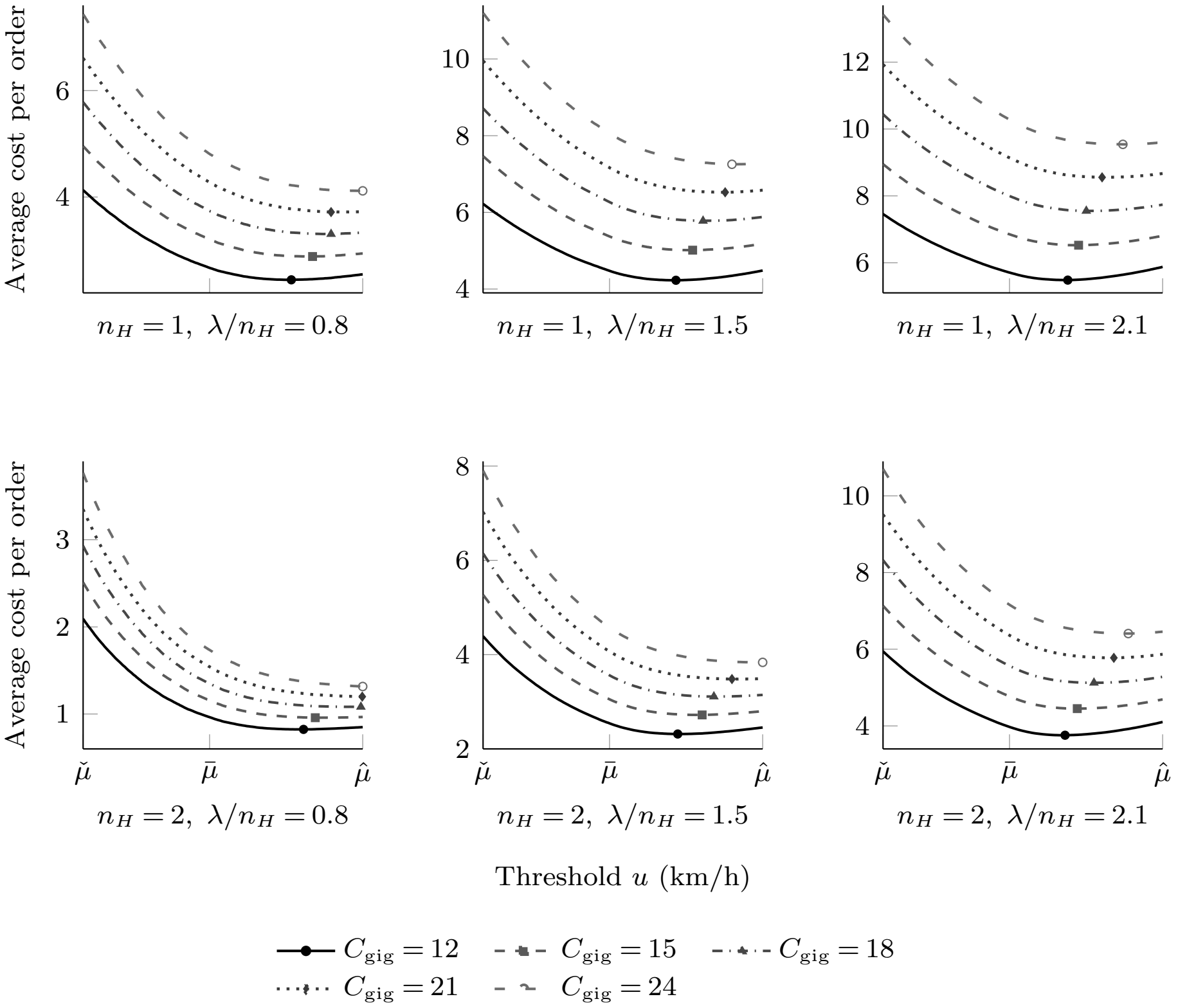

Figure~\ref{fig:threshold_raw_cost_curves} plots average cost per order against the threshold for one and two hired couriers, with one curve for each fixed outsourcing cost and markers at the selected thresholds on the grid. Across all 90 cases, average cost per order is smooth and, up to small simulation fluctuations, unimodal over the evaluated grid. This agrees with Theorem~\ref{thm:threshold-unimodality}, and we examine the conditions of Assumption~\ref{ass:threshold-unimodality} in Appendix~\ref{app:threshold-shape} using second differences and estimates of simulation error. Increasing the threshold shifts more orders from gig couriers to hired couriers and reduces outsourcing costs. Beyond the minimizer, however, the additional orders assigned to hired couriers incur greater speed pressure costs and keep hired couriers busy longer, eventually outweighing the outsourcing savings.

For a fixed fleet size and arrival rate, the selected threshold is nondecreasing in \(C_{\mathrm{gig}}\), because more expensive gig service makes the platform willing to assign more urgent orders to the hired fleet. In Appendix~\ref{app:threshold-sweep}, we report the percentage cost increase at each threshold relative to the selected threshold for fleet sizes 1, 2, 3, 5, 8, and 10. Under high demand, an overly permissive threshold ties up scarce hired courier capacity too early. With a larger fleet, an overly conservative threshold leads to unnecessary outsourcing and forgoes the benefit of having more hired couriers available.

\paragraph{Parameter misspecification.}
Demand and the relationship between implied and realized speed may differ from the values used to select the threshold. We examine the cost of retaining the original threshold under such parameter misspecification. The experiment uses 12 baseline cases formed by \(n_H\in\{1,2,3,5\}\) and \(\lambda/n_H\in\{0.8,1.5,2.1\}\), with \(C_{\mathrm{gig}}=18\). For each case, we select the threshold \(u_0\) under the baseline parameters, change one parameter, and compare the cost of retaining \(u_0\) with the cost obtained after retuning in the new environment. The arrival rate ranges from 0.75 to 1.25 times its baseline value. For the realized speed function \(v\), the slope ranges from 0.90 to 1.10 times its calibrated value of 1.001, with the intercept fixed at 1.49. The reported cost increase is \(100[\tilde\rho(u_0)-\tilde\rho(\tilde u^*)]/\tilde\rho(\tilde u^*)\), where \(\tilde\rho\) is the average cost under the perturbed parameter and \(\tilde u^*\) is the threshold selected for it. \rev{Because \(\tilde u^*\) is selected on a new set of 500 scenarios, the values at a multiplier of one are positive and reflect simulation error in threshold selection.}

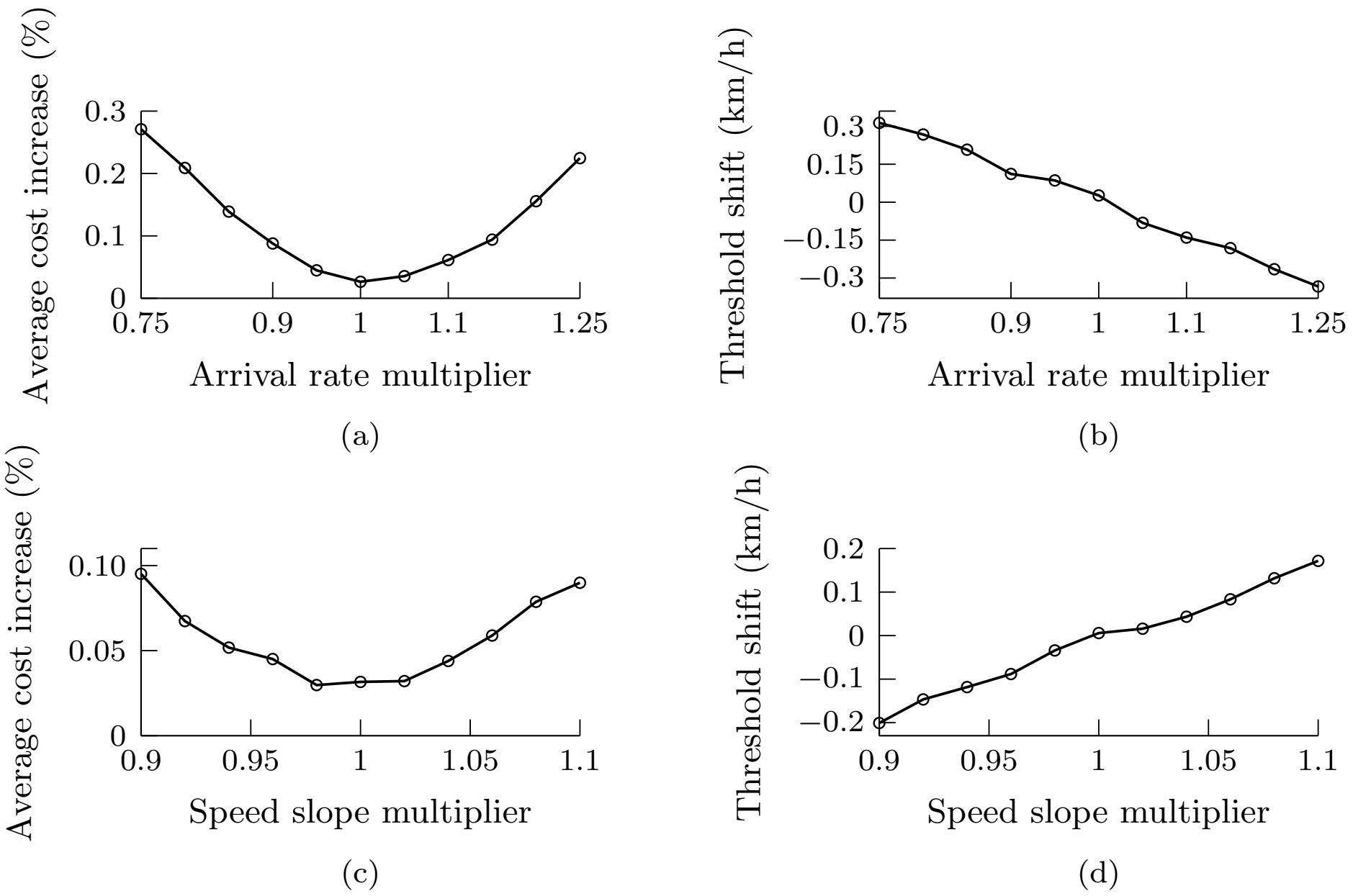
\begin{figure}[!htbp]
\centering
\begin{tikzpicture}
\begin{groupplot}[
    group style={
        group size=2 by 2,
        horizontal sep=2.75cm,
        vertical sep=2.30cm
    },
    width=0.34\textwidth,
    height=0.20\textwidth,
    axis x line*=bottom,
    axis y line*=left,
    axis line style={black, line width=0.4pt},
    tick align=inside,
    tick style={black, line width=0.35pt},
    tick label style={font=\scriptsize},
    label style={font=\footnotesize},
    clip=false
]

\nextgroupplot[
    xmin=0.75,
    xmax=1.25,
    xtick={0.75,0.90,1.00,1.10,1.25},
    xlabel={Arrival rate multiplier},
    ylabel={Average cost increase (\%)},
    ymin=0,
    ymax=0.30,
    ytick={0,0.1,0.2,0.3}
]
\addplot[
    black, solid, line width=0.7pt,
    mark=o, mark size=1.4pt,
    mark options={fill=white, draw=black, line width=0.45pt}
] table[x=lambda_multiplier,y=mean_regret_pct,col sep=comma]
    {TablesAndFigures/parameter_misspecification_final/arrival_rate.csv};
\node[anchor=north, font=\scriptsize] at (rel axis cs:0.5,-0.58) {(a)};

\nextgroupplot[
    xmin=0.75,
    xmax=1.25,
    xtick={0.75,0.90,1.00,1.10,1.25},
    xlabel={Arrival rate multiplier},
    ylabel={Threshold shift (km/h)},
    ymin=-0.38,
    ymax=0.36,
    ytick={-0.3,-0.15,0,0.15,0.3},
    extra y ticks={0.36},
    extra y tick labels={}
]
\addplot[
    black, solid, line width=0.7pt,
    mark=o, mark size=1.4pt,
    mark options={fill=white, draw=black, line width=0.45pt}
] table[x=lambda_multiplier,y=mean_signed_threshold_shift,col sep=comma]
    {TablesAndFigures/parameter_misspecification_final/arrival_rate.csv};
\node[anchor=north, font=\scriptsize] at (rel axis cs:0.5,-0.58) {(b)};

\nextgroupplot[
    xmin=0.90,
    xmax=1.10,
    xtick={0.90,0.95,1.00,1.05,1.10},
    xlabel={Speed slope multiplier},
    ylabel={Average cost increase (\%)},
    ymin=0,
    ymax=0.11,
    ytick={0,0.05,0.10},
    yticklabels={0,0.05,0.10},
    extra y ticks={0.11},
    extra y tick labels={}
]
\addplot[
    black, solid, line width=0.7pt,
    mark=o, mark size=1.4pt,
    mark options={fill=white, draw=black, line width=0.45pt}
] table[x=speed_slope_multiplier,y=mean_regret_pct,col sep=comma]
    {TablesAndFigures/parameter_misspecification_final/speed_slope.csv};
\node[anchor=north, font=\scriptsize] at (rel axis cs:0.5,-0.58) {(c)};

\nextgroupplot[
    xmin=0.90,
    xmax=1.10,
    xtick={0.90,0.95,1.00,1.05,1.10},
    xlabel={Speed slope multiplier},
    ylabel={Threshold shift (km/h)},
    ymin=-0.23,
    ymax=0.20,
    ytick={-0.2,-0.1,0,0.1,0.2}
]
\addplot[
    black, solid, line width=0.7pt,
    mark=o, mark size=1.4pt,
    mark options={fill=white, draw=black, line width=0.45pt}
] table[x=speed_slope_multiplier,y=mean_signed_threshold_shift,col sep=comma]
    {TablesAndFigures/parameter_misspecification_final/speed_slope.csv};
\node[anchor=north, font=\scriptsize] at (rel axis cs:0.5,-0.58) {(d)};

\end{groupplot}
\end{tikzpicture}
\caption{Effects of parameter misspecification.}
\label{fig:parameter_misspecification}
\end{figure}

Figure~\ref{fig:parameter_misspecification} reports means across the 12 baseline cases. A higher arrival rate lowers the retuned threshold because future hired courier availability becomes scarcer. A steeper realized speed function raises the threshold because orders assigned to hired couriers are completed sooner. These threshold adjustments are systematic but small: \rev{the mean threshold shift is at most 0.33 km/h in absolute value.} Retaining \(u_0\) is also inexpensive over the tested ranges. \rev{The mean cost increase is at most 0.27\% for the arrival rate and below 0.1\% for the slope of \(v\), and} 99.2\% of the arrival rate comparisons and all realized speed function comparisons remain within 1\% of the retuned cost. The larger losses occur at the highest demand level, where hired courier availability is most sensitive to changes in the arrival rate. The threshold should therefore respond to persistent changes in operating conditions, but the flat cost curves near their minima leave room to update it periodically rather than after every small change in the estimates.
% Appendix~\ref{app:mmc-operating-state} shows that the queueing approximation can also estimate how the fraction assigned to hired couriers and their waiting time respond when the threshold is retained after a demand change.

\subsection{Threshold Calibration by Fleet Size}
\label{sec:threshold_by_zone_fleet_size}

In Section~\ref{sec:threshold_policy}, we proposed storing the selected thresholds in a lookup table. This experiment examines how the stored threshold and the operating outcomes it produces vary with the number of hired couriers in a zone.

We fix \(C_{\mathrm{gig}}=18\). The number of hired couriers serving the zone is \(n_H\in\{1,2,3,4,5,6,8,10\}\), and the arrival rate per hired courier takes values in \(\{0.6,1.5,2.1,2.7,3.0\}\). For each of the 40 combinations, we select the threshold offline using Algorithm~\ref{alg:threshold-search}.

\begin{figure}[!htbp]
\centering
\begin{subfigure}[b]{0.32\textwidth}
\centering
\begin{tikzpicture}
\begin{axis}[
    width=\linewidth,
    height=5.35cm,
    xmin=0.8, xmax=10.2,
    ymin=0, ymax=10.2,
    xlabel={Fleet size \(n_H\)},
    ylabel={Average cost per order},
    xtick={1,2,3,4,5,6,8,10},
    ytick={0,2,4,6,8,10},
    tick align=inside,
    axis x line*=bottom,
    axis y line*=left,
    grid=major,
    grid style={gray!16,dashed,line width=0.2pt},
    tick label style={font=\scriptsize},
    label style={font=\footnotesize},
    every axis plot/.append style={line width=0.9pt},
]
\addplot[black, solid, mark=*, mark size=1.5pt]
    table[x=n_couriers,y=threshold_policy_avg_cost,col sep=comma]{TablesAndFigures/pooling_effect/pooling_load0p6.csv};
\addplot[green!55!black, dashed, mark=square*, mark size=1.5pt]
    table[x=n_couriers,y=threshold_policy_avg_cost,col sep=comma]{TablesAndFigures/pooling_effect/pooling_load1p5.csv};
\addplot[orange!80!black, densely dashed, mark=triangle*, mark size=1.5pt]
    table[x=n_couriers,y=threshold_policy_avg_cost,col sep=comma]{TablesAndFigures/pooling_effect/pooling_load2p1.csv};
\addplot[red!65!black, loosely dashed, mark=diamond*, mark size=1.5pt]
    table[x=n_couriers,y=threshold_policy_avg_cost,col sep=comma]{TablesAndFigures/pooling_effect/pooling_load2p7.csv};
\addplot[violet!65!black, dash pattern={on 6pt off 2pt on 1pt off 2pt}, mark=pentagon*, mark size=1.5pt]
    table[x=n_couriers,y=threshold_policy_avg_cost,col sep=comma]{TablesAndFigures/pooling_effect/pooling_load3p0.csv};
\end{axis}
\end{tikzpicture}
\caption{Average cost per order}
\label{fig:pooling_cost}
\end{subfigure}
\hfill
\begin{subfigure}[b]{0.32\textwidth}
\centering
\begin{tikzpicture}
\begin{axis}[
    width=\linewidth,
    height=5.35cm,
    xmin=0.8, xmax=10.2,
    ymin=0.45, ymax=1.02,
    xlabel={Fleet size \(n_H\)},
    ylabel={Fraction assigned to hired couriers},
    xtick={1,2,3,4,5,6,8,10},
    ytick={0.5,0.6,0.7,0.8,0.9,1.0},
    tick align=inside,
    axis x line*=bottom,
    axis y line*=left,
    grid=major,
    grid style={gray!16,dashed,line width=0.2pt},
    tick label style={font=\scriptsize},
    label style={font=\footnotesize},
    every axis plot/.append style={line width=0.9pt},
]
\addplot[black, solid, mark=*, mark size=1.5pt]
    table[x=n_couriers,y=threshold_policy_share_hired,col sep=comma]{TablesAndFigures/pooling_effect/pooling_load0p6.csv};
\addplot[green!55!black, dashed, mark=square*, mark size=1.5pt]
    table[x=n_couriers,y=threshold_policy_share_hired,col sep=comma]{TablesAndFigures/pooling_effect/pooling_load1p5.csv};
\addplot[orange!80!black, densely dashed, mark=triangle*, mark size=1.5pt]
    table[x=n_couriers,y=threshold_policy_share_hired,col sep=comma]{TablesAndFigures/pooling_effect/pooling_load2p1.csv};
\addplot[red!65!black, loosely dashed, mark=diamond*, mark size=1.5pt]
    table[x=n_couriers,y=threshold_policy_share_hired,col sep=comma]{TablesAndFigures/pooling_effect/pooling_load2p7.csv};
\addplot[violet!65!black, dash pattern={on 6pt off 2pt on 1pt off 2pt}, mark=pentagon*, mark size=1.5pt]
    table[x=n_couriers,y=threshold_policy_share_hired,col sep=comma]{TablesAndFigures/pooling_effect/pooling_load3p0.csv};
\end{axis}
\end{tikzpicture}
\captionsetup{width=1.20\linewidth}
\caption{Fraction assigned to hired couriers}
\label{fig:pooling_hired_fraction}
\end{subfigure}
\hfill
\begin{subfigure}[b]{0.32\textwidth}
\centering
\begin{tikzpicture}
\begin{axis}[
    width=\linewidth,
    height=5.35cm,
    xmin=0.8, xmax=10.2,
    ymin=8.7, ymax=11.4,
    xlabel={Fleet size \(n_H\)},
    ylabel={Selected threshold (km/h)},
    xtick={1,2,3,4,5,6,8,10},
    ytick={9,9.5,10,10.5,11},
    tick align=inside,
    axis x line*=bottom,
    axis y line*=left,
    grid=major,
    grid style={gray!16,dashed,line width=0.2pt},
    tick label style={font=\scriptsize},
    label style={font=\footnotesize},
    every axis plot/.append style={line width=0.9pt},
]
\addplot[gray!50, densely dashed, line width=0.5pt, forget plot]
    coordinates {(0.8,11.05)(10.2,11.05)};
\node[font=\scriptsize, anchor=south west] at (axis cs:1.0,11.07) {$\hat{\mu}$};
\addplot[black, solid, mark=*, mark size=1.5pt]
    table[x=n_couriers,y=best_threshold,col sep=comma]{TablesAndFigures/pooling_effect/pooling_load0p6.csv};
\addplot[green!55!black, dashed, mark=square*, mark size=1.5pt]
    table[x=n_couriers,y=best_threshold,col sep=comma]{TablesAndFigures/pooling_effect/pooling_load1p5.csv};
\addplot[orange!80!black, densely dashed, mark=triangle*, mark size=1.5pt]
    table[x=n_couriers,y=best_threshold,col sep=comma]{TablesAndFigures/pooling_effect/pooling_load2p1.csv};
\addplot[red!65!black, loosely dashed, mark=diamond*, mark size=1.5pt]
    table[x=n_couriers,y=best_threshold,col sep=comma]{TablesAndFigures/pooling_effect/pooling_load2p7.csv};
\addplot[violet!65!black, dash pattern={on 6pt off 2pt on 1pt off 2pt}, mark=pentagon*, mark size=1.5pt]
    table[x=n_couriers,y=best_threshold,col sep=comma]{TablesAndFigures/pooling_effect/pooling_load3p0.csv};
\end{axis}
\end{tikzpicture}
\caption{Selected threshold}
\label{fig:pooling_threshold}
\end{subfigure}

\vspace{0.45em}
\begin{tabular}{@{}ccccc@{}}
\tikz{\draw[black, solid, line width=0.9pt] (0,0)--(0.45,0); \draw[black,mark=*,mark size=1.5pt] plot coordinates {(0.225,0)};} &
\tikz{\draw[green!55!black, dashed, line width=0.9pt] (0,0)--(0.45,0); \draw[green!55!black,mark=square*,mark size=1.5pt] plot coordinates {(0.225,0)};} &
\tikz{\draw[orange!80!black, densely dashed, line width=0.9pt] (0,0)--(0.45,0); \draw[orange!80!black,mark=triangle*,mark size=1.5pt] plot coordinates {(0.225,0)};} &
\tikz{\draw[red!65!black, loosely dashed, line width=0.9pt] (0,0)--(0.45,0); \draw[red!65!black,mark=diamond*,mark size=1.5pt] plot coordinates {(0.225,0)};} &
\tikz{\draw[violet!65!black, dash pattern={on 6pt off 2pt on 1pt off 2pt}, line width=0.9pt] (0,0)--(0.45,0); \draw[violet!65!black,mark=pentagon*,mark size=1.5pt] plot coordinates {(0.225,0)};} \\
\scriptsize \(\lambda/n_H=0.6\) &
\scriptsize \(\lambda/n_H=1.5\) &
\scriptsize \(\lambda/n_H=2.1\) &
\scriptsize \(\lambda/n_H=2.7\) &
\scriptsize \(\lambda/n_H=3.0\)
\end{tabular}
\caption{Effects of fleet size across five demand levels.}
\label{fig:pooling_effect}
\end{figure}
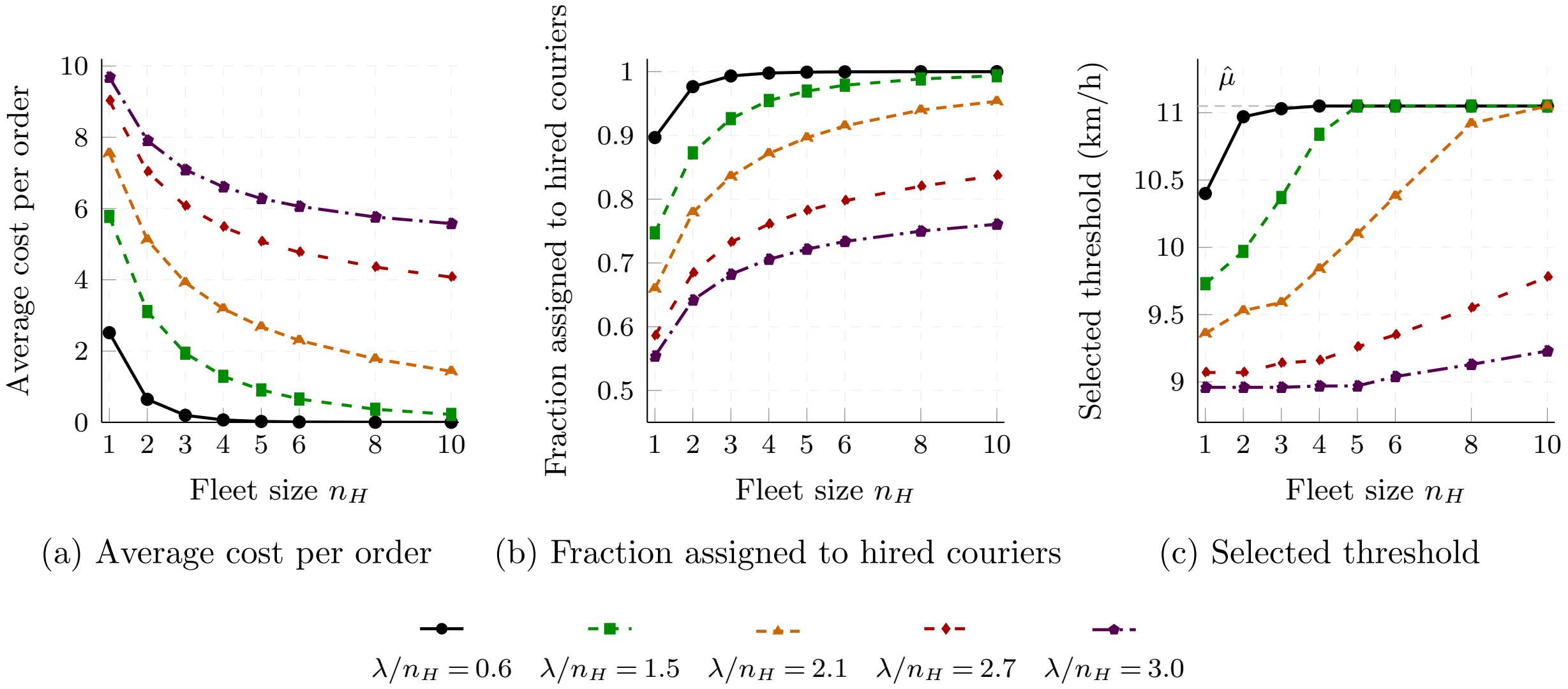

Figures~\ref{fig:pooling_effect}(a) and~\ref{fig:pooling_effect}(b) show that pooling more hired couriers in a zone yields substantial gains even when the arrival rate per hired courier is held fixed. A larger fleet increases the likelihood that at least one hired courier becomes available soon enough for the order to meet the threshold, allowing the platform to use hired courier capacity more extensively before outsourcing. Average cost consequently decreases and the fraction assigned to hired couriers increases at every demand level. At \(\lambda/n_H=2.1\), increasing the number of hired couriers from one to ten reduces average cost by 81.0\% and increases the fraction of orders assigned to hired couriers from 66.0\% to 95.3\%. Thus, the arrival rate per courier is useful for comparing demand levels but does not by itself characterize system congestion. Classical multiserver queueing analysis likewise shows that system scale changes waiting performance even at comparable utilization \citep{whitt1992understanding}. This scale effect is reinforced here because each assignment also changes service time and future courier availability.

Figure~\ref{fig:pooling_effect}(c) shows how the selected threshold responds to this pooling benefit. For \(\lambda/n_H\le2.1\), the selected threshold reaches its upper bound \(\hat{\mu}\) once the fleet is sufficiently large. The threshold policy then coincides with the myopic hired priority policy, indicating little value from reserving hired courier capacity. At \(\lambda/n_H\in\{2.7,3.0\}\), the threshold remains below \(\hat{\mu}\) even with ten hired couriers, so gig couriers continue to provide valuable capacity when the hired fleet is congested. A lookup table based only on \(\lambda/n_H\) would assign the same threshold to zones with different pooling opportunities. The threshold should instead be indexed jointly by the arrival rate per courier and the number of hired couriers serving the zone.
\FloatBarrier

\subsection{Comparison with Alternative Policies and the Offline Benchmark}
\label{sec:cg_comparison}

We first assess whether the threshold policy can capture the value of anticipating future hired courier availability while requiring little online computation. We compare it with the myopic hired priority policy and the lookahead assignment policy defined in Sections~\ref{sec:myopic_policy} and~\ref{sec:lookahead_policy}.

The lookahead policy uses \(L=3\), covering the current order and the next two arrivals, and estimates each expectation with 10 Monte Carlo samples. Each dispatch therefore evaluates up to 842 candidate actions, whereas the threshold policy makes a single comparison. The experiment contains the 60 cases from Section~\ref{sec:threshold_numerics} with \(n_H\in\{1,2,3,5\}\). For each comparison policy \(\pi\in\{\pi_0,\pi^L\}\), we report \(100(\rho^{\pi}-\rho^{\mathrm{th}})/\rho^{\mathrm{th}}\), where \(\rho^{\mathrm{th}}\) is the average cost of the selected threshold policy, so positive values favor the threshold policy.

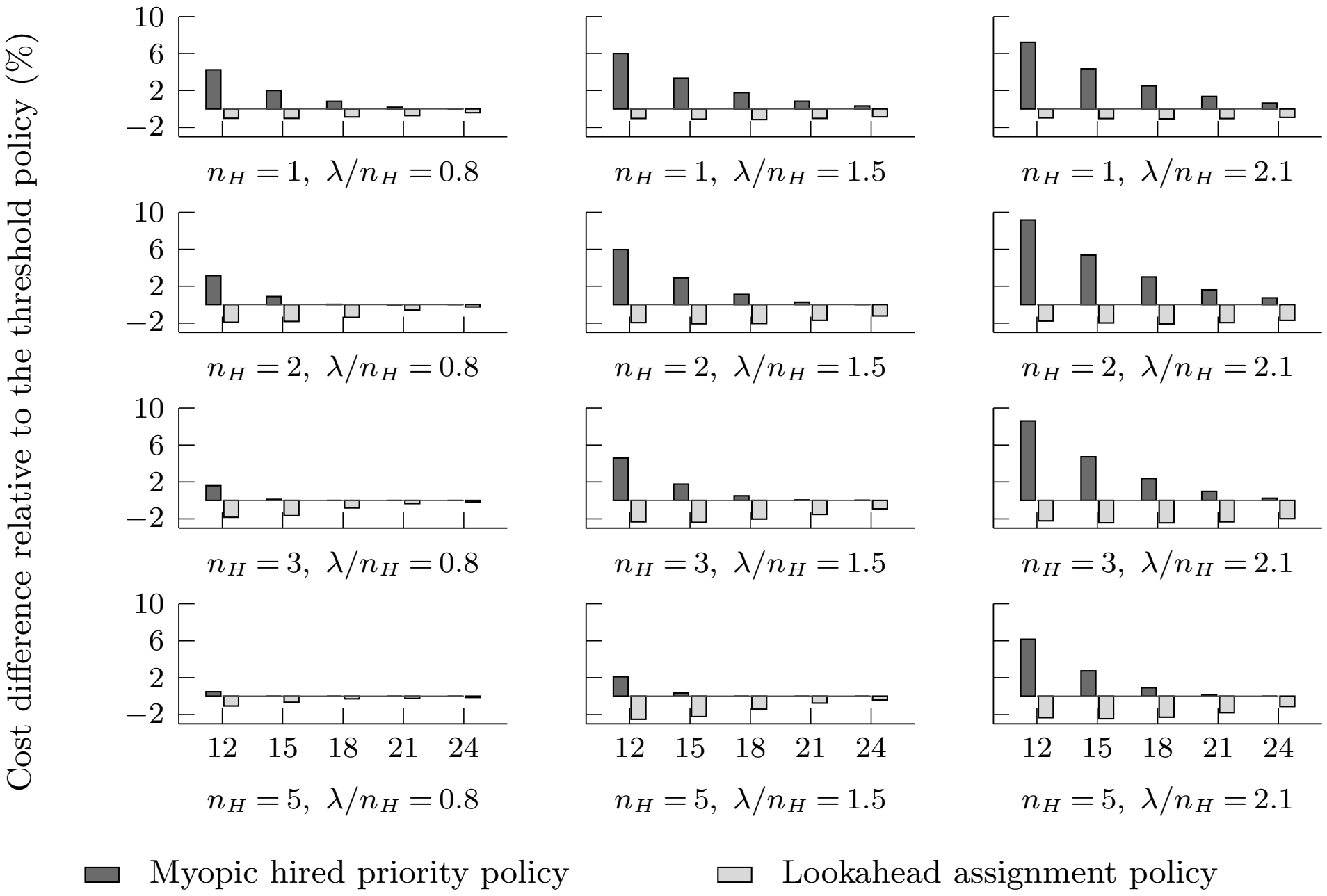
\begin{figure}[!htbp]
\centering
\begingroup
\newcommand{\policybars}[2]{%
    \addplot[ybar, bar width=4pt, bar shift=-2.4pt, draw=black, fill=black!58]
        table[x=gig_cost,y=myopic_gap_pct,col sep=comma]
        {TablesAndFigures/policy_comparison_final/gaps_n#1_load#2.csv};
    \addplot[ybar, bar width=4pt, bar shift=2.4pt, draw=black, fill=black!15]
        table[x=gig_cost,y=lookahead_gap_pct,col sep=comma]
        {TablesAndFigures/policy_comparison_final/gaps_n#1_load#2.csv};
    \addplot[black!70, sharp plot, line width=0.35pt, forget plot]
        coordinates {(12,0) (24,0)};
}
\begin{tikzpicture}
\begin{groupplot}[
    group style={
        group size=3 by 4,
        horizontal sep=0.75cm,
        vertical sep=0.72cm,
        xticklabels at=edge bottom,
        yticklabels at=edge left
    },
    width=0.285\textwidth,
    height=0.165\textwidth,
    ymin=-3,
    ymax=10,
    ytick={-2,2,6,10},
    symbolic x coords={12,15,18,21,24},
    xtick=data,
    axis x line*=bottom,
    axis y line*=left,
    axis line style={black, line width=0.35pt},
    tick align=inside,
    tick style={black, line width=0.3pt},
    tick label style={font=\scriptsize},
    enlarge x limits=0.18,
    clip=false
]

\nextgroupplot
\policybars{1}{0p8}
\nextgroupplot
\policybars{1}{1p5}
\nextgroupplot
\policybars{1}{2p1}

\nextgroupplot
\policybars{2}{0p8}
\nextgroupplot
\policybars{2}{1p5}
\nextgroupplot
\policybars{2}{2p1}

\nextgroupplot
\policybars{3}{0p8}
\nextgroupplot
\policybars{3}{1p5}
\nextgroupplot
\policybars{3}{2p1}

\nextgroupplot
\policybars{5}{0p8}
\nextgroupplot
\policybars{5}{1p5}
\nextgroupplot
\policybars{5}{2p1}

\end{groupplot}
\node[anchor=north, yshift=-2pt, font=\scriptsize] at (group c1r1.south) {$n_H=1,\ \lambda/n_H=0.8$};
\node[anchor=north, yshift=-2pt, font=\scriptsize] at (group c2r1.south) {$n_H=1,\ \lambda/n_H=1.5$};
\node[anchor=north, yshift=-2pt, font=\scriptsize] at (group c3r1.south) {$n_H=1,\ \lambda/n_H=2.1$};
\node[anchor=north, yshift=-2pt, font=\scriptsize] at (group c1r2.south) {$n_H=2,\ \lambda/n_H=0.8$};
\node[anchor=north, yshift=-2pt, font=\scriptsize] at (group c2r2.south) {$n_H=2,\ \lambda/n_H=1.5$};
\node[anchor=north, yshift=-2pt, font=\scriptsize] at (group c3r2.south) {$n_H=2,\ \lambda/n_H=2.1$};
\node[anchor=north, yshift=-2pt, font=\scriptsize] at (group c1r3.south) {$n_H=3,\ \lambda/n_H=0.8$};
\node[anchor=north, yshift=-2pt, font=\scriptsize] at (group c2r3.south) {$n_H=3,\ \lambda/n_H=1.5$};
\node[anchor=north, yshift=-2pt, font=\scriptsize] at (group c3r3.south) {$n_H=3,\ \lambda/n_H=2.1$};
\node[anchor=north, yshift=-13pt, font=\scriptsize] at (group c1r4.south) {$n_H=5,\ \lambda/n_H=0.8$};
\node[anchor=north, yshift=-13pt, font=\scriptsize] at (group c2r4.south) {$n_H=5,\ \lambda/n_H=1.5$};
\node[anchor=north, yshift=-13pt, font=\scriptsize] at (group c3r4.south) {$n_H=5,\ \lambda/n_H=2.1$};
\node[rotate=90, font=\footnotesize, anchor=south]
    at ([xshift=-0.55cm]current bounding box.west |- current bounding box.center)
    {Cost difference relative to the threshold policy (\%)};
\end{tikzpicture}

\vspace{-0.4em}
{\footnotesize
\begin{tabular}{@{}cc@{\hspace{1.4cm}}cc@{}}
\tikz{\draw[black, fill=black!58] (0,0) rectangle (0.32,0.14);} &
Myopic hired priority policy &
\tikz{\draw[black, fill=black!15] (0,0) rectangle (0.32,0.14);} &
Lookahead assignment policy
\end{tabular}
}
\endgroup
\caption{Comparison of online assignment policies across values of \(C_{\mathrm{gig}}\).}
\label{fig:policy_gap_bars}
\end{figure}

Figure~\ref{fig:policy_gap_bars} shows the value of accounting for delivery urgency and future hired courier availability. The myopic hired priority policy never outperforms the threshold policy and increases cost by up to 9.2\%. It is strictly more expensive in 46 of the 60 cases; in the remaining cases, the two policies make the same assignments. The cost increase is largest when demand is high and gig service is relatively inexpensive. In these cases, using a gig courier is an inexpensive way to preserve scarce hired courier capacity for later arrivals, an effect that the threshold policy captures and the myopic policy ignores. The threshold policy also comes within 1.4\% of the lookahead assignment policy on average, and within \rev{2.6\% in every case, while requiring far less computation at each dispatch}. \rev{In Appendix~\ref{app:lookahead-implementation}, we show that extending the lookahead to four orders reduces its cost by only 0.1\% on average, whereas the computation time per dispatch becomes about 20 times as long.} A simple real-time decision rule therefore captures much of the value of anticipating future arrivals.

To assess the combined value of advance information and flexible assignment, we compare the threshold policy with the offline benchmark detailed in Section~\ref{sec:offline_assignment_benchmark}.

The experiment contains 45 cases with \(n_H\in\{1,2,3\}\), \(\lambda/n_H\in\{0.8,1.5,2.1\}\), and \(C_{\mathrm{gig}}\in\{12,15,18,21,24\}\). We generate 20 realized order sequences of 240 hours per case, for a total of 900 scenarios. For each sequence, we simulate the selected threshold policy, include its courier duties among the initial columns, and apply column generation. The reported CG cost per order, \(\rho^{\mathrm{CG}}\), comes from solving the restricted master problem with integer variables over the final set of generated duties, not a proven optimum of the full offline problem.

Table~\ref{tab:cg_main} reports the results by fleet size and arrival rate per hired courier. Each row reports the average number of orders and the averages of \(\rho^{\mathrm{th}}\) and \(\rho^{\mathrm{CG}}\) over the five fixed outsourcing costs, each evaluated on 20 realized order sequences. From these row averages, the absolute cost difference is \(\rho^{\mathrm{th}}-\rho^{\mathrm{CG}}\), and the relative cost difference is \(100(\rho^{\mathrm{th}}-\rho^{\mathrm{CG}})/\rho^{\mathrm{th}}\). The relative cost advantage of the offline benchmark increases from at most 11.1\% with one hired courier to approximately 30\% with three. This advantage combines advance information with flexible assignment, and the experiment does not separate the two. Part of this increase also reflects the lower cost of the threshold policy with larger fleets. For example, at \(\lambda/n_H=0.8\), the absolute difference decreases from 0.21 to 0.12 as the fleet grows from one to three couriers. Across the rows of Table~\ref{tab:cg_main}, the absolute difference ranges from 0.12 to 1.20 cost units per order.

% Source: Results_new/03_cg_boundaryfix_full_rerun/table_main_threshold_vs_cg.csv
% Average over the five gig costs before computing differences from unrounded costs.
\begin{table}[!htbp]
\centering
\begin{threeparttable}
\caption{Threshold policy and offline benchmark.}
\label{tab:cg_main}
\footnotesize
\setlength{\tabcolsep}{4pt}
\begin{tabular*}{\textwidth}{@{\extracolsep{\fill}}S[table-format=1.0]S[table-format=1.1]S[table-format=1.1]S[table-format=4.0, group-separator={,}, group-minimum-digits=4]S[table-format=1.2]S[table-format=1.2]S[table-format=1.2]S[table-format=2.1]@{}}
\toprule
{\(n_H\)} & {\makecell{\(\lambda/n_H\)\\(orders/h)}} & {\makecell{\(\lambda\)\\(orders/h)}}
& {\makecell{Orders\\(no.)}}
& {\makecell{\(\rho^{\mathrm{th}}\)\\(cost/order)}}
& {\makecell{\(\rho^{\mathrm{CG}}\)\\(cost/order)}}
& {\makecell{Absolute cost\\difference (cost/order)}}
& {\makecell{Relative cost\\difference (\%)}} \\
\midrule
1 & 0.8 & 0.8 & 192 & 3.14 & 2.93 & 0.21 & 6.6 \\
 & 1.5 & 1.5 & 365 & 5.72 & 5.21 & 0.51 & 8.9 \\
 & 2.1 & 2.1 & 513 & 7.60 & 6.75 & 0.84 & 11.1 \\
\addlinespace
2 & 0.8 & 1.6 & 388 & 1.01 & 0.84 & 0.16 & 16.1 \\
 & 1.5 & 3.0 & 731 & 3.10 & 2.49 & 0.61 & 19.5 \\
 & 2.1 & 4.2 & 1018 & 5.14 & 4.04 & 1.10 & 21.5 \\
\addlinespace
3 & 0.8 & 2.4 & 587 & 0.42 & 0.30 & 0.12 & 29.4 \\
 & 1.5 & 4.5 & 1088 & 1.93 & 1.36 & 0.58 & 29.7 \\
 & 2.1 & 6.3 & 1515 & 3.91 & 2.72 & 1.20 & 30.6 \\
\bottomrule
\end{tabular*}
\begin{tablenotes}[flushleft]
\footnotesize
\item Notes. Each row reports averages over five fixed outsourcing costs and 20 realized order sequences per cost. The absolute and relative cost differences are \(\rho^{\mathrm{th}}-\rho^{\mathrm{CG}}\) and \(100(\rho^{\mathrm{th}}-\rho^{\mathrm{CG}})/\rho^{\mathrm{th}}\), respectively, computed from the row averages before rounding.
\end{tablenotes}
\end{threeparttable}
\end{table}

The computational burden of the benchmark also grows with fleet size. At a fixed arrival rate per courier, a larger fleet generates more orders over the horizon and makes the pricing problem more difficult to solve. The threshold policy instead uses current courier states and a threshold selected offline, providing a practical alternative for real-time dispatch.

\subsection{Trade-Off between Speed Pressure and Outsourcing}
\label{sec:cost_tradeoff}

\rev{To measure how much outsourcing cost the threshold policy incurs to reduce speed pressure, we separate the average cost into the speed pressure cost and the outsourcing cost and compare the two components with those of the myopic policy \(\pi_0\). The experiment uses the 60 cases with \(n_H\in\{1,2,3,5\}\), \(\lambda/n_H\in\{0.8,1.5,2.1\}\), and \(C_{\mathrm{gig}}\in\{12,15,18,21,24\}\).}

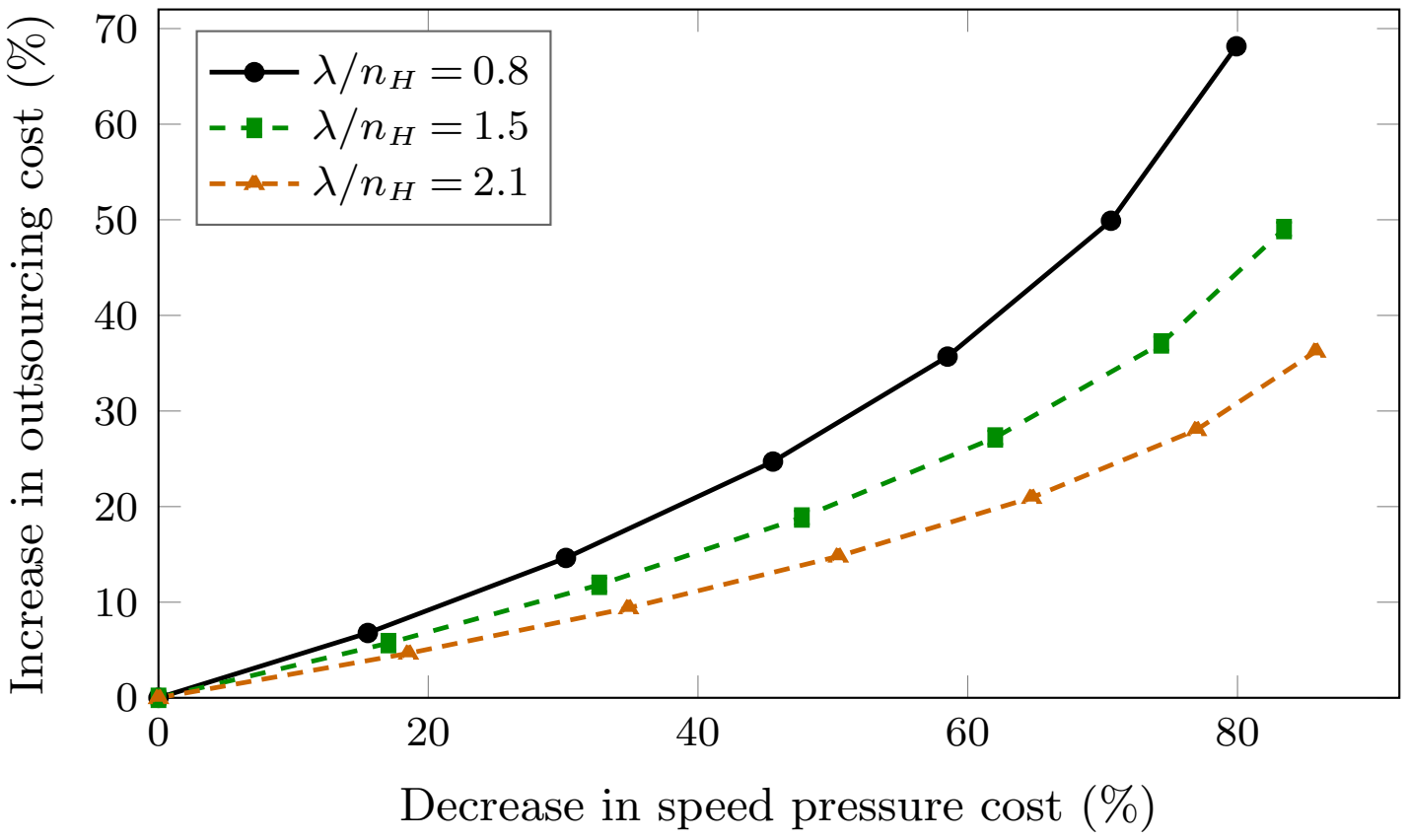
\begin{figure}[!htbp]
\centering
\begin{tikzpicture}
\begin{axis}[
    width=0.6\textwidth,
    height=6.2cm,
    xmin=0, xmax=92,
    ymin=0, ymax=72,
    xlabel={Decrease in speed pressure cost (\%)},
    ylabel={Increase in outsourcing cost (\%)},
    xtick={0,20,40,60,80},
    ytick={0,10,20,30,40,50,60,70},
    tick align=inside,
    legend pos=north west,
    legend cell align=left,
    legend style={font=\scriptsize, draw=black!60, fill=white, inner sep=2pt, row sep=-1pt},
    tick label style={font=\scriptsize},
    label style={font=\footnotesize},
    every axis plot/.append style={line width=0.9pt},
]
\addplot[black, solid, mark=*, mark size=1.5pt]
    coordinates {(0.00,0.00) (15.52,6.78) (30.21,14.63) (45.56,24.71) (58.50,35.69) (70.62,49.90) (79.92,68.15)};
\addlegendentry{\(\lambda/n_H=0.8\)}
\addplot[green!55!black, dashed, mark=square*, mark size=1.5pt]
    coordinates {(0.00,0.00) (17.05,5.72) (32.68,11.82) (47.70,18.86) (62.04,27.23) (74.35,37.07) (83.45,49.03)};
\addlegendentry{\(\lambda/n_H=1.5\)}
\addplot[orange!80!black, densely dashed, mark=triangle*, mark size=1.5pt]
    coordinates {(0.00,0.00) (18.53,4.65) (34.85,9.40) (50.40,14.80) (64.74,20.94) (76.96,28.03) (85.80,36.23)};
\addlegendentry{\(\lambda/n_H=2.1\)}
\end{axis}
\end{tikzpicture}
\caption{\rev{Trade-off between speed pressure and outsourcing costs across thresholds.}}
\label{fig:cost_components}
\end{figure}

\rev{Figure~\ref{fig:cost_components} plots the increase in outsourcing cost against the decrease in speed pressure cost, both relative to the myopic policy. Each curve corresponds to one demand level, and each point on a curve corresponds to one threshold. Each point is an average over the 20 cases with the same \(\lambda/n_H\), formed by four fleet sizes and five fixed outsourcing costs. Decreasing the threshold reduces the speed pressure cost with diminishing returns to outsourcing. At \(\lambda/n_H=2.1\), decreasing the threshold from \(\hat{\mu}\) to 10 km/h reduces the speed pressure cost by 35\% and increases outsourcing cost by 9\%. Decreasing it from 9 to 8 km/h reduces the speed pressure cost by only a further 21 percentage points but increases outsourcing cost by a further 15 percentage points. Each further decrease in the threshold outsources orders with lower implied speeds. Outsourcing such an order saves less speed pressure cost, so these savings eventually no longer offset the outsourcing cost. We also observe that the curves for higher demand lie below those for lower demand. This is because at higher demand, more orders wait behind an order assigned at high implied speed, so outsourcing it reduces the speed pressure cost more.}

% Generated by scripts/referee_checks/build_tradeoff_frontier.py from f_sensitivity_totals.npz.
% Points: thresholds [11.05, 10.5, 10.0, 9.5, 9.0, 8.5, 8.0] (km/h); each point averages 20 cases (n_H in {1,2,3,5}, C_gig in {12,...,24}).

\rev{To examine how the shape and magnitude of \(f\) affect the trade-off between speed pressure and outsourcing, we first change the shape of the baseline \(f\) in~\eqref{eq:linear_penalty} while keeping \(f(\hat{\mu})=7.06\), the value used in the calibration of \(C_{\mathrm{gig}}\). We change the slope ratio \(\kappa_2/\kappa_1\), move the breakpoint \(\bar{\mu}\), or replace the piecewise linear form with a quadratic function. We then change the magnitude of \(f\) by changing \(\kappa_2\) alone or by multiplying both \(\kappa_1\) and \(\kappa_2\) by 2 or 0.5. For each \(f\), we select the threshold \(u^*\) again and compare the threshold policy with the myopic policy. Table~\ref{tab:f-sensitivity} lists the parameters of each \(f\), with the changed values in bold, and reports the results. The mean selected threshold is the average of \(u^*\) over the 60 cases, and the maximum cost increase of the myopic policy is its largest cost increase relative to the threshold policy over these cases. The last two columns report the decrease in speed pressure cost and the increase in outsourcing cost under the threshold policy relative to the myopic policy, averaged over the cases in which the two policies have different costs.}

% Source: scripts/referee_checks/f_sensitivity_analysis.py, replaying the original 500 scenarios.
\begin{table}[!htbp]
\centering
\begin{threeparttable}
\caption{\rev{Sensitivity to the speed pressure cost.}}
\label{tab:f-sensitivity}
\footnotesize
\setlength{\tabcolsep}{4pt}
\begin{tabular*}{\textwidth}{@{\extracolsep{\fill}}S[table-format=1.2]S[table-format=1.2]S[table-format=1.2]S[table-format=2.2]S[table-format=2.2]S[table-format=2.1]S[table-format=2.1]S[table-format=2.1]@{}}
\toprule
{\(\kappa_1\)} & {\(\kappa_2\)} & {\(\bar{\mu}\) (km/h)} & {\(f(\hat{\mu})\)} & {\makecell{Mean selected\\threshold (km/h)}} & {\makecell{Max cost increase of\\myopic policy (\%)}}
& {\makecell{Decrease in speed\\pressure cost (\%)}} & {\makecell{Increase in\\outsourcing cost (\%)}} \\
\midrule
0.10 & 2.00 & 7.66 & 7.06 & 10.18 & 9.2 & 36.7 & 11.2 \\
\addlinespace
\bfseries 0.47 & \bfseries 1.69 & 7.66 & 7.06 & 9.98 & 10.1 & 28.8 & 14.1 \\
\bfseries 0.74 & \bfseries 1.47 & 7.66 & 7.06 & 9.72 & 11.6 & 28.3 & 18.0 \\
\bfseries 1.14 & \bfseries 1.14 & 7.66 & 7.06 & 9.10 & 18.4 & 36.1 & 32.3 \\
\addlinespace
\bfseries 0.08 & \bfseries 1.70 & \bfseries 7.00 & 7.06 & 9.97 & 11.3 & 36.4 & 13.8 \\
\bfseries 0.13 & \bfseries 2.58 & \bfseries 8.50 & 7.06 & 10.43 & 6.6 & 31.4 & 7.6 \\
\bfseries 0.16 & \bfseries 3.13 & \bfseries 9.00 & 7.06 & 10.54 & 5.2 & 27.3 & 5.9 \\
\addlinespace
\multicolumn{3}{c}{\(0.184(\mu-\check{\mu})^2\)} & 7.06 & 10.16 & 8.6 & 27.6 & 11.4 \\
\addlinespace
0.10 & \bfseries 1.00 & 7.66 & \bfseries 3.67 & 11.02 & 0.4 & 10.8 & 2.2 \\
0.10 & \bfseries 3.00 & 7.66 & \bfseries 10.45 & 9.36 & 21.3 & 55.6 & 20.2 \\
\addlinespace
\bfseries 0.05 & \bfseries 1.00 & 7.66 & \bfseries 3.53 & 11.03 & 0.3 & 8.1 & 1.5 \\
\bfseries 0.20 & \bfseries 4.00 & 7.66 & \bfseries 14.12 & 8.83 & 35.5 & 65.8 & 29.1 \\
\bottomrule
\end{tabular*}
\end{threeparttable}
\end{table}

\rev{Relative to the myopic policy, the threshold policy under the baseline \(f\) reduces the speed pressure cost by 37\% on average and increases outsourcing cost by 11\%. Under the six other shapes with increasing slope, it reduces the speed pressure cost by between 27\% and 36\% and increases outsourcing cost by between 6\% and 18\%. A linear \(f\) is the exception. Its slope below \(\bar{\mu}\) is 1.14 instead of 0.1, so orders with implied speeds below \(\bar{\mu}\) also incur a substantial speed pressure cost. The mean selected threshold therefore decreases from 10.18 to 9.10 km/h, and outsourcing cost increases by 32\%. Under every shape, the largest cost increase of the myopic policy relative to the threshold policy exceeds 5\%. Thus, the threshold policy keeps its advantage under every shape, and only a linear \(f\) changes the trade-off substantially.}

\rev{Doubling \(\kappa_1\) and \(\kappa_2\) makes urgency more costly relative to outsourcing, so the mean selected threshold decreases from 10.18 to 8.83 km/h. The threshold policy then reduces the speed pressure cost by 66\% on average and increases outsourcing cost by 29\%, and the myopic policy increases cost by up to 35.5\% relative to the threshold policy. Halving \(\kappa_1\) and \(\kappa_2\) has the opposite effect. The mean selected threshold increases to 11.03 km/h, close to \(\hat{\mu}\), and the threshold policy has the same cost as the myopic policy in 55 of the 60 cases. The myopic policy then increases cost by at most 0.3\%. Increasing \(\kappa_2\) to 3 or decreasing it to 1 has similar but smaller effects. Thus, a platform that places a higher value on reducing urgency selects a lower threshold and accepts a higher outsourcing cost in exchange for a larger reduction in speed pressure cost.}

\subsection{Using the Queueing Approximation to Reduce Threshold Search}
\label{sec:mq_threshold_screening}

We examine whether the queueing approximation in Section~\ref{sec:mmc_queueing_relaxation} can reduce the simulation effort needed to select a threshold without materially increasing policy cost. We compute $u_M$ from the optimal allocation $\alpha^*$ using~\eqref{eq:mq_search_center} and compare a local threshold search around $u_M$ with a search over the full grid.

The experiment uses the 30 cases with \(n_H=1\) and \(\lambda\in\{0.8,1.5,2.1\}\), or \(n_H=2\) and \(\lambda\in\{1.6,3.0,4.2\}\), combined with \(C_{\mathrm{gig}}\in\{12,15,18,21,24\}\). For each case, the full search applies Algorithm~\ref{alg:threshold-search} to the grid \(\mathcal U\) of 620 thresholds in Table~\ref{tab:parameters}. The reduced search changes only the grid to \(\mathcal U_M(\Delta):=\mathcal U\cap[u_M-\Delta,u_M+\Delta]\), keeping the simulation procedure and scenarios unchanged. Let \(u_{\mathrm{full}}^*\) and \(u_\Delta^*\) denote the thresholds selected from \(\mathcal U\) and \(\mathcal U_M(\Delta)\), respectively. We measure the loss from reducing the search range by the percentage increase in average cost relative to the full search, \(100[\widehat\rho(u_\Delta^*)-\widehat\rho(u_{\mathrm{full}}^*)]/\widehat\rho(u_{\mathrm{full}}^*)\), where \(\widehat\rho\) is the simulated average cost per order. We test \(\Delta\in\{0.5,1,2,3\}\) km/h. For each case, we solve the queueing approximation once before the search. Across the 30 cases, computing \(u_M\) took 1.91 seconds on average and at most 2.36 seconds. We provide the implementation details in Appendix~\ref{app:mmc-adjusted-computation}.

% Source: final queueing-guided threshold screening results.
\begin{table}[!htbp]
\centering
\begin{threeparttable}
\caption{Local threshold search with the queueing approximation.}
\label{tab:mq_threshold_screening}
\footnotesize
\setlength{\tabcolsep}{6pt}
\begin{tabular*}{\textwidth}{@{\extracolsep{\fill}}S[table-format=1.1]S[table-format=1.1]S[table-format=2.1]S[table-format=1.2]S[table-format=1.2]S[table-format=1.2]@{}}
\toprule
{\makecell{\(\Delta\)\\(km/h)}} &
{\makecell{\(\lambda/n_H\)\\(orders/h)}} &
{\makecell{Reduction in threshold\\evaluations (\%)}} &
{\makecell{Mean cost\\increase (\%)}} &
{\makecell{90th percentile of\\cost increase (\%)}} &
{\makecell{Max cost\\increase (\%)}} \\
\midrule
0.5 & 0.8 & 91.8 & 0.51 & 1.63 & 2.21 \\
& 1.5 & 91.8 & 1.16 & 3.56 & 3.58 \\
& 2.1 & 87.7 & 4.44 & 7.36 & 8.23 \\
\addlinespace
1.0 & 0.8 & 83.7 & 0.13 & 0.43 & 0.76 \\
& 1.5 & 83.7 & 0.43 & 1.60 & 1.63 \\
& 2.1 & 75.7 & 2.16 & 3.80 & 4.60 \\
\addlinespace
2.0 & 0.8 & 67.6 & 0.00 & 0.00 & 0.00 \\
& 1.5 & 67.6 & 0.00 & 0.00 & 0.00 \\
& 2.1 & 51.5 & 0.17 & 0.55 & 0.71 \\
\addlinespace
3.0 & 0.8 & 51.5 & 0.00 & 0.00 & 0.00 \\
& 1.5 & 51.5 & 0.00 & 0.00 & 0.00 \\
& 2.1 & 33.7 & 0.00 & 0.00 & 0.00 \\
\bottomrule
\end{tabular*}
\begin{tablenotes}[flushleft]
\footnotesize
\item Notes. Each row summarizes ten cases formed from two fleet sizes and five fixed outsourcing costs. Cost increase is \(100[\widehat\rho(u_\Delta^*)-\widehat\rho(u_{\mathrm{full}}^*)]/\widehat\rho(u_{\mathrm{full}}^*)\). Reduction in threshold evaluations is \(100[620-|\mathcal U_M(\Delta)|]/620\), averaged over cases.
\end{tablenotes}
\end{threeparttable}
\end{table}

Table~\ref{tab:mq_threshold_screening} shows that the useful reduction in the search range depends on demand. With \(\Delta=2\) km/h and the two lower arrival rates per courier, local grids centered at $u_M$ reduce threshold evaluations by 67.6\% and recover the full search cost in every case. At the highest arrival rate per courier, a reduction of 51.5\% limits the maximum cost increase to 0.71\%. Averaged over all 30 cases, the local grids reduce threshold evaluations by 62.2\% and increase cost by 0.06\% on average. The queueing approximation therefore removes most threshold evaluations, but a wider search window is appropriate when demand is high.

% !TEX root = ../manuscript.tex
\section{CONCLUSION}
\label{sec:conclusion}

This paper studies how a meal delivery platform can use gig couriers to limit the delivery urgency created when orders wait for busy hired couriers, while controlling outsourcing cost. We formulate an average-cost Markov decision process embedded at order arrivals, with service times that depend on the urgency generated by assignment decisions. A scalar implied speed threshold provides a tractable policy for this problem. The state process is stable under every threshold, and average cost is continuous in the threshold. The cost is also unimodal under shape conditions supported by the numerical experiments. \rev{When a zone has a single hired courier, every order has the same distance, and realized speed satisfies an upper bound, unimodality follows from the convexity of the speed pressure cost and the concavity of realized speed in implied speed, and a threshold policy is optimal.} \rev{In experiments calibrated with Meituan data, the myopic hired priority policy, which uses a hired courier whenever feasible, increases cost by up to 9.2\% relative to the best threshold policy, whereas the threshold policy comes within 1.4\% of the lookahead assignment policy on average while requiring far less computation at each dispatch. A simple threshold therefore captures much of the value of anticipating future courier availability.}

\rev{These results yield several insights for platforms. First, delivery urgency should enter the dispatch rule directly. Where the threshold and myopic policies differ, the threshold policy reduces the speed pressure cost by 37\% on average while increasing outsourcing cost by 11\%, and its advantage is largest when demand is high and gig service is inexpensive. Second, the platform should outsource only the most urgent orders. Each further decrease in the threshold outsources orders with lower implied speeds, which save less speed pressure cost, so decreasing the threshold reduces the speed pressure cost with diminishing returns to outsourcing. Third, the number of hired couriers in a zone matters beyond the arrival rate per courier: at the same arrival rate per courier, a zone with more hired couriers has substantially lower average cost and typically a higher selected threshold. Because the selected threshold also does not decrease with the fixed outsourcing cost and generally decreases with the arrival rate per hired courier, a platform can store thresholds in a lookup table indexed by these three quantities. Fourth, the threshold depends mainly on how much the platform is willing to pay in outsourcing cost to reduce urgency, and much less on the precise shape of the speed pressure cost, provided that this cost increases faster at higher implied speeds. If the platform places little value on reducing urgency, using a hired courier whenever feasible performs almost as well as the threshold policy, but the benefit of an urgency-aware rule grows quickly with this value: the myopic policy increases cost by at most 0.3\% when the speed pressure cost is halved but by up to 35.5\% when it is doubled. Finally, the lookup table needs only periodic updates. When demand changes by up to 25\%, retaining the original threshold increases cost by at most 0.27\% on average, and the queueing approximation reduces threshold evaluations by 62.2\% with a mean cost increase of 0.06\%.}

\rev{Directions for future research include integrating assignments within zones with courier reallocation across zones, order bundling, and route construction.}

\ACKNOWLEDGMENT{This research was supported by data provided by Meituan.}

\bibliographystyle{informs2014} 
\bibliography{liter} 

\begin{thebibliography}{61}
\providecommand{\natexlab}[1]{#1}
\providecommand{\url}[1]{\texttt{#1}}
\providecommand{\urlprefix}{URL }

\bibitem[{Adan \protect\BIBand{} Resing(2002)}]{adan2002queueing}
Adan I, Resing J (2002) Queueing theory. Lecture notes, Department of Mathematics and Computing Science, Eindhoven University of Technology, Eindhoven, Netherlands.

\bibitem[{Allon et~al.(2023)Allon, Cohen, \protect\BIBand{} Sinchaisri}]{allon2023impact}
Allon G, Cohen MC, Sinchaisri WP (2023) The impact of behavioral and economic drivers on gig economy workers. \emph{Manufacturing Service Oper. Management} 25(4):1376--1393.

\bibitem[{Arslan et~al.(2019)Arslan, Agatz, Kroon, \protect\BIBand{} Zuidwijk}]{arslan2019crowdsourced}
Arslan AM, Agatz N, Kroon L, Zuidwijk R (2019) Crowdsourced delivery—{A} dynamic pickup and delivery problem with ad hoc drivers. \emph{Transportation Sci.} 53(1):222--235.

\bibitem[{Auad et~al.(2026)Auad, Lagos, \protect\BIBand{} Lagos}]{auad2026data}
Auad R, Lagos F, Lagos T (2026) Data-driven optimization for meal delivery: A reinforcement learning approach for order-courier assignment and routing at {Meituan}. \emph{Transportation Sci.} Forthcoming.

\bibitem[{Bai et~al.(2019)Bai, So, Tang, Chen, \protect\BIBand{} Wang}]{bai2019coordinating}
Bai J, So KC, Tang CS, Chen X, Wang H (2019) Coordinating supply and demand on an on-demand service platform with impatient customers. \emph{Manufacturing Service Oper. Management} 21(3):556--570.

\bibitem[{Banerjee et~al.(2022)Banerjee, Erera, \protect\BIBand{} Toriello}]{Banerjee2022}
Banerjee D, Erera AL, Toriello A (2022) Fleet sizing and service region partitioning for same-day delivery systems. \emph{Transportation Sci.} 56(5):1327--1347.

\bibitem[{Banerjee et~al.(2025)Banerjee, Erera, \protect\BIBand{} Toriello}]{Banerjee2025}
Banerjee D, Erera AL, Toriello A (2025) Pricing and demand management for integrated same-day and next-day delivery systems. \emph{Transportation Sci.} 59(2):279--300.

\bibitem[{Behrendt et~al.(2023)Behrendt, Savelsbergh, \protect\BIBand{} Wang}]{behrendt2023prescriptive}
Behrendt A, Savelsbergh M, Wang H (2023) A prescriptive machine learning method for courier scheduling on crowdsourced delivery platforms. \emph{Transportation Sci.} 57(4):889--907.

\bibitem[{Benjaafar et~al.(2022)Benjaafar, Ding, Kong, \protect\BIBand{} Taylor}]{benjaafar2022labor}
Benjaafar S, Ding JY, Kong G, Taylor TA (2022) Labor welfare in on-demand service platforms. \emph{Manufacturing Service Oper. Management} 24(1):110--124.

\bibitem[{Cachon et~al.(2017)Cachon, Daniels, \protect\BIBand{} Lobel}]{cachon2017surge}
Cachon GP, Daniels KM, Lobel R (2017) The role of surge pricing on a service platform with self-scheduling capacity. \emph{Manufacturing Service Oper. Management} 19(3):368--384.

\bibitem[{Carlsson et~al.(2026)Carlsson, Lim, Liu, \protect\BIBand{} Yu}]{carlsson_etal26}
Carlsson JG, Lim SFWT, Liu S, Yu H (2026) Equitable delivery zoning for last-mile logistics: A framework validated with implementation. \emph{Manufacturing Service Oper. Management} Forthcoming.

\bibitem[{Carlsson et~al.(2024)Carlsson, Liu, Salari, \protect\BIBand{} Yu}]{carlsson_etal24}
Carlsson JG, Liu S, Salari N, Yu H (2024) Provably good region partitioning for on-time last-mile delivery. \emph{Oper. Res.} 72(1):91--109.

\bibitem[{Chen(2023)}]{chen2023investigating}
Chen CF (2023) Investigating the effects of job stress on the distraction and risky driving behaviors of food delivery motorcycle riders. \emph{Safety Health Work} 14(2):207--214.

\bibitem[{Chen \protect\BIBand{} Hu(2024)}]{chen2024courier}
Chen M, Hu M (2024) Courier dispatch in on-demand delivery. \emph{Management Sci.} 70(6):3789--3807.

\bibitem[{Christie \protect\BIBand{} Ward(2019)}]{christie2019health}
Christie N, Ward H (2019) The health and safety risks for people who drive for work in the gig economy. \emph{J. Transport Health} 13:115--127.

\bibitem[{Cui et~al.(2024)Cui, Lu, Sun, \protect\BIBand{} Golden}]{cui2024sooner}
Cui R, Lu Z, Sun T, Golden JM (2024) Sooner or later? {P}romising delivery speed in online retail. \emph{Manufacturing Service Oper. Management} 26(1):233--251.

\bibitem[{Dai \protect\BIBand{} Liu(2020)}]{dai2020workforce}
Dai H, Liu P (2020) Workforce planning for {O2O} delivery systems with crowdsourced drivers. \emph{Ann. Oper. Res.} 291(1):219--245.

\bibitem[{Dong et~al.(2021)Dong, Zhong, Xu, Tian, \protect\BIBand{} Feng}]{dong2021relationships}
Dong H, Zhong S, Xu S, Tian J, Feng Z (2021) The relationships between traffic enforcement, personal norms and aggressive driving behaviors among normal e-bike riders and food delivery e-bike riders. \emph{Transport Policy} 114:138--146.

\bibitem[{Dong \protect\BIBand{} Ibrahim(2020)}]{dong2020managing}
Dong J, Ibrahim R (2020) Managing supply in the on-demand economy: Flexible workers, full-time employees, or both? \emph{Oper. Res.} 68(4):1238--1264.

\bibitem[{Elvik(2013)}]{elvik2013reparameterisation}
Elvik R (2013) A re-parameterisation of the {P}ower {M}odel of the relationship between the speed of traffic and the number of accidents and accident victims. \emph{Accident Anal. Prevention} 50:854--860.

\bibitem[{Elvik et~al.(2019)Elvik, Vadeby, Hels, \protect\BIBand{} van Schagen}]{elvik2019updated}
Elvik R, Vadeby A, Hels T, van Schagen I (2019) Updated estimates of the relationship between speed and road safety at the aggregate and individual levels. \emph{Accident Anal. Prevention} 123:114--122.

\bibitem[{Eom \protect\BIBand{} Toriello(2026)}]{eom2025batching}
Eom M, Toriello A (2026) Batching and greedy policies: How good are they in dynamic matching? \emph{Manufacturing Service Oper. Management} 28(2):479--495.

\bibitem[{Fatehi \protect\BIBand{} Wagner(2022)}]{fatehi2022crowdsourcing}
Fatehi S, Wagner MR (2022) Crowdsourcing last-mile deliveries. \emph{Manufacturing Service Oper. Management} 24(2):791--809.

\bibitem[{Feng et~al.(2021)Feng, Kong, \protect\BIBand{} Wang}]{feng2021way}
Feng G, Kong G, Wang Z (2021) We are on the way: Analysis of on-demand ride-hailing systems. \emph{Manufacturing Service Oper. Management} 23(5):1237--1256.

\bibitem[{Hildebrandt et~al.(2026)Hildebrandt, Lesjak, Strauss, \protect\BIBand{} Ulmer}]{hildebrandt2026integrated}
Hildebrandt FD, Lesjak {\v{Z}}, Strauss A, Ulmer MW (2026) Integrated fleet and demand control for on-demand meal delivery platforms. \emph{Management Sci.} 72(2):932--954.

\bibitem[{{INFORMS TSL Data-Driven Research Challenge}(2024)}]{INFORMSTSL_Meituan_Challenge_2024}
{INFORMS TSL Data-Driven Research Challenge} (2024) {Meituan-INFORMS-TSL-Research-Challenge}. Accessed August 5, 2025, \url{https://github.com/meituan/Meituan-INFORMS-TSL-Research-Challenge}.

\bibitem[{Jacquillat \protect\BIBand{} Lo(2024)}]{jacquillat2024subpath}
Jacquillat A, Lo S (2024) Subpath-based column generation for electric vehicle routing problems. Preprint, submitted July 2, \url{https://arxiv.org/abs/2407.02640}.

\bibitem[{Kavta et~al.(2026)Kavta, {Sharif Azadeh}, \protect\BIBand{} {Homem de Almeida Correia}}]{kavta2026hidden}
Kavta K, {Sharif Azadeh} S, {Homem de Almeida Correia} G (2026) The hidden cost of fast delivery: Consumer willingness to trade delivery time and cost for food delivery rider safety. \emph{Transport Policy} 187:104265.

\bibitem[{Kavta et~al.(2025)Kavta, {Sharif Azadeh}, Maknoon, Wang, \protect\BIBand{} {Homem de Almeida Correia}}]{kavta2025estimating}
Kavta K, {Sharif Azadeh} S, Maknoon Y, Wang Y, {Homem de Almeida Correia} G (2025) Estimating the value of safety against road crashes: A stated preference experiment on route choice of food delivery riders. \emph{Transportation Res. Part C: Emerging Tech.} 179:105272.

\bibitem[{{KC} \protect\BIBand{} Terwiesch(2009)}]{kc2009workload}
{KC} DS, Terwiesch C (2009) Impact of workload on service time and patient safety: An econometric analysis of hospital operations. \emph{Management Sci.} 55(9):1486--1498.

\bibitem[{{KC} \protect\BIBand{} Terwiesch(2012)}]{kc2012econometric}
{KC} DS, Terwiesch C (2012) An econometric analysis of patient flows in the cardiac intensive care unit. \emph{Manufacturing Service Oper. Management} 14(1):50--65.

\bibitem[{Liang et~al.(2025)Liang, Mereddy, Li, Qin, \protect\BIBand{} Varma}]{liang2025travel}
Liang S, Mereddy VR, Li B, Qin J, Varma P (2025) How {DoorDash} achieves fast travel estimates. Accessed September 7, 2026, \url{https://careersatdoordash.com/blog/doordash-fast-travel-estimates/}.

\bibitem[{Liang et~al.(2024)Liang, Luo, Duan, Li, Liao, Feng, Zhao, Ren, Ding, Cha, Zhou, Situ, Hao, Xing, Yin, He, Sun, Zheng, Feng, Sun, Chen, Zheng, \protect\BIBand{} Wang}]{liang2024meituan}
Liang Y, Luo H, Duan H, Li D, Liao H, Feng J, Zhao J, Ren H, Ding X, Cha Y, Zhou Q, Situ C, Hao J, Xing K, Yin F, He R, Sun Y, Zheng Y, Feng Y, Sun Z, Chen J, Zheng J, Wang L (2024) {Meituan}'s real-time intelligent dispatching algorithms build the world's largest minute-level delivery network. \emph{INFORMS J. Appl. Analytics} 54(1):84--101.

\bibitem[{Liu et~al.(2021)Liu, He, \protect\BIBand{} Shen}]{liu2021ontime}
Liu S, He L, Shen ZJM (2021) On-time last-mile delivery: Order assignment with travel-time predictors. \emph{Management Sci.} 67(7):4095--4119.

\bibitem[{Liu \protect\BIBand{} Luo(2023)}]{liu2023demand}
Liu S, Luo Z (2023) On-demand delivery from stores: Dynamic dispatching and routing with random demand. \emph{Manufacturing Service Oper. Management} 25(2):595--612.

\bibitem[{Lobel et~al.(2024)Lobel, Martin, \protect\BIBand{} Song}]{lobel2024employees}
Lobel I, Martin S, Song H (2024) Frontiers in operations: Employees vs. contractors: An operational perspective. \emph{Manufacturing Service Oper. Management} 26(4):1306--1322.

\bibitem[{Mao et~al.(2022)Mao, Ming, Rong, Tang, \protect\BIBand{} Zheng}]{mao2022ondemand}
Mao W, Ming L, Rong Y, Tang CS, Zheng H (2022) On-demand meal delivery platforms: Operational level data and research opportunities. \emph{Manufacturing Service Oper. Management} 24(5):2535--2542.

\bibitem[{{Meituan}(2021)}]{meituan2021assignment}
{Meituan} (2021) How orders are assigned to couriers (in {Chinese}). Accessed August 25, 2026, \url{https://www.meituan.com/news/NN25011005301105X}.

\bibitem[{{Meituan}(2025)}]{meituan2025eta}
{Meituan} (2025) How is the estimated delivery time calculated? (in {Chinese}). Accessed August 25, 2026, \url{https://www.meituan.com/news/NN250825131002446}.

\bibitem[{{Meituan}(2026)}]{meituan2026algorithm}
{Meituan} (2026) Optimizing algorithm governance and protecting couriers' lawful rights (in {Chinese}). Accessed August 25, 2026, \url{https://www.meituan.com/news/NN260616186003415}.

\bibitem[{Meyn \protect\BIBand{} Tweedie(1993)}]{meyn1993markov}
Meyn SP, Tweedie RL (1993) \emph{Markov Chains and Stochastic Stability} (Springer-Verlag, London).

\bibitem[{Moyal \protect\BIBand{} Perry(2022)}]{moyal2022stability}
Moyal P, Perry O (2022) Stability of parallel server systems. \emph{Oper. Res.} 70(4):2456--2476.

\bibitem[{Oblander \protect\BIBand{} Jerath(2026)}]{oblander2026nonlinear}
Oblander S, Jerath K (2026) The nonlinear impact of promised delivery time on online purchasing. \emph{Manufacturing Service Oper. Management} 28(4):1051--1067.

\bibitem[{Puterman(2014)}]{puterman2014markov}
Puterman ML (2014) \emph{{Markov} Decision Processes: Discrete Stochastic Dynamic Programming} (John Wiley \& Sons, Hoboken, NJ).

\bibitem[{Qi et~al.(2018)Qi, Li, Liu, \protect\BIBand{} Shen}]{qi2018shared}
Qi W, Li L, Liu S, Shen ZJM (2018) Shared mobility for last-mile delivery: Design, operational prescriptions, and environmental impact. \emph{Manufacturing Service Oper. Management} 20(4):737--751.

\bibitem[{Salari et~al.(2022)Salari, Liu, \protect\BIBand{} Shen}]{salari2022realtime}
Salari N, Liu S, Shen ZJM (2022) Real-time delivery time forecasting and promising in online retailing: When will your package arrive? \emph{Manufacturing Service Oper. Management} 24(3):1421--1436.

\bibitem[{Shen et~al.(2020)Shen, Zhang, Lv, Wei, \protect\BIBand{} Sun}]{shen2020application}
Shen X, Zhang F, Lv H, Wei S, Sun Z (2020) The application and extension of the theory of planned behavior to an analysis of delivery riders’ red-light running behavior in {China}. \emph{Accident Anal. Prevention} 144:105640.

\bibitem[{Tao et~al.(2021)Tao, Dai, Jiang, \protect\BIBand{} Chen}]{tao2021dispatch}
Tao J, Dai H, Jiang H, Chen W (2021) Dispatch optimisation in {O2O} on-demand service with crowd-sourced and in-house drivers. \emph{Internat. J. Production Res.} 59(20):6054--6068.

\bibitem[{Taylor(2018)}]{taylor2018ondemand}
Taylor TA (2018) On-demand service platforms. \emph{Manufacturing Service Oper. Management} 20(4):704--720.

\bibitem[{{Uber}(2026)}]{uber2026accountaccess}
{Uber} (2026) Understanding why drivers and delivery people can lose access to their accounts. Accessed August 10, 2026, \url{https://www.uber.com/us/en/drive/driver-app/deactivation-review/}.

\bibitem[{Ulmer \protect\BIBand{} Savelsbergh(2020)}]{ulmer2020workforce}
Ulmer MW, Savelsbergh M (2020) Workforce scheduling in the era of crowdsourced delivery. \emph{Transportation Sci.} 54(4):1113--1133.

\bibitem[{Ulmer et~al.(2021)Ulmer, Thomas, Campbell, \protect\BIBand{} Woyak}]{ulmer2021restaurant}
Ulmer MW, Thomas BW, Campbell AM, Woyak N (2021) The restaurant meal delivery problem: Dynamic pickup and delivery with deadlines and random ready times. \emph{Transportation Sci.} 55(1):75--100.

\bibitem[{Wang et~al.(2026{\natexlab{a}})Wang, Chen, Liu, \protect\BIBand{} Wang}]{wang2025dispatching}
Wang H, Chen M, Liu S, Wang S (2026{\natexlab{a}}) Value of dispatching flexibility in on-demand delivery. \emph{Transportation Sci.} Forthcoming.

\bibitem[{Wang et~al.(2026{\natexlab{b}})Wang, Delage, \protect\BIBand{} Coelho}]{wang2026data}
Wang S, Delage E, Coelho LC (2026{\natexlab{b}}) Data-driven stochastic vehicle routing problems with deadlines under decision-dependent travel time. \emph{Manufacturing Service Oper. Management} Forthcoming.

\bibitem[{Wang et~al.(2026{\natexlab{c}})Wang, He, Qi, \protect\BIBand{} Minner}]{wang2026dispatchhold}
Wang Y, He L, Qi Z, Minner S (2026{\natexlab{c}}) Dispatch or hold? {A}n inverse optimization and reinforcement learning approach for multiobjective on-demand delivery. \emph{Transportation Sci.} Forthcoming.

\bibitem[{Whitt(1992)}]{whitt1992understanding}
Whitt W (1992) Understanding the efficiency of multi-server service systems. \emph{Management Sci.} 38(5):708--723.

\bibitem[{Xu et~al.(2022)Xu, Tan, \protect\BIBand{} Netessine}]{xu2022workload}
Xu Y, Tan TF, Netessine S (2022) The impact of workload on operational risk: Evidence from a commercial bank. \emph{Management Sci.} 68(4):2668--2693.

\bibitem[{Yildiz \protect\BIBand{} Savelsbergh(2019)}]{yildiz2019provably}
Yildiz B, Savelsbergh M (2019) Provably high-quality solutions for the meal delivery routing problem. \emph{Transportation Sci.} 53(5):1372--1388.

\bibitem[{Zhang et~al.(2026)Zhang, Tang, Ming, \protect\BIBand{} Cheng}]{zhang2026reducing}
Zhang W, Tang CS, Ming L, Cheng Y (2026) Reducing traffic incidents in meal deliveries: Penalize the platform or its independent drivers? \emph{Manufacturing Service Oper. Management} 28(6):1749--1766.

\bibitem[{Zhao et~al.(2024)Zhao, Papier, \protect\BIBand{} Teo}]{zhao2024market}
Zhao Y, Papier F, Teo CP (2024) Market thickness in online food delivery platforms: The impact of food processing times. \emph{Manufacturing Service Oper. Management} 26(3):853--872.

\bibitem[{Zheng et~al.(2019)Zheng, Ma, Guo, Cheng, \protect\BIBand{} Zhang}]{zheng2019crash}
Zheng Y, Ma Y, Guo L, Cheng J, Zhang Y (2019) Crash involvement and risky riding behaviors among delivery riders in {China}: {T}he role of working conditions. \emph{Transportation Res. Record} 2673(4):1011--1022.

\end{thebibliography}

% !TEX root = ../manuscript.tex
% E-companion: pages ec1, ec2, ...; sections, equations, tables, figures, algorithms, and propositions numbered EC.1, EC.2, ...
% Blind review: keep author names out of the e-companion running head.
\ECRUNAUTHOR{}
\ECAUpunct{}
\ECSwitch
\ECHead{Electronic Companion}
\begin{APPENDICES}
% APPENDICES resets section numbers to letters; restore the EC numbering.
\ECHowSections
\setcounter{algorithm}{0}
\renewcommand{\thealgorithm}{EC.\arabic{algorithm}}
% Keep spare page space at the bottom instead of stretching headings and floats.
\raggedbottom
\setlength{\textfloatsep}{12pt plus 2pt minus 2pt}
\setlength{\intextsep}{12pt plus 2pt minus 2pt}
\setlength{\floatsep}{12pt plus 2pt minus 2pt}
\makeatletter
\setlength{\@fptop}{0pt}
\setlength{\@fpsep}{12pt}
\setlength{\@fpbot}{0pt plus 1fil}
\makeatother
% Separate hyperlink targets for the e-companion.
\renewcommand{\theHsection}{ec.\arabic{section}}
\renewcommand{\theHsubsection}{\theHsection.\arabic{subsection}}
\renewcommand{\theHsubsubsection}{\theHsubsection.\arabic{subsubsection}}
\renewcommand{\theHfigure}{ec.figure.\arabic{figure}}
\renewcommand{\theHtable}{ec.table.\arabic{table}}
\renewcommand{\theHalgorithm}{ec.algorithm.\arabic{algorithm}}
\renewcommand{\theHequation}{ec.equation.\arabic{equation}}
\renewcommand{\theHproposition}{ec.proposition.\arabic{proposition}}

\section[Calibration with Meituan data]{Calibration with Meituan Data}
\label{app:data-processing}

We use Meituan waybill records from the \citet{INFORMSTSL_Meituan_Challenge_2024} to calibrate the relationship between an order's implied speed and the courier's realized operating speed. For calibration, we use the courier's acceptance time (\texttt{grab\_time}) as a proxy for the service start. Both empirical speed measures use this reference and cover the pickup and delivery portions of the order.

The sample consists of 568{,}099 accepted waybills with valid timestamps and location fields. For each waybill, the route distance runs from the recorded courier location through the merchant to the customer. Each route leg is computed via the Haversine formula and multiplied by 1.3 to approximate travel on urban roads. These distances serve only to compute the two speeds and do not determine $F_D$.

The realized speed is the route distance divided by the time from acceptance to delivery completion (\texttt{arrive\_time}), and the implied speed is the route distance divided by the time from acceptance to the estimated delivery time (\texttt{estimate\_arrived\_time}); both are measured in km/h. We drop observations with nonpositive time intervals, distances, or speeds, and trim the top and bottom 0.5\% of each speed variable to limit the influence of recording errors, leaving 558{,}520 orders for calibration.

Because the tails of the implied speed distribution contain relatively few observations, groups of equal width would give imprecise medians in the tails. We therefore sort the cleaned sample by implied speed, divide it into 100 groups of approximately equal size, and compute the median implied and realized speed within each group. Figure~\ref{fig:implied_real} plots these representative points together with the fitted line:
\begin{equation}
\label{eq:linear_speed_map}
    v(\mu) = 1.001\mu + 1.49,
\end{equation}
where \(v(\mu)\) is the fitted realized speed at implied speed \(\mu\). We set \(\check{\mu}=4.86\), \(\bar{\mu}=7.66\), and \(\hat{\mu}=11.05\) as the median, 90th percentile, and 99th percentile of the implied speed distribution. Using the 99th percentile for \(\hat{\mu}\) keeps the few largest observations from determining the range of implied speeds.

\rev{Table~\ref{tab:implied-speed-ranges} summarizes the orders in the ranges that these values define. An order is late if its delivery completion time exceeds its estimated delivery time. The fraction of late orders and mean lateness both increase across the ranges, and they increase faster above \(\bar{\mu}\): within \([\check{\mu},\hat{\mu}]\), each additional km/h of implied speed adds 0.12 minutes of mean lateness below \(\bar{\mu}\) and 0.43 minutes above it. Above an implied speed of about 12.5 km/h, median realized speed no longer increases and more than half of orders are late. The range \([\check{\mu},\hat{\mu}]\) used in the model therefore excludes these implied speeds.}

\begin{table}[!htbp]
\centering
\caption{\rev{Orders by implied speed range.}}
\label{tab:implied-speed-ranges}
\footnotesize
\setlength{\tabcolsep}{7pt}
\begin{tabular*}{\textwidth}{@{\extracolsep{\fill}}lS[table-format=2.1]S[table-format=2.1]S[table-format=1.2]S[table-format=2.1]@{}}
\toprule
Implied speed \(\mu\) & {Orders (\%)} & {Late orders (\%)} & {Mean lateness (min)} & {Median realized speed (km/h)} \\
\midrule
\(\mu\le\check{\mu}\) & 49.9 & 9.9 & 0.38 & 4.9 \\
\(\check{\mu}<\mu\le\bar{\mu}\) & 40.1 & 17.5 & 0.72 & 7.6 \\
\(\bar{\mu}<\mu\le\hat{\mu}\) & 9.0 & 25.4 & 1.35 & 10.3 \\
\(\mu>\hat{\mu}\) & 1.0 & 45.5 & 3.44 & 12.5 \\
\bottomrule
\end{tabular*}
\begin{minipage}{\textwidth}
\footnotesize\vspace{2pt}
\textit{Note.} Results summarize the 558,520 orders in the calibration sample. Mean lateness counts on-time orders as zero.
\end{minipage}
\end{table}

\FloatBarrier

\section[Proofs]{Proofs}
\label{app:dynamic-model-proofs}

We provide the details omitted from Sections~\ref{sec:system_dynamics}, \ref{sec:threshold_policy}, and~\ref{sec:clairvoyant_lb}, following the order of the corresponding results in the main text.

\subsection{Proof of Proposition~\ref{prop:stationary_optimal_exists}}
\label{app:proof-stationary-policy}

Let \(\hat{x}:=\hat{d}/\check{\mu}\) and \(\varepsilon:=e^{-\lambda \hat{x}}\), as in Lemma~\ref{lem:ergodic_cycle_threshold_c}. Suppose an order of distance \(d\) is assigned to a hired courier with residual busy time \(x\le b_{\hat{\mu}}(d)\). Because \(v(\mu)\ge\mu\), the courier's residual busy time immediately after the assignment satisfies
\[
x+S(x,d)\le x+\frac{d}{\mu(x,d)}=\frac{d}{\check{\mu}}\le \hat{x},
\]
so every order assigned to a hired courier is completed by its deadline. Other couriers' residual busy times only decrease. Consequently, the state process never leaves \([0,\hat{x}]^{n_H}\), and this set contains every state reachable from the empty state.

Let \(Q(\cdot\mid \mathbf{x},d,a)\) be the transition kernel for the next state, conditional on the current state, order distance, and action. If the next interarrival time is at least \(\hat{x}\), every hired courier is available by the next arrival. Therefore,
\(Q(\{\mathbf{0}\}\mid \mathbf{x},d,a)\ge e^{-\lambda \hat{x}}=\varepsilon>0\)
for every reachable \(\mathbf{x}\), every \(d\in[\check{d},\hat{d}]\), and every \(a\in\mathcal A(\mathbf{x},d)\). Under this minorization condition, each feasible kernel can be decomposed as
\(Q(\mathcal E\mid \mathbf{x},d,a)=\varepsilon\,\mathbf 1\{\mathbf{0}\in\mathcal E\}+(1-\varepsilon)\widetilde Q(\mathcal E\mid \mathbf{x},d,a)\)
for every Borel set \(\mathcal E\), where \(\widetilde Q\) is a probability kernel.

The one-stage cost is bounded by
\(\bar c:=\max\{C_{\mathrm{gig}}+\vartheta \hat{d},\hat{d}\max_{\mu\in[\check{\mu},\hat{\mu}]}f(\mu)\}\).
The feasible action set is finite and nonempty, and its graph, the cost function, and the transition kernel are measurable. For a bounded measurable function \(h\), define the Bellman operator
\[
(\mathcal Th)(\mathbf{x})
:=
\mathbb E_D\!\left[
\min_{a\in\mathcal A(\mathbf{x},D)}
\left\{
\operatorname{cost}(\mathbf{x},D,a)
+\int_{\mathcal X}h(\mathbf{x}')Q(\mathrm d\mathbf{x}'\mid \mathbf{x},D,a)
\right\}
\right].
\]
We establish the contraction directly for the transition kernels above; \citet[Theorem~8.5.2]{puterman2014markov} gives the corresponding argument for finite state spaces. For bounded measurable \(h_1\) and \(h_2\), let \(\operatorname{sp}(h):=\sup_{\mathbf{x}} h(\mathbf{x})-\inf_{\mathbf{x}} h(\mathbf{x})\). Because \(\widetilde Q\) is a probability kernel, the integral of \(h_1-h_2\) under \(\widetilde Q\) lies between \(\inf_{\mathbf{x}'}(h_1-h_2)(\mathbf{x}')\) and \(\sup_{\mathbf{x}'}(h_1-h_2)(\mathbf{x}')\). The minorization condition therefore gives bounds that hold for every feasible action. Taking minima over actions and averaging over \(D\) preserves these bounds:
\[
\begin{aligned}
(\mathcal Th_1)(\mathbf{x})-(\mathcal Th_2)(\mathbf{x})
&\ge \varepsilon(h_1-h_2)(\mathbf{0})+(1-\varepsilon)\inf_{\mathbf{x}'}(h_1-h_2)(\mathbf{x}'),\\
(\mathcal Th_1)(\mathbf{x})-(\mathcal Th_2)(\mathbf{x})
&\le \varepsilon(h_1-h_2)(\mathbf{0})+(1-\varepsilon)\sup_{\mathbf{x}'}(h_1-h_2)(\mathbf{x}').
\end{aligned}
\]
Subtracting these uniform bounds yields
\[
\operatorname{sp}(\mathcal Th_1-\mathcal Th_2)
\le
(1-\varepsilon)\operatorname{sp}(h_1-h_2).
\]
Thus, \(\mathcal T\) is a contraction with respect to the span seminorm, with modulus \(1-\varepsilon\), on bounded measurable functions modulo additive constants. Define the normalized operator \((\widetilde{\mathcal T}h)(\mathbf{x}):=(\mathcal Th)(\mathbf{x})-(\mathcal Th)(\mathbf{0})\) on functions satisfying \(h(\mathbf{0})=0\). The span seminorm is a norm on this normalized space, which is complete, and the preceding inequality makes \(\widetilde{\mathcal T}\) a contraction. The Banach fixed-point theorem therefore gives a bounded measurable fixed point \(h\). Setting \(\rho^*:=(\mathcal Th)(\mathbf{0})\) yields \(\mathcal Th=\rho^*+h\), which is the optimality equation~\eqref{eq:acoe}.

Choose the action with the smallest index among the pointwise minimizers in~\eqref{eq:acoe}. Because the action set is finite, this choice defines a measurable deterministic stationary selector, denoted by \(\pi^*\). Fix an initial state \(\mathbf{X}_1=\mathbf{x}\in\mathcal X\). For any feasible dispatch policy and any \(n\ge1\), repeated application of the optimality equation gives
\[
\mathbb E\!\left[\sum_{k=1}^{n} C_k\right]
\ge
n\rho^*+h(\mathbf{x})-\mathbb E[h(\mathbf{X}_{n+1})].
\]
Because \(h\) is bounded, division by \(n\) and passage to the limit show that every feasible dispatch policy has long-run average cost at least \(\rho^*\). Under \(\pi^*\), equality holds at each decision epoch, so its average cost converges to \(\rho^*\). Hence, \(\rho^{\pi^*}=\rho^*\le\rho^\pi\) for every feasible dispatch policy \(\pi\), proving the proposition. \Halmos

\subsection{Proof of Lemma~\ref{lem:ergodic_cycle_threshold_c}}
\label{app:proof-threshold-stability}

Because \(b_u(d)\le b_{\hat{\mu}}(d)\), every hired assignment under \(\pi^u\) is feasible. By the argument in Appendix~\ref{app:proof-stationary-policy}, the selected courier's residual busy time immediately after such an assignment is at most \(\hat{x}\), and other couriers' residual busy times only decrease. Induction therefore gives \(\mathbf{X}_k\in[0,\hat{x}]^{n_H}\) for all \(k\).

The same bound makes the empty state a regeneration state. From any state in \([0,\hat{x}]^{n_H}\), if the next interarrival time satisfies \(Y_k\ge \hat{x}\), all hired couriers are available by the time the next order arrives and \(\mathbf{X}_{k+1}=\mathbf{0}\). Since \(Y_k\sim\mathrm{Exp}(\lambda)\), this event has probability \(e^{-\lambda \hat{x}}=\varepsilon\), uniformly over the current state. The number of arrivals until the process returns to \(\mathbf{0}\) is therefore dominated by a geometric random variable with success probability \(\varepsilon\), so its mean is at most \(1/\varepsilon\). The empty state is regenerative with finite mean return time, implying positive Harris recurrence; the positive probability of returning to \(\mathbf{0}\) in one step also gives aperiodicity.\nobreak\Halmos

\subsection{Proof of Proposition~\ref{prop:continuity_rho}}
\label{app:proof-threshold-continuity}

For \(n\ge1\), let
\(\rho_n(u):=n^{-1}\mathbb E_{\mathbf{0}}^{\pi^u}[\sum_{k=1}^{n}C_k]\)
be the average cost over the first \(n\) arrivals under threshold \(u\). Fix \(n\) and a sequence \(u_j\to u\). Couple the corresponding systems using the same order distances and interarrival times. As long as \(\pi^{u_j}\) and \(\pi^u\) make the same decisions, their states coincide. At a common state, the decisions of \(\pi^{u_j}\) and \(\pi^u\) for the arriving order differ for infinitely many \(j\) only if its implied speed equals \(u\).

If the smallest residual busy time is zero, the implied speed is \(\check{\mu}\), and every threshold \(u\in[\check{\mu},\hat{\mu}]\) assigns the order to a hired courier. If it is positive, the implied speed is a continuous and strictly monotone function of the current order distance among the distances for which the hired assignment is feasible. Conditional on the common history, the distance is independent of the state and has the atomless distribution \(F_D\). A threshold tie therefore has probability zero.

By a union bound over the first \(n\) arrivals, the coupled systems almost surely make the same first \(n\) decisions for all sufficiently large \(j\). Their costs then converge pathwise. Since the one-stage cost is uniformly bounded, dominated convergence gives \(\rho_n(u_j)\to\rho_n(u)\), so \(\rho_n\) is continuous.

We next pass to the long-run cost. Let \(Q_u\) be the state transition kernel under \(\pi^u\), and let \(\nu_u\) be its stationary distribution. The bounds \(\hat{x}\) and \(\varepsilon\) in Lemma~\ref{lem:ergodic_cycle_threshold_c} do not depend on \(u\). Hence,
\(Q_u(\mathbf{x},\mathcal E)\ge\varepsilon\,\mathbf 1\{\mathbf{0}\in\mathcal E\}\)
for every Borel set \(\mathcal E\), every reachable state, and every threshold. This minorization condition yields
\[
\left\lVert Q_u^k(\mathbf{x},\cdot)-\nu_u\right\rVert_{\mathrm{TV}}
\le
(1-\varepsilon)^k.
\]
With the cost bound \(\bar c\) from Appendix~\ref{app:proof-stationary-policy}, summing this geometric bound gives
\(\lvert\rho_n(u)-\rho(u)\rvert\le2\bar c/(n\varepsilon)\)
for every \(u\). Thus, \(\rho_n\) converges uniformly to \(\rho\). Because every \(\rho_n\) is continuous, their uniform limit \(\rho\) is continuous on \([\check{\mu},\hat{\mu}]\). \Halmos

\subsection{Proof of Theorem~\ref{thm:threshold-unimodality}}
\label{app:proof-threshold-unimodality}

For \(\check{\mu}\le u<u'\le u_A\), the cost decomposition gives \(\rho(u')-\rho(u)=A(u')-A(u)-C_{\mathrm{gig}}(p(u')-p(u))\). Assumption~\ref{ass:threshold-unimodality} gives \(A(u')\le A(u)\) and \(p(u')\ge p(u)\). Since \(C_{\mathrm{gig}}\ge0\), \(\rho(u')\le\rho(u)\), so \(\rho\) is nonincreasing on \([\check{\mu},u_A]\). In fact, no threshold below \(u_A\) is optimal: for \(u<u_A\), the uniqueness of \(u_A\) as the minimizer of \(A\) and the monotonicity of \(p\) imply \(\rho(u)-\rho(u_A)=A(u)-A(u_A)+C_{\mathrm{gig}}(p(u_A)-p(u))>0\).

On \([u_A,\hat{\mu}]\), \(A\) is convex and \(p\) is concave. Hence, \(-C_{\mathrm{gig}}p\), and therefore \(\rho=A+C_{\mathrm{gig}}-C_{\mathrm{gig}}p\), is convex on this interval. Continuity and compactness ensure that its minimizer set is a nonempty closed interval; convexity makes \(\rho\) nonincreasing before this interval and nondecreasing afterward. Because all global minimizers lie in \([u_A,\hat{\mu}]\), these properties, together with the monotonicity already established to the left of \(u_A\), prove that \(\rho\) is unimodal on \([\check{\mu},\hat{\mu}]\). \Halmos

\subsection{Proof of Proposition~\ref{prop:single_courier}}
\label{app:proof-single-courier}

\rev{Throughout this proof, \(n_H=1\) and every order has distance \(d\). Let \(\hat{b}:=b_{\hat{\mu}}(d)\), let \(G:=C_{\mathrm{gig}}+\vartheta d\) denote the outsourcing cost of an order, and let \(\phi(x):=d f(\mu(x,d))\) denote the speed pressure cost of an order assigned to the courier at residual busy time \(x\in[0,\hat{b}]\). The map \(u\mapsto b_u(d)\) is continuous and strictly increasing from \([\check{\mu},\hat{\mu}]\) onto \([0,\hat{b}]\). We therefore index the threshold policy by \(b=b_u(d)\) and write \(p(b)\) and \(\rho(b)\) for the corresponding values of \(p\) and \(\rho\). Under this policy, an order is assigned to the courier if and only if the courier's residual busy time is at most \(b\). Because \(x=d/\check{\mu}-d/\mu(x,d)\) and \(S(x,d)=d/v(\mu(x,d))\), the condition on \(v\) is equivalent to}
\begin{equation}
\label{eq:single_courier_blocking}
\rev{x+S(x,d)\ge\hat{b}\qquad\text{for all }x\in[0,\hat{b}].}
\end{equation}

\rev{We first prove part (i) by deriving \(p\) and \(\rho\) in closed form. Consider an order assigned to the courier at residual busy time \(x\le b\). By~\eqref{eq:single_courier_blocking}, the residual busy time immediately afterward is \(x+S(x,d)\ge\hat{b}\ge b\). It decreases at unit rate and reaches \(b\) after \(x+S(x,d)-b\) time units. Every order that arrives during this period is assigned to a gig courier, and the expected number of such orders is \(\lambda(x+S(x,d)-b)\). By the memoryless property of the Poisson process, the time \(Y\) from the end of this period to the next arrival is exponentially distributed with rate \(\lambda\) and independent of the past. That arrival finds residual busy time \(Z_b:=(b-Y)^+\le b\), so the order is assigned to the courier. Hence, the times at which the residual busy time decreases to \(b\) after a hired assignment are regeneration times. From each such time, the system waits an independent time \(Y\) for the next arrival, assigns this order to the courier at residual busy time \(Z_b\), assigns to gig couriers the orders that arrive while the residual busy time exceeds \(b\), and returns to residual busy time \(b\). The process before the first regeneration time does not affect long-run averages.}

\rev{Define a cycle as the period between consecutive regeneration times. Each cycle contains exactly one order assigned to the courier, followed by the orders assigned to gig couriers. Since \(\mathbb E[Z_b]=b-(1-e^{-\lambda b})/\lambda\), the expected number of orders in a cycle is \(1+\lambda(\mathbb E[Z_b]+\mathbb E[S(Z_b,d)]-b)=\Theta(b)\), where
\[
\rev{\Theta(b):=e^{-\lambda b}+\lambda\,\mathbb E[S(Z_b,d)].}
\]
The expected cost of a cycle is \(\mathbb E[\phi(Z_b)]+G(\Theta(b)-1)\). The renewal reward theorem, applied to the orders and costs of each cycle, therefore gives}
\begin{align}
\rev{p(b)}&\rev{{}=\frac{1}{\Theta(b)},}\notag\\
\rev{\rho(b)}&\rev{{}=\frac{\mathbb E[\phi(Z_b)]+G\bigl(\Theta(b)-1\bigr)}{\Theta(b)}=G-\frac{G-\mathbb E[\phi(Z_b)]}{\Theta(b)}.}
\label{eq:single_courier_closed_form}
\end{align}

\rev{For \(b<b'\), we have \(Z_b\le Z_{b'}\). Because \(v\) is nondecreasing, \(S(x,d)\) is nonincreasing in \(x\), so \(\mathbb E[S(Z_{b'},d)]\le\mathbb E[S(Z_b,d)]\) and \(\Theta(b')<\Theta(b)\). Thus, \(p(b)\) is strictly increasing in \(b\), and \(p(u)\) is strictly increasing in \(u\).}

\rev{We next differentiate~\eqref{eq:single_courier_closed_form}. Since \(\phi(0)=0\), we have \(\mathbb E[\phi(Z_b)]=\int_0^b\phi(x)\lambda e^{-\lambda(b-x)}\,\mathrm dx\) and \(\mathbb E[S(Z_b,d)]=S(0,d)e^{-\lambda b}+\int_0^b S(x,d)\lambda e^{-\lambda(b-x)}\,\mathrm dx\). Both expectations are continuously differentiable in \(b\), with derivatives \(\lambda(\phi(b)-\mathbb E[\phi(Z_b)])\) and \(\lambda(S(b,d)-\mathbb E[S(Z_b,d)])\). Hence, \(\Theta'(b)=-\lambda(\Theta(b)-\lambda S(b,d))\) and}
\begin{equation}
\label{eq:single_courier_derivative}
\rev{\rho'(b)=\frac{\lambda}{\Theta(b)}
\Bigl[\lambda S(b,d)\bigl(G-\rho(b)\bigr)-\bigl(G-\phi(b)\bigr)\Bigr].}
\end{equation}

\rev{We next show that \(\rho\) is unimodal. Because \(f\) is convex, \(v\) is concave, and both are continuous, \(\phi\) and \(S(\cdot,d)\) are absolutely continuous on \([0,\hat{b}]\). Let \(\phi'\) and \(S'\) denote their derivatives with respect to \(x\), which exist almost everywhere and satisfy \(\phi'\ge0\) and \(S'\le0\). Integration by parts gives
\begin{align*}
\rev{\phi(b)-\mathbb E[\phi(Z_b)]}&\rev{{}=e^{-\lambda b}\int_0^b e^{\lambda x}\phi'(x)\,\mathrm dx,}\\
\rev{\Theta(b)-\lambda S(b,d)}&\rev{{}=e^{-\lambda b}\Bigl(1+\lambda\int_0^b e^{\lambda x}\lvert S'(x)\rvert\,\mathrm dx\Bigr).}
\end{align*}
In particular, \(\Theta(b)-\lambda S(b,d)>0\). Define
\begin{align*}
\rev{\xi(b)}&\rev{{}:=\frac{\phi(b)-\mathbb E[\phi(Z_b)]}{\Theta(b)-\lambda S(b,d)}=\frac{\int_0^b e^{\lambda x}\phi'(x)\,\mathrm dx}{1+\lambda\int_0^b e^{\lambda x}\lvert S'(x)\rvert\,\mathrm dx},}\\
\rev{\Psi(b)}&\rev{{}:=\phi(b)+\lambda S(b,d)\,\xi(b).}
\end{align*}
Substituting \(G-\rho(b)=(G-\mathbb E[\phi(Z_b)])/\Theta(b)\) into~\eqref{eq:single_courier_derivative} gives
\begin{align}
\rev{\rho'(b)}&\rev{{}=\frac{\lambda}{\Theta(b)^2}\Bigl[\lambda S(b,d)\bigl(G-\mathbb E[\phi(Z_b)]\bigr)-\Theta(b)\bigl(G-\phi(b)\bigr)\Bigr]}\notag\\
&\rev{{}=\frac{\lambda\bigl(\Theta(b)-\lambda S(b,d)\bigr)}{\Theta(b)^2}\bigl(\Psi(b)-G\bigr),}
\label{eq:single_courier_sign}
\end{align}
where the second equality uses \(\Theta(b)\phi(b)-\lambda S(b,d)\,\mathbb E[\phi(Z_b)]=\bigl(\Theta(b)-\lambda S(b,d)\bigr)\Psi(b)\), which follows from the definitions of \(\xi\) and \(\Psi\). These definitions also give \(\Psi(b)=\mathbb E[\phi(Z_b)]+\Theta(b)\xi(b)\). Differentiating this expression and using the derivatives of \(\mathbb E[\phi(Z_b)]\) and \(\Theta\) obtained above give}
\begin{equation}
\label{eq:single_courier_psi}
\rev{\Psi'(b)=\Theta(b)\,\xi'(b)\qquad\text{for almost every }b.}
\end{equation}

\rev{The function \(\xi\) is absolutely continuous, and by the quotient rule, \(\xi'(b)\) has the sign of
\[
\rev{\phi'(b)+\lambda\int_0^b e^{\lambda x}\bigl(\phi'(b)\lvert S'(x)\rvert-\lvert S'(b)\rvert\phi'(x)\bigr)\,\mathrm dx.}
\]
The chain rule gives \(\phi'(x)=f'(\mu(x,d))\mu(x,d)^2\) and \(\lvert S'(x)\rvert=v'(\mu(x,d))\mu(x,d)^2/v(\mu(x,d))^2\). Because \(f'\) is nonnegative and nondecreasing, \(v'\) is nonnegative and nonincreasing, and \(v\) is positive and nondecreasing,
\[
\rev{\phi'(x)\lvert S'(y)\rvert\le\phi'(y)\lvert S'(x)\rvert
\qquad\text{for almost all }0\le x\le y\le\hat{b}.}
\]
The integrand above is therefore nonnegative, so \(\xi\) is nondecreasing. By~\eqref{eq:single_courier_psi}, the absolutely continuous function \(\Psi\) is then nondecreasing, and by~\eqref{eq:single_courier_sign}, \(\rho'(b)\) has the sign of \(\Psi(b)-G\). Hence, \(\rho\) is nonincreasing on the set where \(\Psi\le G\) and nondecreasing on the set where \(\Psi\ge G\), so \(\rho\) is unimodal.}

\rev{We now prove part (ii). If \(G=0\), then~\eqref{eq:single_courier_closed_form} gives \(\rho(0)=0\le\rho^*\), and part (ii) holds. Suppose that \(G>0\), and let \((\rho^*,h)\) be the solution of~\eqref{eq:acoe} given by Proposition~\ref{prop:stationary_optimal_exists}. With one courier, the state is the residual busy time \(x\), and the reachable states form the interval \([0,\bar{x}]\) with \(\bar{x}:=\max_{x\le\hat{b}}\{x+S(x,d)\}\). For \(z\in[0,\bar{x}]\), let \(H(z):=\mathbb E[h((z-Y)^+)]\) with \(Y\sim\mathrm{Exp}(\lambda)\). Then~\eqref{eq:acoe} reads}
\[
\rev{\rho^*+h(x)=
\begin{cases}
\min\bigl\{G+H(x),\ \phi(x)+H\bigl(x+S(x,d)\bigr)\bigr\}, & x\le\hat{b},\\
G+H(x), & x>\hat{b}.
\end{cases}}
\]
\rev{Because \(h\) is bounded, \(H(z)=h(0)e^{-\lambda z}+\int_0^z h(w)\lambda e^{-\lambda(z-w)}\,\mathrm dw\) is absolutely continuous, with \(H'(z)=\lambda(h(z)-H(z))\) for almost every \(z\). For \(z>\hat{b}\), the second case gives \(h(z)-H(z)=G-\rho^*\), so \(H(z)=H(\hat{b})+\lambda(G-\rho^*)(z-\hat{b})\) for \(z\in[\hat{b},\bar{x}]\). By~\eqref{eq:single_courier_blocking}, \(x+S(x,d)\ge\hat{b}\) for \(x\le\hat{b}\), so the difference between the two terms in the minimum is}
\[
\rev{\Upsilon(x):=\phi(x)+H(\hat{b})+\lambda(G-\rho^*)\bigl(x+S(x,d)-\hat{b}\bigr)-G-H(x),\qquad x\in[0,\hat{b}].}
\]
\rev{Assigning the order to the courier attains the minimum if and only if \(\Upsilon(x)\le0\). The function \(\Upsilon\) is absolutely continuous, and \(h(x)-H(x)=G-\rho^*+\min\{\Upsilon(x),0\}\) for \(x\le\hat{b}\). Hence,}
\[
\rev{\Upsilon'(x)=\phi'(x)-\lambda(G-\rho^*)\lvert S'(x)\rvert-\lambda\min\{\Upsilon(x),0\}\qquad\text{for almost every }x\in[0,\hat{b}].}
\]
\rev{At \(x=0\), we have \(h(0)=H(0)\), so~\eqref{eq:acoe} gives \(\rho^*=G+\min\{\Upsilon(0),0\}\). By~\eqref{eq:single_courier_closed_form}, \(\rho^*\le\rho(0)=G-G/\Theta(0)<G\), so \(\Upsilon(0)=\rho^*-G<0\).}

\rev{Let \(\bar{b}:=\sup\{x\in[0,\hat{b}]:\Upsilon\le0\text{ on }[0,x]\}\). On \([0,\bar{b}]\), \(\min\{\Upsilon,0\}=\Upsilon\), so \((e^{\lambda x}\Upsilon(x))'=e^{\lambda x}(\phi'(x)-\lambda(G-\rho^*)\lvert S'(x)\rvert)\). Integrating from zero, using \(\Upsilon(0)=\rho^*-G\), and recalling the second expression for \(\xi\) give}
\[
\rev{e^{\lambda x}\Upsilon(x)=\Bigl(1+\lambda\int_0^x e^{\lambda y}\lvert S'(y)\rvert\,\mathrm dy\Bigr)\bigl(\xi(x)-(G-\rho^*)\bigr),\qquad x\in[0,\bar{b}].}
\]
\rev{If \(\bar{b}<\hat{b}\), then \(\Upsilon(\bar{b})=0\) by continuity, so \(\xi(\bar{b})=G-\rho^*\). Because \(\xi\) is nondecreasing, \(\xi(x)\ge G-\rho^*\) for \(x\ge\bar{b}\). By the quotient rule, \(\xi'(x)\) has the sign of \(\phi'(x)-\lambda\lvert S'(x)\rvert\xi(x)\), so \(\phi'\ge\lambda\lvert S'\rvert\xi\) almost everywhere. Suppose that \(\Upsilon(x_1)<0\) for some \(x_1\in(\bar{b},\hat{b}]\), and let \(x_0:=\sup\{x\in[\bar{b},x_1]:\Upsilon(x)\ge0\}\). Then \(\Upsilon(x_0)=0\), and for almost every \(x\in(x_0,x_1]\),}
\[
\rev{\Upsilon'(x)\ge\phi'(x)-\lambda(G-\rho^*)\lvert S'(x)\rvert\ge\phi'(x)-\lambda\xi(x)\lvert S'(x)\rvert\ge0,}
\]
\rev{where the first inequality holds because \(\Upsilon<0\) on \((x_0,x_1]\), the second because \(\xi\ge G-\rho^*\) there, and the third because \(\phi'\ge\lambda\lvert S'\rvert\xi\). Thus, \(\Upsilon(x_1)\ge\Upsilon(x_0)=0\), a contradiction. Hence, \(\Upsilon\le0\) on \([0,\bar{b}]\) and \(\Upsilon\ge0\) on \((\bar{b},\hat{b}]\). At states \(x>\hat{b}\), only assignment to a gig courier is feasible. Consequently, the threshold policy with \(b=\bar{b}\) attains the minimum in~\eqref{eq:acoe} at every state. The argument at the end of Appendix~\ref{app:proof-stationary-policy} shows that such a policy has average cost \(\rho^*\). Hence, \(\min_u\rho(u)\le\rho^*\), and equality holds because \(\rho^*\) is the optimal average cost.} \Halmos

\subsection{Proof of Proposition~\ref{prop:clairvoyant_lb}}
\label{app:proof-capacity-lower-bound}

In the relaxation, \(\alpha(d,\cdot)\) is a nonnegative subprobability measure on \([\check{\mu},\hat{\mu}]\) for each \(d\in[\check{d},\hat{d}]\), and \(d\mapsto\alpha(d,\mathcal E)\) is measurable for every Borel set \(\mathcal E\subseteq[\check{\mu},\hat{\mu}]\).

Let \(\pi^*\) be the stationary optimal policy from Proposition~\ref{prop:stationary_optimal_exists}. The minorization condition established in Appendix~\ref{app:proof-stationary-policy} implies that the state process observed at order arrivals is uniformly ergodic and has a unique stationary distribution \(\nu_{\pi^*}\). Since the arriving order distance is independent of the current state, their stationary joint distribution is \(\nu_{\pi^*}(\mathrm d\mathbf{x})F_D(\mathrm dd)\).

Write \(\mu_{\pi^*}(\mathbf{x},d):=\mu(x^{i},d)\) when \(\pi^*(\mathbf{x},d)=i\in\mathcal H\). For every distance \(d\) and Borel set \(\mathcal E\subseteq[\check{\mu},\hat{\mu}]\), define the allocation induced by \(\pi^*\) as
\[
\alpha_{\pi^*}(d,\mathcal E)
:=
\int_{\mathcal X}
\mathbf 1\!\left\{
\pi^*(\mathbf{x},d)\in\mathcal H,\
\mu_{\pi^*}(\mathbf{x},d)\in\mathcal E
\right\}
\nu_{\pi^*}(\mathrm d\mathbf{x}).
\]
The total mass \(\alpha_{\pi^*}(d,[\check{\mu},\hat{\mu}])\) is at most one, so the fraction constraint~\eqref{eq:clairvoyant_lb_fraction} holds.
Measurability of \(\pi^*\) and of the mapping from state and distance to implied speed ensures that \(d\mapsto\alpha_{\pi^*}(d,\mathcal E)\) is measurable for every Borel set \(\mathcal E\).

It remains to verify the capacity constraint~\eqref{eq:clairvoyant_lb_capacity}. Under \(\pi^*\), let \(S_H(T)\) be the cumulative service time assigned to hired couriers by time \(T\), and let \(x^i(t)\) be courier \(i\)'s residual busy time at time \(t\). The total residual busy time at time \(T\) equals its initial value plus the service time added by new orders, minus the service time completed by hired couriers. Each busy courier completes service at unit rate, so
\[
\sum_{i\in\mathcal H}x^i(T)
=\sum_{i\in\mathcal H}x^i(0)+S_H(T)
-\int_0^T \sum_{i\in\mathcal H}\mathbf 1\{x^i(t)>0\}\,\mathrm dt.
\]
Because residual busy times are bounded and the integrand is at most \(n_H\), dividing this identity by \(T\) and taking a limit gives
\(\limsup_{T\to\infty}S_H(T)/T\le n_H\).
On the other hand, the ergodic theorem \citep[Theorem~17.0.1(i)]{meyn1993markov} gives
\[
\lim_{T\to\infty}\frac{S_H(T)}{T}
=
\lambda\, m(\alpha_{\pi^*}).
\]
Thus, \(\alpha_{\pi^*}\) satisfies the capacity constraint~\eqref{eq:clairvoyant_lb_capacity} and is feasible for the relaxation.

Finally, uniform ergodicity and bounded one-stage costs imply that the long-run cost of \(\pi^*\), starting from the empty state, equals its expectation under \(\nu_{\pi^*}(\mathrm d\mathbf{x})F_D(\mathrm dd)\). Separating hired and gig assignments shows that this expectation is \(J(\alpha_{\pi^*})\) in~\eqref{eq:clairvoyant_lb_primal}, so \(J(\alpha_{\pi^*})=\rho^*\). Since the relaxation minimizes over a feasible set containing this allocation, \(\rho_{\mathrm{LB}}\le\rho^*\). \Halmos

\FloatBarrier
\section[Implementation of the queueing approximation]{Implementation of the Queueing Approximation}
\label{app:mmc-adjusted-computation}

In the queueing approximation of Section~\ref{sec:mmc_queueing_relaxation}, the delay probability~\eqref{eq:erlang_c} depends on \(\alpha\) only through the expected hired service time per arriving order, \(m(\alpha)\). For fixed \(m\in[0,n_H/\lambda)\), this probability is a constant, which we write as \(P_{\mathrm{wait}}(m)\). The left side of~\eqref{eq:mmc_surrogate_waiting_slack} is then the constant \(\bar w(m):=mP_{\mathrm{wait}}(m)/(n_H-\lambda m)\). The remaining problem is to minimize \(J(\alpha)\) subject to \(m(\alpha)=m\), constraint~\eqref{eq:mmc_surrogate_waiting_slack} with left side \(\bar w(m)\), and \(\alpha(d,[\check{\mu},\hat{\mu}])\le1\). Discretizing distance and implied speed gives a finite linear program. The case \(m=0\) assigns every order to a gig courier.

An optimal allocation exists. Represent an allocation by the joint measure \(F_D(\mathrm dd)\,\alpha(d,\mathrm d\mu)\) on \([\check{d},\hat{d}]\times[\check{\mu},\hat{\mu}]\). The measures whose distance marginal does not exceed \(F_D\) form a weakly compact set, and \(J\), \(m\), and the right side of~\eqref{eq:mmc_surrogate_waiting_slack} are continuous on this set because \(f\), \(v\), and \(b_\mu\) are continuous. As \(\lambda m(\alpha)\to n_H\), \(P_{\mathrm{wait}}(m(\alpha))\to1\), so the left side of~\eqref{eq:mmc_surrogate_waiting_slack} diverges, whereas the right side is at most \(\mathbb E_D[b_{\hat{\mu}}(D)]\). Constraint~\eqref{eq:mmc_surrogate_waiting_slack} therefore excludes a neighborhood of the boundary in~\eqref{eq:mmc_surrogate_stability}, so the feasible set is closed. This set contains the allocation that assigns every order to gig couriers, and \(J\) attains its minimum on it.

In the numerical experiments, the distance grid \(\mathcal D\) consists of the midpoints of 50 equal subintervals of \([1,5]\), each with probability \(1/|\mathcal D|\). The speed grid \(\mathcal V\) consists of 83 equally spaced implied speeds from 4.86 to 11.05, including both endpoints, and the cost breakpoint \(\bar{\mu}=7.66\), for a total of 84 speed points. The candidate set \(\mathcal M\) contains 200 equally spaced values of \(m\). They range from zero to the smaller of two values: the largest value of \(m(\alpha)\) on the grid, which equals \(|\mathcal D|^{-1}\sum_{d\in\mathcal D}d/v(\check{\mu})\), and a value slightly below the stability limit \(n_H/\lambda\). Each value of \(m\) requires one linear program. Algorithm~\ref{alg:mmc-adjusted} solves the discretized problem.

\begin{algorithm}[!htbp]
\caption{Solving the queueing approximation.}
\label{alg:mmc-adjusted}
\footnotesize
\setlength{\abovedisplayskip}{4pt}
\setlength{\belowdisplayskip}{4pt}
\begin{algorithmic}[1]
\Require Distance grid \(\mathcal D\), speed grid \(\mathcal V\subseteq[\check{\mu},\hat{\mu}]\), candidate set \(\mathcal M\subset[0,n_H/\lambda)\), and model parameters.
\Ensure An optimal allocation \(\alpha^*\) on the grid.
\State Set the incumbent cost \(z^*\gets+\infty\).
\ForAll{\(m\in\mathcal M\)}
    \State Compute the Erlang C delay probability \(P_{\mathrm{wait}}(m)\) with offered load \(\lambda m\), and set \(\bar w(m)\gets mP_{\mathrm{wait}}(m)/(n_H-\lambda m)\).
    \State Solve the following finite LP in variables \(\alpha(d,\mu)\ge0\), \(d\in\mathcal D\), \(\mu\in\mathcal V\):
    \[
    \begin{aligned}
    z(m):=\min_{\alpha}\quad
    &\frac{1}{|\mathcal D|}\sum_{d\in\mathcal D}
      \left[
      \sum_{\mu\in\mathcal V} d f(\mu)\alpha(d,\mu)
      +
      \left(1-\sum_{\mu\in\mathcal V}\alpha(d,\mu)\right)
      (C_{\mathrm{gig}}+\vartheta d)
      \right] \\
    \mathrm{s.t.}\quad
    &\frac{1}{|\mathcal D|}\sum_{d\in\mathcal D}\sum_{\mu\in\mathcal V}
      \frac{d}{v(\mu)}\alpha(d,\mu)=m,\\
    &\frac{1}{|\mathcal D|}\sum_{d\in\mathcal D}\sum_{\mu\in\mathcal V}
      b_{\mu}(d)\,\alpha(d,\mu)\ge \bar w(m),\\
    &0\le\sum_{\mu\in\mathcal V}\alpha(d,\mu)\le1,\qquad d\in\mathcal D.
    \end{aligned}
    \]
    \If{the LP is feasible and \(z(m)<z^*\)}
        \State Set \(z^*\gets z(m)\) and let \(\alpha^*\) be the LP solution.
    \EndIf
\EndFor
\State \Return \(\alpha^*\).
\end{algorithmic}
\end{algorithm}

To evaluate~\eqref{eq:mq_search_center} numerically, we average \(W_M(b_u(d))\) over 201 equally spaced distances in \([1,5]\), including both endpoints, and compute this average at every threshold on the grid of the simulation search, which covers \([4.86,11.05]\) with step size 0.01. We set \(u_M\) to the grid threshold whose average is closest to \(p_h(\alpha^*)\).

\FloatBarrier
\section[Column generation for the offline benchmark]{Column Generation for the Offline Benchmark}
\label{app:duty_column_generation}
We solve the LP relaxation of~\eqref{formulation:offline_assignment} by column generation. Column generation iterates between a restricted master problem (RMP), which includes only a subset \(\mathcal R\subseteq\mathcal R^{\mathrm{all}}\) of courier duties, and a pricing problem, which identifies courier duties with negative reduced cost or proves that none exists. The duties found by the pricing problem are added to \(\mathcal R\), and the RMP is solved again. We describe the initial set of duties and the stopping criteria in Appendix~\ref{sec:cg_implementation_details}.

\subsection{Restricted Master Problem}
For the current duty set \(\mathcal R\), sort the distinct endpoints in \(\{0,\bar T\}\cup\{s_r,e_r:r\in\mathcal R\}\) in increasing order as \(0=\eta_0<\eta_1<\cdots\), and let \(\mathcal I\) index the elementary intervals \(I_j:=[\eta_{j-1},\eta_j)\) between consecutive endpoints. Set \(\chi_{j r}=1\) when \(I_j\cap[s_r,e_r)\ne\emptyset\), and zero otherwise. The LP relaxation of the RMP is
\begingroup
\allowdisplaybreaks[0]
\begin{mini!}[2]
{\mathbf{y},\mathbf{g}}
{\sum_{r\in\mathcal{R}}c_r y_r + \sum_{k\in\mathcal{K}_T}(C_{\mathrm{gig}}+\vartheta d_k) g_k }
{\label{formulation:subpath_rmp}}
{}
\addConstraint
{\sum_{r\in\mathcal{R}} a_{kr}y_r + g_k}
{=1 \label{subpath_cover}}{~ \quad\forall k\in\mathcal{K}_T}
\addConstraint
{\sum_{r\in\mathcal{R}} \chi_{j r}y_r}
{\leq n_H \label{subpath_time_capacity}}{~ \quad\forall j\in\mathcal I}
\addConstraint
{y_r}
{\in [0,1]}{~ \quad\forall r\in\mathcal{R}}
\addConstraint
{g_k}
{\in [0,1]}{~ \quad\forall k\in\mathcal{K}_T} .
\end{mini!}
\endgroup

The objective and the coverage constraints~\eqref{subpath_cover} are those of~\eqref{formulation:offline_assignment}, restricted to \(\mathcal R\). Because each duty occupies one courier throughout \([s_r,e_r)\), constraint~\eqref{subpath_time_capacity} enforces capacity on each elementary interval. With all current duty endpoints included, these constraints are equivalent to the continuous time capacity constraints for the current duty set.

Let \(\omega_k\) be the dual variable for~\eqref{subpath_cover}. If the dual variable for~\eqref{subpath_time_capacity} is written as \(-\gamma_j\), with \(\gamma_j\ge0\), then \(\gamma_j\) is the nonnegative shadow price of using hired courier capacity in interval \(j\). The reduced cost of a courier duty \(r\) is given by
\begin{align}
    \operatorname{rc}(r)=c_r-\sum_{k\in\mathcal K_T}a_{kr}\omega_k+\sum_{j\in\mathcal I}\chi_{j r}\gamma_j .
    \label{eq:subpath_reduced_cost}
\end{align}
\subsection{Pricing Problem}
The pricing problem identifies courier duties with negative reduced cost~\eqref{eq:subpath_reduced_cost}. We solve it with a label-setting algorithm that builds each duty by appending orders in order of arrival. For a time interval \([t,t')\), let \(\Gamma(t,t'):=\sum_{j\in\mathcal I:\,I_j\cap[t,t')\ne\emptyset}\gamma_j\) be the sum of the shadow prices of the elementary intervals that it intersects. Thus, \(\Gamma(s_r,e_r)=\sum_{j\in\mathcal I}\chi_{j r}\gamma_j\) is the capacity term in~\eqref{eq:subpath_reduced_cost}.

\paragraph{Labels.} A label \(\Lambda\) represents a partial courier duty through its start time \(s(\Lambda)\), last order \(k(\Lambda)\), finish time \(F(\Lambda)\), reduced cost \(R(\Lambda)\), and the orders it serves. For order \(k\), let \(\hat b_k:=\tau_k-t_k-d_k/\hat{\mu}\) be the largest waiting time for which its implied speed does not exceed \(\hat{\mu}\). Under the deadline rule \(\tau_k=t_k+d_k/\check{\mu}\), \(\hat b_k=b_{\hat{\mu}}(d_k)\), the bound used in Section~\ref{sec:offline_assignment_benchmark}. If \(\hat b_k\ge0\), the duty that starts with order \(k\) has the label \(\Lambda_k\) with \(s(\Lambda_k)=t_k\), \(k(\Lambda_k)=k\), \(F(\Lambda_k)=t_k+d_k/v(\mu_k)\), and \(R(\Lambda_k)=d_kf(\mu_k)-\omega_k+\Gamma(t_k,F(\Lambda_k))\), where \(\mu_k=d_k/(\tau_k-t_k)\).

\paragraph{Extension.} Label \(\Lambda\) can be extended to a later order \(k>k(\Lambda)\) only if \(t_k\le F(\Lambda)\), because otherwise the courier becomes idle before order \(k\) arrives. Order \(k\) waits \(w_k=F(\Lambda)-t_k\), and the extension gives a feasible label \(\Lambda^+\) if \(w_k\le\hat b_k\). The resource extension functions are \(s(\Lambda^+)=s(\Lambda)\), \(k(\Lambda^+)=k\), \(F(\Lambda^+)=F(\Lambda)+d_k/v(\mu_k)\) with \(\mu_k=d_k/(\tau_k-t_k-w_k)\), and
\begin{align}
    R(\Lambda^+)
    =
    R(\Lambda)+d_kf(\mu_k)-\omega_k-\Gamma\bigl(s(\Lambda),F(\Lambda)\bigr)+\Gamma\bigl(s(\Lambda),F(\Lambda^+)\bigr).
    \label{eq:subpath_label_update}
\end{align}
The last two terms add the shadow prices of the intervals that the duty newly occupies, so each \(\gamma_j\) is counted once for the whole duty.

\paragraph{Dominance rule.} Label \(\Lambda'\) dominates label \(\Lambda''\) if \(k(\Lambda')=k(\Lambda'')\), \(\lvert F(\Lambda')-F(\Lambda'')\rvert\le\zeta\), and \(R(\Lambda')\le R(\Lambda'')\), where \(\zeta\ge0\) is a tolerance. Dominated labels are discarded. With \(\zeta=0\), the two labels have the same feasible extensions, and each extension of \(\Lambda'\) has a reduced cost no larger than the same extension of \(\Lambda''\). Discarding \(\Lambda''\) therefore does not increase the minimum reduced cost found by the pricing problem. An earlier finish time alone does not imply dominance, because a duty that ends later can include an order that arrives after the other duty has ended. We discuss \(\zeta>0\) in Appendix~\ref{sec:cg_implementation_details}.

For the example on the number of labels and the complexity result below, we allow each order's deadline to be specified independently of its distance; the pricing problem is solved in the same way, with \(\hat b_k\) computed from this deadline. The numerical benchmark retains the deadline rule \(\tau_k=t_k+d_k/\check{\mu}\) from Section~\ref{sec:problem_description}.

The number of labels can grow exponentially in the number of orders. Take \(n\) orders with \(t_k=0\), \(\tau_k=2\), \(d_k=2^{-k}\), \(v(\mu)\equiv1\), \(f(\mu)\equiv0\), \(\check{\mu}=2^{-n-1}\), \(\hat{\mu}=1\), and \(\bar T=2\). Every nonempty subset of orders forms a feasible courier duty in increasing index order, and distinct subsets \(\mathcal S\) have distinct finish times \(F(\mathcal S)=\sum_{k\in\mathcal S}2^{-k}\). With \(\zeta=0\), no label dominates another, leaving \(2^n-1\) labels. This explains why enumerating courier duties can require substantial time and memory.

\subsection{Integrality and Complexity}
\label{app:offline-structural-properties}

We first establish integrality of the restricted master problem with one hired courier. We then examine the complexity of the offline problem.

\begin{proposition}[Integrality of the master problem with one courier]
\label{prop:single-courier-integrality}
Fix any finite set of feasible courier duties \(\mathcal R\subseteq\mathcal R^{\mathrm{all}}\), and let \(\mathcal I\) be the elementary time intervals induced by the courier duty endpoints. If \(n_H=1\), every extreme point of the LP relaxation of the restricted master problem is integral.
\end{proposition}

\proof{Proof}
For each order \(k\), let \(\mathcal R_k:=\{r\in\mathcal R:a_{kr}=1\}\). We first show that the inequality \(\sum_{r\in\mathcal R_k}y_r\le1\) is implied by the capacity constraints. This is immediate if \(\mathcal R_k\) is empty. Otherwise, every courier duty in \(\mathcal R_k\) starts no later than \(t_k\) and ends strictly after \(t_k\). Because \(\mathcal R_k\) is finite, there is a time \(t_k^+>t_k\), sufficiently close to \(t_k\), at which all courier duties in \(\mathcal R_k\) are active. The elementary interval containing \(t_k^+\) therefore gives
\[
\sum_{r\in\mathcal R_k}y_r
\le
\sum_{r:\,t_k^+\in[s_r,e_r)}y_r
\le1.
\]
Hence, the coverage constraints uniquely define
\(g_k=1-\sum_{r\in\mathcal R}a_{kr}y_r\),
and these variables automatically lie in \([0,1]\). The feasible master polytope is consequently affinely isomorphic to
\[
\left\{
y\ge0:
\sum_{r\in\mathcal R}\chi_{j r}y_r\le1
\quad\text{for every }j\in\mathcal I
\right\}.
\]

Order the elementary intervals chronologically and consider the matrix \((\chi_{j r})_{j\in\mathcal I,r\in\mathcal R}\). The nonzero entries in each of its columns are consecutive because a courier duty occupies one continuous interval \([s_r,e_r)\). Thus, this matrix has the consecutive ones property and is totally unimodular. Since the right-hand side is integral, the polytope above is integral. The affine relation defining \(g\) completes the proof. \Halmos
\endproof

With one hired courier, the difficulty of the offline problem therefore lies in generating useful courier duties, not in solving the master problem.

\begin{proposition}[Complexity with arbitrary deadlines]
\label{prop:offline-complexity-hierarchy}
The offline assignment problem with arbitrary deadlines is NP-hard for any fixed number \(n_H\ge1\) of hired couriers.
\end{proposition}

\proof{Proof}
We reduce from SUBSET SUM when \(n_H=1\) and from PARTITION, together with dummy orders, when \(n_H\ge2\). First consider \(n_H=1\). Given positive integers \(d_1,\ldots,d_n\) and a SUBSET SUM target \(B\), assume \(d_k\le B\). Construct one order for each integer, with distance \(d_k\), \(t_k=0\), \(\tau_k=B\), and \(\bar T=B\). Set \(\check{\mu}=\min_k d_k/B\), \(\hat{\mu}=1\), \(v(\mu)\equiv1\), and \(f(\mu)\equiv0\) on \([\check{\mu},\hat{\mu}]\). Finally, let \(C_{\mathrm{gig}}=0\) and \(\vartheta=1\).

Order \(k\) has service time \(d_k\), and the condition \(\mu_k\le\hat{\mu}\) reads \(w_k+d_k\le B\). A subset \(\mathcal S\) of orders therefore forms a feasible courier duty if and only if \(\sum_{k\in\mathcal S}d_k\le B\). Because the courier can provide at most \(B\) units of service time within \([0,B]\), the set \(\mathcal S\) of orders it serves, however partitioned into duties, satisfies \(\sum_{k\in\mathcal S}d_k\le B\); conversely, any such \(\mathcal S\) is served by a single feasible duty. The total cost of any such solution is \(\sum_{k\notin\mathcal S}d_k\), so the optimal cost is at most \(\sum_{k=1}^n d_k-B\) if and only if a subset sums to \(B\). This proves NP-hardness for one hired courier.

For any fixed \(n_H\ge2\), reduce from PARTITION. Given positive integers \(d_1,\ldots,d_n\le B\) summing to \(2B\), construct the corresponding orders as above and, when \(n_H>2\), add \(n_H-2\) dummy orders with distance and service time \(B\). Set all arrival times to zero, all deadlines to \(B\), the speed pressure cost to zero, \(C_{\mathrm{gig}}=1\), and \(\vartheta=0\). A solution with zero cost assigns every order to hired couriers. The dummy orders occupy \(n_H-2\) couriers for the entire horizon, leaving two couriers for the original orders. Such a solution exists if and only if the original integers can be partitioned into two subsets of sum \(B\). Thus, the problem is NP-hard for every fixed \(n_H\ge1\). \Halmos
\endproof

\subsection{Implementation Details}
\label{sec:cg_implementation_details}
The initial set of courier duties consists of every feasible duty with one order and the duties of the threshold policy used in the numerical comparison. To obtain the latter for a realized order sequence and threshold \(u\), we simulate the threshold policy, and each busy period of a hired courier becomes one courier duty.

We split each realized order sequence into blocks, starting a new block whenever the next arrival occurs after the deadlines of all preceding orders. Since every feasible hired assignment finishes by its deadline, all couriers are idle at such a point, and the blocks can be solved independently. We apply column generation and then solve the RMP with integrality constraints separately for each block.

We use the tolerance \(\zeta=10\) seconds in the dominance rule. A positive tolerance discards more labels but may discard a label whose feasible extensions differ from those of the label that dominates it, so the label-setting algorithm becomes heuristic.

At each iteration, we add to the RMP at most \(1{,}000\) courier duties with reduced cost below \(-10^{-6}\). For each block, column generation stops when the pricing problem finds no such duty, after 200 iterations, or when the objective value of the RMP has not decreased by more than \(10^{-6}\) over 50 consecutive iterations.

After column generation, we impose \(y_r,g_k\in\{0,1\}\) in~\eqref{formulation:subpath_rmp} and solve the resulting integer program over the final set of duties. Its objective value, summed over blocks and divided by the number of orders, is the reported CG benchmark. Because the duties of the threshold policy remain in the RMP, the threshold assignment is feasible, and the optimal value of this integer program cannot exceed the cost of the threshold assignment.

\subsection{LP and Integer Solutions}
\label{sec:cg_computational_checks}
Using the 900 scenarios in Section~\ref{sec:cg_comparison}, we compare the LP and integer solutions of the RMP over the final set of duties. Let \(\rho_{\mathrm{LP}}^{\mathrm{CG}}\) denote the LP cost per order and \(\rho^{\mathrm{CG}}\) the cost per order of the RMP with integrality constraints. The relative difference is \(100(\rho^{\mathrm{CG}}-\rho_{\mathrm{LP}}^{\mathrm{CG}})/\rho_{\mathrm{LP}}^{\mathrm{CG}}\). Table~\ref{tab:appendix_a2_large_instances} reports its mean and maximum, together with mean costs and computational statistics. Each row contains 100 scenarios: 20 realized order sequences for each of five fixed outsourcing costs.

% Source: Results_new/03_cg_boundaryfix_full_rerun/runs/MAIN/*_tol10.csv.
% All 45 scenario-file means were checked against table_main_threshold_vs_cg.csv.
% Each row contains 5 gig costs x 20 scenarios; gaps use each scenario's LP denominator.
\begin{table}[!htbp]
\centering
\begin{threeparttable}
\caption{Restricted master problem performance.}
\label{tab:appendix_a2_large_instances}
\footnotesize
\setlength{\tabcolsep}{4pt}
\begin{tabular*}{\textwidth}{@{\extracolsep{\fill}}S[table-format=1.0]S[table-format=1.1]S[table-format=1.2]S[table-format=1.2]S[table-format=1.2]S[table-format=1.2]S[table-format=4.1, group-separator={,}, group-minimum-digits=4]S[table-format=5.0, group-separator={,}, group-minimum-digits=4]S[table-format=3.0]@{}}
\toprule
{\(n_H\)} &
{\makecell{\(\lambda/n_H\)\\(orders/h)}} &
{\makecell{\(\rho_{\mathrm{LP}}^{\mathrm{CG}}\)\\(cost/order)}} &
{\makecell{\(\rho^{\mathrm{CG}}\)\\(cost/order)}} &
{\makecell{Difference\\mean (\%)}} &
{\makecell{Difference\\max (\%)}} &
{\makecell{CG time\\(s)}} &
{\makecell{Courier duties\\(no.)}} &
{\makecell{Iter.\\(no.)}} \\
\midrule
1 & 0.8 & 2.93 & 2.93 & 0.00 & 0.00 & 20.0 & 250 & 134 \\
 & 1.5 & 5.21 & 5.21 & 0.00 & 0.00 & 31.8 & 621 & 198 \\
 & 2.1 & 6.75 & 6.75 & 0.00 & 0.00 & 40.4 & 1161 & 234 \\
\addlinespace
2 & 0.8 & 0.84 & 0.84 & 0.08 & 0.93 & 33.9 & 513 & 163 \\
 & 1.5 & 2.49 & 2.49 & 0.15 & 0.84 & 38.9 & 2281 & 209 \\
 & 2.1 & 4.03 & 4.04 & 0.21 & 0.53 & 94.3 & 8679 & 242 \\
\addlinespace
3 & 0.8 & 0.30 & 0.30 & 0.15 & 2.39 & 27.1 & 812 & 152 \\
 & 1.5 & 1.35 & 1.36 & 0.36 & 1.25 & 58.4 & 7379 & 173 \\
 & 2.1 & 2.71 & 2.72 & 0.39 & 0.79 & 1719.3 & 42419 & 271 \\
\bottomrule
\end{tabular*}
\begin{tablenotes}[flushleft]
\footnotesize
\item Notes. Relative differences are computed for each scenario before taking the mean and maximum; all other columns report means over the 100 scenarios in each row. CG time excludes solving the RMP with integrality constraints, and duty and iteration counts are summed over blocks.
\end{tablenotes}
\end{threeparttable}
\end{table}

The LP and integer values coincide with one hired courier, as established by Proposition~\ref{prop:single-courier-integrality}. With multiple couriers, the mean difference remains below 0.4\% in every group. Across all 900 scenarios, the mean difference is 0.15\% and the maximum is 2.39\%. Thus, imposing integrality adds little cost on average over the generated duties. The computational burden nevertheless increases sharply when a larger fleet is combined with high demand, as reflected in the number of generated duties and CG time.

\FloatBarrier
\section[Simulation details]{Simulation Details}
\label{app:threshold-sweep}

\subsection{Threshold Search}

Algorithm~\ref{alg:threshold-search} summarizes how the threshold is selected in the numerical experiments. The full search uses the complete grid \([4.86,11.05]\) with step size 0.01. The local search in Section~\ref{sec:mq_threshold_screening} uses the same procedure after replacing the full grid by the local grid centered at \(u_M\).

\begin{algorithm}[h]
\caption{Simulation search for the threshold policy.}
\label{alg:threshold-search}
\small
\begin{algorithmic}[1]
\Require Case \((n_H,\lambda,C_{\mathrm{gig}})\), threshold grid \(\mathcal U\), number of Monte Carlo scenarios, horizon \(T\), and model primitives.
\Ensure Selected threshold \(u^*\) and estimated average cost \(\widehat\rho(u^*)\).
\State Generate and store one order sequence over horizon \(T\) for each scenario.
\ForAll{\(u\in\mathcal U\)}
    \ForAll{stored order sequences}
        \State Simulate policy \(\pi^u\) on the sequence, recording total cost and number of orders.
    \EndFor
    \State Compute \(\widehat\rho(u)\) as the total cost divided by the total number of orders over all scenarios.
\EndFor
\State Select \(u^*\in\arg\min_{u\in\mathcal U}\widehat\rho(u)\).
\State \Return \(u^*,\widehat\rho(u^*)\).
\end{algorithmic}
\end{algorithm}

\subsection{Cost Increase Away from the Selected Threshold}

Figures~\ref{fig:threshold_relative_loss_profiles_small} to~\ref{fig:threshold_relative_loss_profiles_large} show the percentage by which average cost at each threshold exceeds the cost at the selected threshold. The figures cover the 18 combinations of \(n_H\in\{1,2,3,5,8,10\}\) and \(\lambda/n_H\in\{0.8,1.5,2.1\}\). Across the reported fleet sizes, the percentage at \(u=\hat{\mu}\) increases with the arrival rate per hired courier, whereas the percentage at \(u=\check{\mu}\) increases with fleet size when the arrival rate per hired courier is fixed.

\begingroup
\newcommand{\relpanel}[4]{%
    \addplot[gray!55, dashed, line width=0.45pt, forget plot]
        coordinates {(7.66,0) (7.66,#4)};
    \addplot[black, solid, line width=0.75pt, forget plot]
        table[x=threshold,y=mean_cost_increase_pct,col sep=comma]{#1};
    \addplot[black, only marks, mark=*, mark size=1.1pt, forget plot]
        table[x=threshold,y=mean_cost_increase_pct,col sep=comma]{#2};
}
\newcommand{\thresholdlossfigure}[5]{%
\begin{figure}[!htbp]
\centering
\begin{tikzpicture}
\begin{groupplot}[
    group style={
        group size=3 by 2,
        horizontal sep=0.035\textwidth,
        vertical sep=0.105\textwidth,
        xticklabels at=edge bottom,
        yticklabels at=edge left
    },
    width=0.285\textwidth,
    height=0.245\textwidth,
    xmin=4.86, xmax=11.05,
    ymin=0,
    xtick={4.86,7.66,11.05},
    xticklabels={$\check{\mu}$,$\bar{\mu}$,$\hat{\mu}$},
    tick align=inside,
    axis x line*=bottom,
    axis y line*=left,
    tick label style={font=\scriptsize},
    label style={font=\scriptsize},
    scaled ticks=false,
    clip=true
]
\nextgroupplot[ymax=#4,ylabel={Average cost increase (\%)}]
\relpanel{TablesAndFigures/threshold_sweep_final/rel_n#1_load0p8.csv}{TablesAndFigures/threshold_sweep_final/rel_min_n#1_load0p8.csv}{a}{#4}

\nextgroupplot[ymax=#4]
\relpanel{TablesAndFigures/threshold_sweep_final/rel_n#1_load1p5.csv}{TablesAndFigures/threshold_sweep_final/rel_min_n#1_load1p5.csv}{b}{#4}

\nextgroupplot[ymax=#4]
\relpanel{TablesAndFigures/threshold_sweep_final/rel_n#1_load2p1.csv}{TablesAndFigures/threshold_sweep_final/rel_min_n#1_load2p1.csv}{c}{#4}

\nextgroupplot[ymax=#5,ylabel={Average cost increase (\%)}]
\relpanel{TablesAndFigures/threshold_sweep_final/rel_n#2_load0p8.csv}{TablesAndFigures/threshold_sweep_final/rel_min_n#2_load0p8.csv}{d}{#5}

\nextgroupplot[ymax=#5]
\relpanel{TablesAndFigures/threshold_sweep_final/rel_n#2_load1p5.csv}{TablesAndFigures/threshold_sweep_final/rel_min_n#2_load1p5.csv}{e}{#5}

\nextgroupplot[ymax=#5]
\relpanel{TablesAndFigures/threshold_sweep_final/rel_n#2_load2p1.csv}{TablesAndFigures/threshold_sweep_final/rel_min_n#2_load2p1.csv}{f}{#5}
\end{groupplot}
\node[anchor=north, yshift=-2pt, font=\scriptsize] at (group c1r1.south) {$n_H=#1,\ \lambda/n_H=0.8$};
\node[anchor=north, yshift=-2pt, font=\scriptsize] at (group c2r1.south) {$n_H=#1,\ \lambda/n_H=1.5$};
\node[anchor=north, yshift=-2pt, font=\scriptsize] at (group c3r1.south) {$n_H=#1,\ \lambda/n_H=2.1$};
\node[anchor=north, yshift=-12pt, font=\scriptsize] at (group c1r2.south) {$n_H=#2,\ \lambda/n_H=0.8$};
\node[anchor=north, yshift=-12pt, font=\scriptsize] at (group c2r2.south) {$n_H=#2,\ \lambda/n_H=1.5$};
\node[anchor=north, yshift=-12pt, font=\scriptsize] at (group c3r2.south) {$n_H=#2,\ \lambda/n_H=2.1$};
\path (group c1r2.south west) -- (group c3r2.south east) coordinate[midway] (bottomcenter);
\node[anchor=north, yshift=-30pt, font=\scriptsize] at (bottomcenter) {Threshold $u$ (km/h)};
\end{tikzpicture}
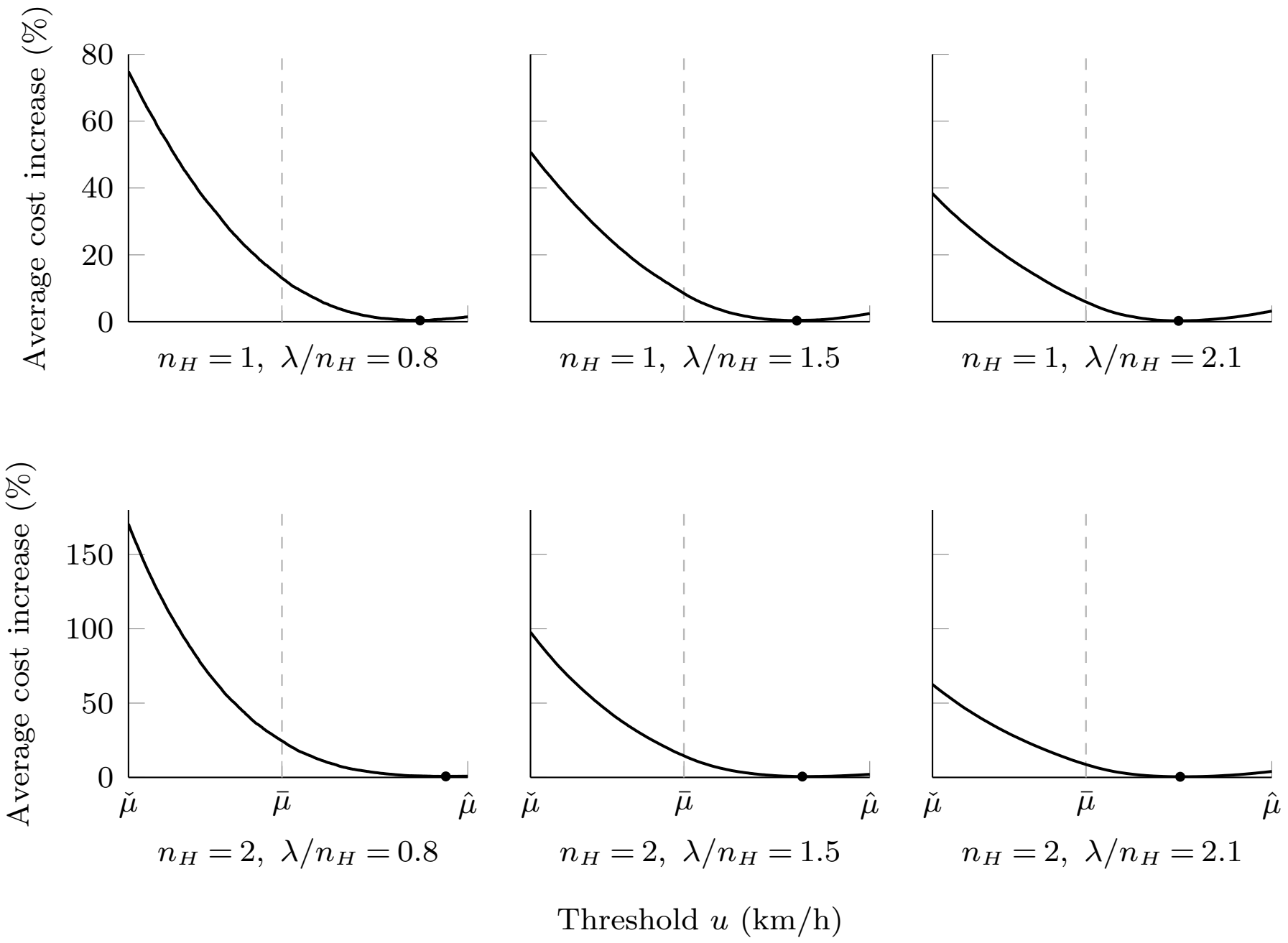
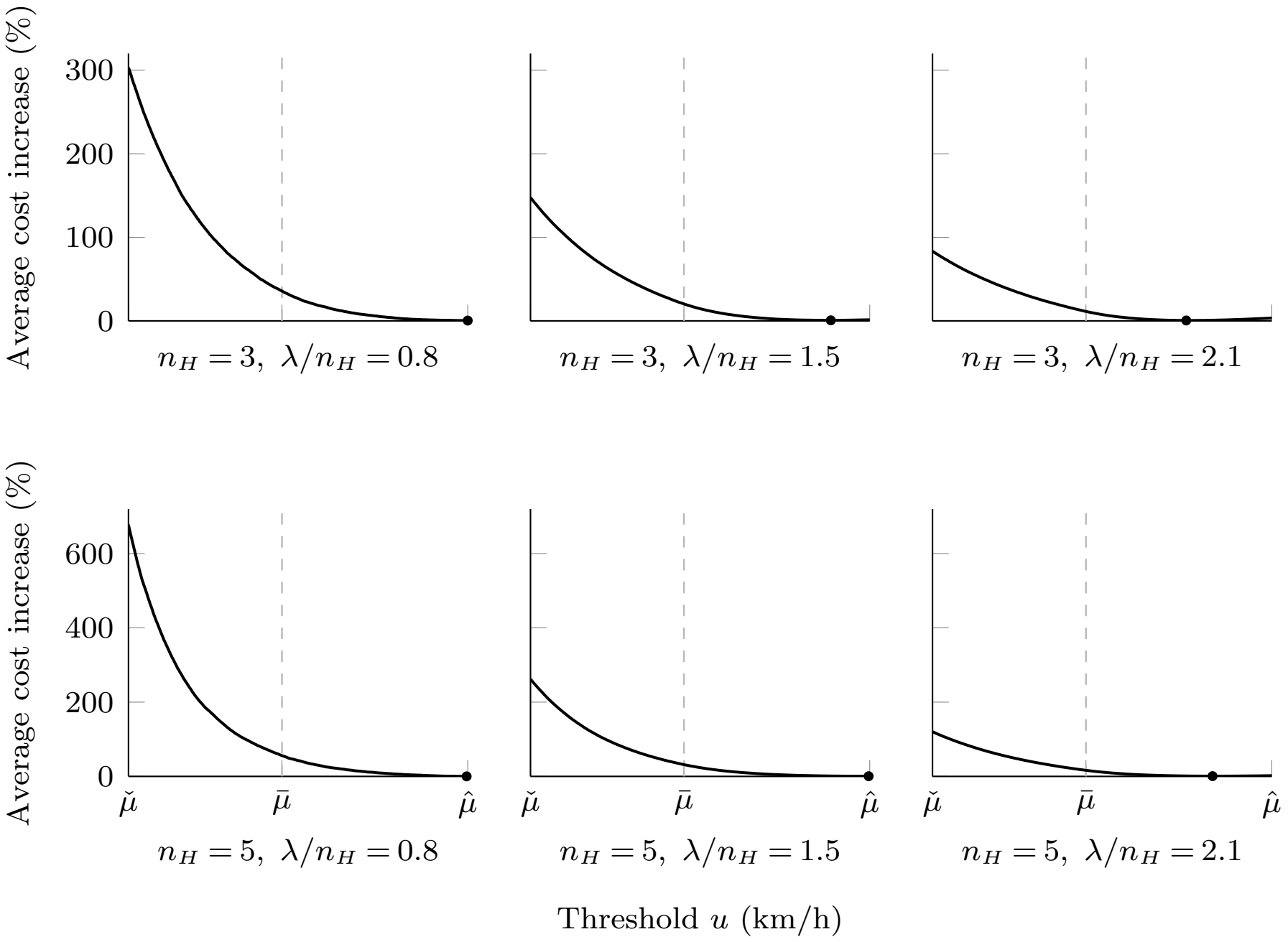
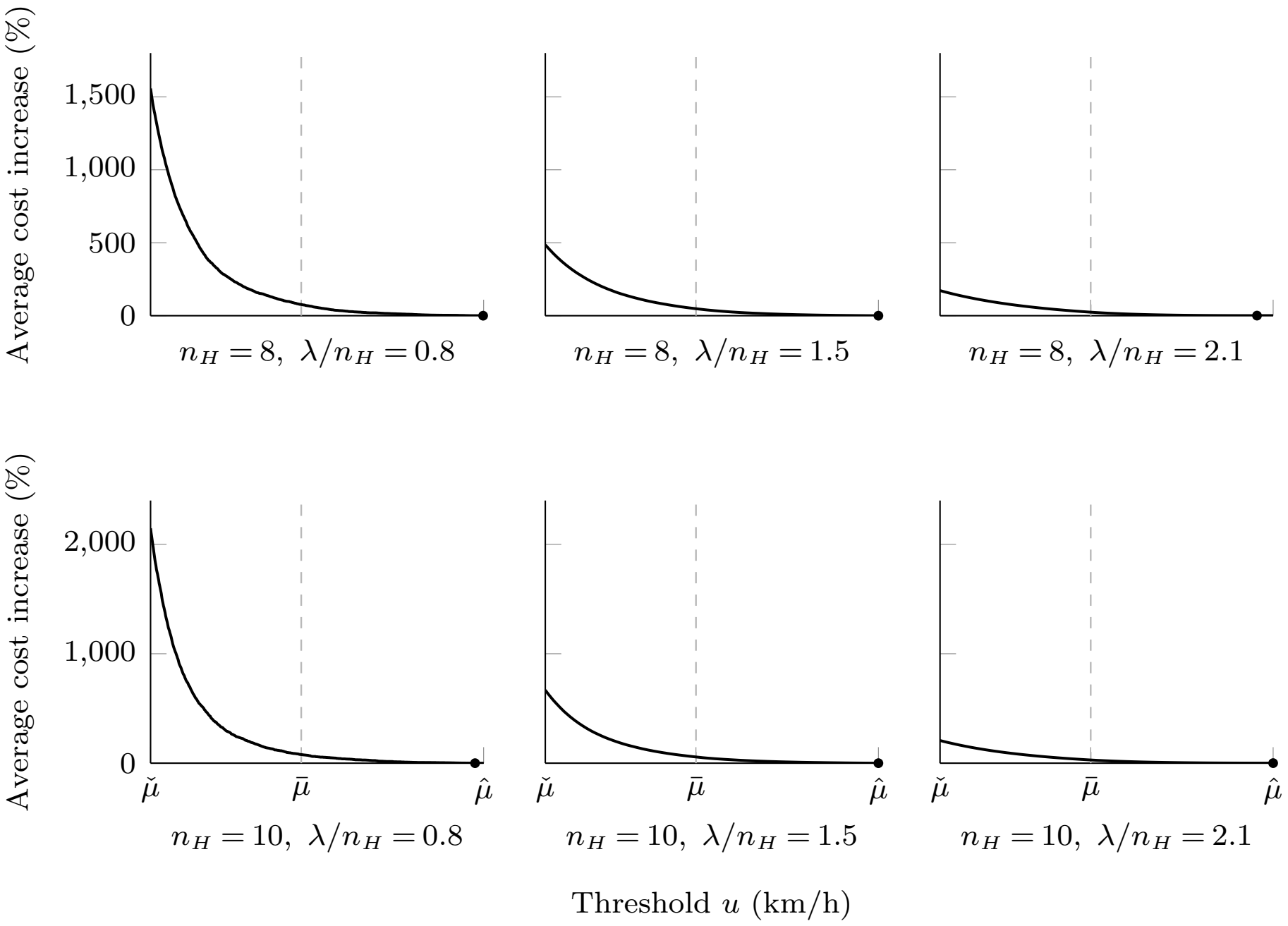
\caption[Threshold sweeps for fleet sizes #1 and #2.]{Average cost increase relative to the selected threshold for fleet sizes #1 and #2. Lines show means across the five fixed outsourcing costs, and dots mark their minima.}
\label{fig:threshold_relative_loss_profiles_#3}
\end{figure}
}

\thresholdlossfigure{1}{2}{small}{80}{180}
\thresholdlossfigure{3}{5}{medium}{320}{720}
\thresholdlossfigure{8}{10}{large}{1800}{2400}
\endgroup

\subsection{Lookahead Assignment Policy}
\label{app:lookahead-implementation}

We implement the policy in Section~\ref{sec:lookahead_policy} by evaluating the lookahead tree recursively with Monte Carlo sampling. At a node with state \(\mathbf{x}\), distance \(d\), and \(\ell\) orders remaining, including the order observed at that node, we evaluate each action in \(\mathcal B(\mathbf{x},d)\). If \(\ell=1\), the value of an action is its one-stage cost. If \(\ell>1\), we draw \(N\) independent pairs \((Y_j,D_j)\) with \(Y_j\sim\mathrm{Exp}(\lambda)\) and \(D_j\sim F_D\). Under action \(a\), pair \(j\) leads to a child node with state \(\Phi(\mathbf{x},d,a,Y_j)\), distance \(D_j\), and \(\ell-1\) orders remaining. The value of \(a\) is its one-stage cost plus the average, over the \(N\) child nodes, of the smallest action value at each child node, so the sample average replaces both expectations in the recursion. Both candidate actions use the same pairs, and child nodes reached through the same pair under the two actions also use the same subsequent samples. At the current order, the policy implements the action with the smallest value and assigns the order to the hired courier if both actions attain it. When both actions are feasible at every node, one dispatch evaluates \(2[1+2N+\cdots+(2N)^{L-1}]\) candidate actions, which equals 842 for \(L=3\) and \(N=10\).

\rev{To examine the lookahead horizon, we rerun the 12 cases with \(C_{\mathrm{gig}}=18\) at \(L=4\), keeping \(N=10\) and the same 500 scenarios. One dispatch then evaluates up to 16,842 candidate actions, and the mean computation time per dispatch becomes about 20 times as long. Relative to \(L=3\), the lookahead cost decreases by 0.10\% on average and by at most 0.61\%, the latter with five hired couriers at \(\lambda=10.5\). In the other cases, the cost changes by less than 0.45\%, and in five of them it increases slightly, by at most 0.05\%. With \(L=4\), the threshold policy comes within 1.58\% of the lookahead policy on average and within 2.89\% in every case, compared with 1.49\% and 2.43\% with \(L=3\) in the same 12 cases.}

\FloatBarrier
\section[Numerical check of the shape conditions]{Numerical Check of the Shape Conditions}
\label{app:threshold-shape}

\rev{Assumption~\ref{ass:threshold-unimodality} requires \(A\) to be nonincreasing up to a unique minimizer \(u_A\) and convex above it, and \(p\) to be nondecreasing on \([\check{\mu},\hat{\mu}]\) and concave above \(u_A\). We check these conditions on the simulated curves of Section~\ref{sec:threshold_numerics}, which use 500 scenarios per case. Let \(\widehat p(u)\) be the simulated fraction assigned to hired couriers and \(\widehat A(u):=\widehat\rho(u)-C_{\mathrm{gig}}(1-\widehat p(u))\) the simulated average cost per order excluding fixed outsourcing costs. Because assignments under a fixed threshold do not depend on \(C_{\mathrm{gig}}\), the 90 cases give only 18 distinct curves of \(\widehat A\) and \(\widehat p\), one for each fleet size and arrival rate. On the original grid with step size 0.01 km/h, \(\widehat p\) is nondecreasing for all 18, and the minimizers of \(\widehat A\) lie between 7.75 and 7.96 km/h.}

\rev{Neighboring thresholds on the original grid differ too little for curvature to be distinguished from simulation error. We therefore check convexity and concavity on a coarser grid, with thresholds from 4.86 to 10.86 km/h in steps of 0.5 km/h. For \(z=\widehat A\) or \(\widehat p\) and a step \(\delta\in\{0.5,1\}\) km/h, we compute the second difference
\[
\rev{\frac{z(u+\delta)-2z(u)+z(u-\delta)}{\delta^2}}
\]
at every threshold \(u\) for which \(u-\delta\) is at least the minimizer of \(\widehat A\) on the original grid. A convex function has nonnegative second differences and a concave function has nonpositive ones, so convexity of \(A\) requires the second differences of \(\widehat A\) to be nonnegative and concavity of \(p\) requires those of \(\widehat p\) to be nonpositive. We call a second difference with the opposite sign a violation. These conditions give 260 second differences in total.}

\rev{Because \(\widehat A\) and \(\widehat p\) are estimated from 500 scenarios, a violation may reflect simulation error rather than a failure of the condition. We therefore construct one-sided 95\% confidence bounds that hold simultaneously for all 260 second differences, by resampling the 500 scenarios with replacement 10,000 times and using the same resampled scenarios for all thresholds and cases. Each bound lies 3.49 standard errors from the estimated second difference. A violation is statistically significant if its confidence bound excludes zero, that is, if it exceeds 3.49 standard errors.}

% Source: Results_new/threshold_shape_main500/analysis/curvature_summary.csv.
\begin{table}[!htbp]
\centering
\begin{threeparttable}
\caption{\rev{Convexity and concavity checks for \(\widehat A\) and \(\widehat p\).}}
\label{tab:threshold-shape-checks}
\small
\setlength{\tabcolsep}{6pt}
\begin{tabular*}{\textwidth}{@{\extracolsep{\fill}}lS[table-format=1.1]S[table-format=2.0]S[table-format=2.1]S[table-format=2.1]S[table-format=1.2]@{}}
\toprule
Quantity & {\makecell{Step\\(km/h)}} & {\makecell{Second\\differences (no.)}} & {\makecell{Required sign, beyond\\3.49 standard errors (\%)}} & {\makecell{Within 3.49 standard\\errors of zero (\%)}} & {\makecell{Largest violation\\(standard errors)}} \\
\midrule
\(\widehat A\) & 0.5 & 83 & 53.0 & 47.0 & 2.96 \\
 & 1.0 & 47 & 80.9 & 19.1 & 2.16 \\
\addlinespace
\(\widehat p\) & 0.5 & 83 & 68.7 & 31.3 & 1.21 \\
 & 1.0 & 47 & 95.7 & 4.3 & {--} \\
\bottomrule
\end{tabular*}
\begin{tablenotes}[flushleft]
\footnotesize
\item \rev{Notes. A violation is a negative second difference of \(\widehat A\) or a positive second difference of \(\widehat p\). A violation is statistically significant if it exceeds 3.49 standard errors, the critical value of the simultaneous one-sided 95\% confidence bounds. No violation is statistically significant.}
\end{tablenotes}
\end{threeparttable}
\end{table}

\rev{Table~\ref{tab:threshold-shape-checks} reports the results. No violation is statistically significant: the largest is 2.96 standard errors. In contrast, 184 of the 260 second differences have the required sign and exceed 3.49 standard errors. The other 76 lie within 3.49 standard errors of zero. Most of them are at thresholds of at least 9.86 km/h or come from lightly loaded fleets with three or more couriers, where raising the threshold changes few assignments and the curves are close to linear. The 18 second differences with the wrong sign are all among these 76 and occur in fleets with at least three hired couriers at thresholds of at least 8.86 km/h. On the coarser grid, each \(\widehat A\) decreases to its minimum and increases thereafter, and all 90 cost curves are unimodal. On the original grid, 13 cost curves are unimodal, and in the other 77, the largest increase before the minimizer or decrease after it is at most 0.17\% of the minimum cost. These results support Assumption~\ref{ass:threshold-unimodality} and the unimodal cost pattern in Figure~\ref{fig:threshold_raw_cost_curves}.}

\end{APPENDICES}

\end{document}